\documentclass[11pt,a4paper]{amsart}

\usepackage[utf8]{inputenc}
\usepackage{amsmath,amssymb,amsthm,mathtools}
\usepackage[hmargin=2.7cm,vmargin=2.6cm]{geometry}
\usepackage{enumitem}
\setlist[itemize,1]{label=$\bullet$}
\usepackage{tikz}
\usepackage[dvipsnames]{xcolor}
\usepackage[colorlinks=true,linkcolor=MidnightBlue,citecolor=ForestGreen,urlcolor=MidnightBlue]{hyperref}
\newcommand{\repo}[1]{\nolinkurl{#1}}
\newcommand{\step}[1]{\par\smallskip\noindent\emph{#1.}\ }

\theoremstyle{plain}
\newtheorem{theorem}{Theorem}[section]
\newtheorem{proposition}[theorem]{Proposition}
\newtheorem{lemma}[theorem]{Lemma}
\newtheorem{corollary}[theorem]{Corollary}
\theoremstyle{remark}
\newtheorem{remark}[theorem]{Remark}

\newcommand{\R}{\mathbb{R}}
\newcommand{\N}{\mathbb{N}}
\newcommand{\Q}{\mathbb{Q}}
\newcommand{\gen}{\gamma}
\newcommand{\lv}{\lambda_{\mathrm{v}}}
\newcommand{\lh}{\lambda_{\mathrm{h}}}

\title{On the spectrum of the Dirichlet $p$-Laplacian}
\author[J. Fern\'andez Bonder]{Juli\'an Fern\'andez Bonder}
\address{Departamento de Matem\'atica, Facultad de Ciencias Exactas y Naturales, Universidad de Buenos Aires, Buenos Aires, Argentina, and Instituto de C\'alculo UBA-CONICET, Buenos Aires, Argentina}
\email{jfbonder@dm.uba.ar}

\author[J. P. Pinasco]{Juan Pablo Pinasco}
\address{Departamento de Matem\'atica, Facultad de Ciencias Exactas y Naturales, Universidad de Buenos Aires, Buenos Aires, Argentina, and IMAS, UBA-CONICET, Buenos Aires, Argentina}
\email{jpinasco@dm.uba.ar}

\author[A. Salort]{Ariel Salort}
\address{Departamento de Matem\'aticas Aplicadas y Ciencia de Datos, Universidad San Pablo-CEU, CEU Universities, Juli\'an Romea 2, 28003 Madrid, Spain}
\email{ariel.salort@ceu.es}

\date{December 2026}

\begin{document}

\begin{abstract}
In this work we study the Dirichlet eigenvalue problem for the $p$-Laplacian and
the question of whether every eigenvalue is of Ljusternik--Schnirelmann (LS) type.
We show that, for any bounded convex domain or domain of class $C^{1,\alpha}$ for which the eigenvalues of the
Laplacian are simple, the spectrum of the $p$-Laplacian below any threshold $\Lambda$ is finite and
coincides with the set of LS eigenvalues, for every $p$ close to $2$ (depending on $\Lambda$ and on
the domain). To our knowledge, this is the first discreteness result in dimension $n\ge2$
beyond the isolation of the first eigenvalue. If there are multiple eigenvalues the spectrum below $\Lambda$ is still finite,
under a nondegeneracy condition on their eigenspaces, and it has measure zero without this condition if the multiplicities are at most $3$, but
eigenvalues which are not of LS type can emanate from a double eigenvalue of the Laplacian,
as Bobkov recently discovered for $p>2$ in planar rectangles close to the square. We
go further in this direction and find new cases of non-LS eigenvalues: in every dimension $n\ge2$ there are
fixed boxes which have them for every $p\ne2$ close to $2$ and, for each of these $p$, so does
every domain sufficiently close to one of these boxes. We also describe, for $p$ close to $2$, the second eigenfunctions of the square and of the ball, as was conjectured by Kawohl and by Anoop, Dr\'abek and Sasi.
\end{abstract}

\maketitle

\section{Introduction}\label{sec:intro}

In this work we study the eigenvalue problem for the $p$-Laplace operator
with Dirichlet boundary conditions,
\begin{equation}\label{eq:P}
-\Delta_pu:=-\operatorname{div}\big(|\nabla u|^{p-2}\nabla u\big)=\lambda|u|^{p-2}u\quad\text{in }\Omega,
\qquad u=0\quad\text{on }\partial\Omega,
\end{equation}
where $\Omega\subset\R^n$ is a bounded domain and $1<p<\infty$. We say that
$\lambda\in\R$ is an \emph{eigenvalue} if \eqref{eq:P} has a nontrivial weak
solution $u\in W^{1,p}_0(\Omega)$, and we denote by $\sigma_p(\Omega)$ the
set of eigenvalues. Both sides of \eqref{eq:P} have the same homogeneity, so
the eigenvalues are the critical values of the Rayleigh quotient
\[
R_p(u)=R_p(u;\Omega)=\frac{\int_\Omega|\nabla u|^p}{\int_\Omega|u|^p},\qquad u\in W^{1,p}_0(\Omega)\setminus\{0\}.
\]

When $p=2$ the spectral theorem gives a complete description of
$\sigma_2(\Omega)$: it is a sequence tending to infinity, and it is given by
the Courant--Fischer minimax principle. When $p\ne2$ there is no spectral
theorem. What survives is the symmetry $u\mapsto-u$ of the quotient, and
this is enough to apply the theory of Ljusternik and
Schnirelmann~\cite{LS34}. If $\gen(A)$ denotes the Krasnosel'ski\u{\i}
genus~\cite{Kra64}, that is, the least $m$ such that there is a continuous
odd map $A\to\R^m\setminus\{0\}$, and $\Sigma_k$ is the family of the compact
symmetric sets $A\subset W^{1,p}_0(\Omega)\setminus\{0\}$ with $\gen(A)\ge k$,
then the numbers
\begin{equation}\label{eq:LS}
\lambda_k(p;\Omega)=\inf_{A\in\Sigma_k}\ \max_{u\in A}R_p(u),\qquad k\in\N,
\end{equation}
are eigenvalues of \eqref{eq:P}, and they tend to infinity. This was
established for the $p$-Laplacian by Garc\'ia Azorero and
Peral~\cite{GAP87} and by Anane~\cite{Ana88}; see also~\cite{Szu88}, and
\cite{Bro65,Ama72,FNSS73} for the earlier abstract theory. For $p=2$ one
recovers the Courant--Fischer sequence. We call the numbers \eqref{eq:LS}
\emph{LS eigenvalues}, and we write $\lambda_k(p)$ when the domain is clear.
We avoid the more common name of \emph{variational
eigenvalues} because it is ambiguous: some eigenvalues which are not LS have
minimax characterizations of their own~\cite{Dra12,Bob26a}.

It is a natural question whether this procedure gives all the eigenvalues,
namely
\begin{equation}\label{eq:question}\tag{Q}
\text{is it true that}\quad \sigma_p(\Omega)=\{\lambda_k(p;\Omega)\}_{k\in\N}\,?
\end{equation}
This is the central question of the subject. It appears already in the
thesis of Anane~\cite{Ana88} and in the work of Friedlander~\cite{Fri89},
and since then in almost every work on higher eigenvalues. See, for instance,
\cite{Lin08,Dra12,PAO10,BD17,ABP18}.

For a long time, what was known about \eqref{eq:question} was the following.
The first eigenvalue $\lambda_1(p)=\min\sigma_p(\Omega)$ is simple and
isolated. See~\cite{Ana87,Lin90,Lin92}. The set $\sigma_p(\Omega)$ is
closed~\cite{Lin08}, hence there is a second eigenvalue, and it is $\lambda_2(p)$.
See~\cite{AT96,CdFG99,DR99}. So the answer is positive at the bottom of the
spectrum: there are no eigenvalues in $(\lambda_1(p),\lambda_2(p))$. In
dimension $n=1$ the problem can be integrated explicitly, all the
eigenvalues are simple, and the answer is positive for the whole spectrum.
See~\cite{FNSS73,FBP03}, and \cite{Ota84,dPEM89,DM99} for the explicit
formulas. To our knowledge, in dimension $n\ge2$ nothing else was known. Moreover, for $p\ne2$ it is
not known whether $\sigma_p(\Omega)$ is discrete, nor even whether it is
countable~\cite{QE,Bob26a}, and it is not known whether $\lambda_2(p)$ is
isolated~\cite{QE,BG25}. In the words of Cingolani, Degiovanni and
Vannella~\cite{CDV18}, ``nobody has so far excluded the possibility that
$\sigma(-\Delta_p)=\{\lambda_1\}\cup[\lambda_2,+\infty)$''.

Eigenvalues which are not LS were first found in problems close to
\eqref{eq:P}. Binding and Rynne~\cite{BR08} showed that they exist in the
one-dimensional periodic problem with a suitable small potential or weight,
and, as a consequence, in a weighted Neumann problem in a solid torus of $\R^n$. Dr\'abek
and Tak\'a\v{c}~\cite{DT10} studied the same phenomenon and gave a minimax
characterization of such an eigenvalue. See also~\cite{Dra12}, and
\cite{BF19} for a subhomogeneous problem. For \eqref{eq:P} itself, the first
answer is very recent and it is due to Bobkov~\cite{Bob26a}. Let
$R_a=(0,a)\times(0,1)$. By odd reflection, the first eigenvalues of the two
halves of $R_a$,
\[
\lv(p;R_a)=\lambda_1\big(p;(0,\tfrac a2)\times(0,1)\big),\qquad
\lh(p;R_a)=\lambda_1\big(p;(0,a)\times(0,\tfrac12)\big),
\]
are eigenvalues of $R_a$.

\begin{theorem}[Bobkov {\cite[Theorem~1.1]{Bob26a}}]\label{thm:bobkov}
For any $p>2$ sufficiently close to $2$ there exists $a^*>1$ such that, for
every $a\in(1,a^*)$, at least one of $\lv(p;R_a)$, $\lh(p;R_a)$ is a non-LS
eigenvalue of the $p$-Laplacian in $R_a$.
\end{theorem}

This theorem answers \eqref{eq:question} in the negative. Its proof follows
the branches of eigenvalues that pass through the second eigenvalue of the
Laplacian in the square, which is double. It is worth noticing its limits,
which are the starting point of this paper. It is planar and only covers
$p>2$; the rectangle depends on $p$; it only concerns the eigenvalues close to the second one; and
the theorem does not tell which of the two eigenvalues is the non-LS one. What the proof gives is
that it lies between $\lambda_2(p)$ and $\lambda_4(p)$, but not its position with respect to $\lambda_3(p)$.

In this paper we study the spectrum for $p$ close to $2$. Our results say, roughly speaking, that below any fixed level it
is discrete if the eigenvalues of the Laplacian are simple or, when some of them are multiple, if a nondegeneracy condition holds on their eigenspaces. They also say that the answer to \eqref{eq:question} depends on the
multiplicity of the eigenvalues of the Laplacian. If they are simple, as it happens in
a generic smooth domain, then for $p$ close to $2$ there are no non-LS eigenvalues
below that level. The non-LS eigenvalues come from the multiple eigenvalues of the
Laplacian (Remark~\ref{rem:cluster}).

\medskip

\noindent\textbf{Below $\Lambda$ the spectrum is discrete.} Let $\lambda_1<\lambda_2\le\lambda_3\le\cdots$ be the eigenvalues of the Dirichlet Laplacian in $\Omega$, let $\sigma(-\Delta)$ be the set of these eigenvalues, let $(e_k)_{k\ge1}$ be an orthonormal basis of
$L^2(\Omega)$ of eigenfunctions, and let
\[
G(u)=\frac{d}{dp}R_p(u)\Big|_{p=2},
\]
for $u\ne0$ in the span of finitely many $e_k$. The following is the main result of the paper.

\begin{theorem}[Simple eigenvalues]\label{thm:main}
Let $\Omega\subset\R^n$, $n\ge2$, be a bounded domain which is convex or of class $C^{1,\alpha}$ for
some $\alpha\in(0,1]$, and assume that
\begin{equation}\label{S}\tag{S}
\lambda_1<\dots<\lambda_N<\Lambda<\lambda_{N+1},\qquad
\lambda_1,\dots,\lambda_N\ \text{simple}.
\end{equation}
Then there is $\delta=\delta(\Lambda,\Omega)>0$ such that, for
$0<|p-2|<\delta$,
\[
\sigma_p(\Omega)\cap[0,\Lambda)=\{\lambda_1(p)<\lambda_2(p)<\dots<\lambda_N(p)\},
\]
and each of these eigenvalues is simple. In particular
$\sigma_p(\Omega)\cap[0,\Lambda)$ is finite and all its elements are LS
eigenvalues. Moreover, $\lambda_k(p)=\lambda_k+(p-2)\,G(e_k)+o(|p-2|)$ for
$k\le N$.
\end{theorem}

That is, in its lower part the spectrum
is discrete and the answer to \eqref{eq:question} is positive. To our knowledge, nothing was known about
the discreteness of the spectrum in dimension $n\ge2$ beyond the isolation of
the first eigenvalue. The simplicity of the eigenvalues of the Laplacian holds for a generic smooth domain
(Corollary~\ref{cor:generic}). For instance, it follows that $\lambda_2(p)$ is isolated for
$p$ close to $2$ in every bounded convex domain, and in every bounded domain of class $C^{1,\alpha}$, whose second Laplacian eigenvalue is simple
(Corollary~\ref{cor:lambda2}). This is the case of a rectangle which is not a square. There we also get that, for $p$ close to $2$, the second eigenfunctions are odd with respect to the line which bisects the longest sides (Corollary~\ref{cor:box}). This is the part near $p=2$ of a conjecture of
Hor\'ak~\cite{Hor11}, who observed numerically that this symmetry holds up to some $p_0>2$, which depends on the rectangle, and is lost afterwards.

If there are multiple eigenvalues, we may lose the simplicity and the positive answer to \eqref{eq:question}, as we will see below. But we still have the discreteness under a condition on $G$. For $\lambda^*\in\sigma(-\Delta)$ let $V$ be its eigenspace,
$S(V)=\{v\in V:\|v\|_2=1\}$, and $d^*$ the distance from $\lambda^*$ to $\sigma(-\Delta)\setminus\{\lambda^*\}$. In the domains of the next theorem $G$ is of class $C^2$ on $V\setminus\{0\}$ (Lemma~\ref{lem:C2}). We say that a critical
point $v\in S(V)$ of $G$ is \emph{nondegenerate} if the bilinear form $G''(v)$ is nondegenerate on
$\{w\in V:\int_\Omega vw=0\}$.

\begin{theorem}[Multiple eigenvalues]\label{thm:morse}
Let $\Omega\subset\R^n$, $n\ge2$, be a bounded domain which is convex or of class $C^{1,\alpha}$, and let
$\lambda^*\in\sigma(-\Delta)$ be such that all the critical points of $G$ on $S(V)$ are nondegenerate.
Then they are finitely many, $\pm v_1,\dots,\pm v_M$, and there are $\eta,\delta>0$ such that, for $0<|p-2|<\delta$, there are at
most $M$ eigenpairs $(\lambda,u)$ of the $p$-Laplacian with $|\lambda-\lambda^*|\le d^*/2$ and $\|u\|_p=1$, up to the sign of $u$, and for each $i$ at most one of them satisfies $\|u-v_i\|_2<\eta$. If
all the eigenvalues of the Laplacian below
$\Lambda\notin\sigma(-\Delta)$ satisfy this condition, then $\sigma_p(\Omega)\cap[0,\Lambda)$ is finite for $p$ close to
$2$.
\end{theorem}

Without any condition on $G$ we do not know whether the spectrum is discrete, but we can say that it is small if the multiplicities are not large. For a critical point $v\in S(V)$ of $G$ let
\[
K_v=\Big\{z\in V:\ \int_\Omega vz=0\ \text{ and }\ G''(v)[z,w]=0\ \text{ for every }w\in V\text{ with }\int_\Omega vw=0\Big\},
\]
so that $v$ is nondegenerate if $K_v=\{0\}$.

\begin{theorem}[Degenerate critical points]\label{thm:null}
Let $\Omega\subset\R^n$, $n\ge2$, be a bounded domain which is convex or of class $C^{1,\alpha}$, and let $\Lambda\notin\sigma(-\Delta)$. Assume that $\dim K_v\le2$ for all the critical points $v$ of $G$ on $S(V)$, for every eigenvalue of the Laplacian below $\Lambda$. This is always true if
the multiplicity of these eigenvalues is at most $3$. Then, for $p$ close to $2$, the set $\sigma_p(\Omega)\cap[0,\Lambda)$ has measure zero. In particular, it is totally disconnected. If $\dim K_v\le1$ for all of them, for instance if the multiplicities are at most $2$, its Hausdorff dimension is at most $\frac12$.
\end{theorem}

Theorems of this type are classical for smooth functionals. Pohozaev~\cite{Poh68} proved that the critical values of a functional of class $C^2$ in a reflexive separable Banach space have measure zero if its second derivative is a Fredholm operator with a kernel of dimension at most two at every point. If the kernels have a larger dimension $l$ he needs the class $C^l$.
Fu\v{c}\'ik, Ne\v{c}as, J.~Sou\v{c}ek and V.~Sou\v{c}ek~\cite{FNSS72} proved that the critical levels are a sequence for analytic functionals with a nondegenerate principal part, as $\int_\Omega(1+|\nabla u|^2)^{p/2}$. The functional $\int_\Omega|\nabla u|^p$ in $W^{1,p}_0(\Omega)$ does not satisfy these hypotheses if $p\ne2$: it is not of class $C^2$ if $p<2$, and
its second derivative is not Fredholm at the eigenfunctions if $p>2$. Our condition on $\dim K_v$ is the analogue of that of Pohozaev, but it is on the finite dimensional function $G$, and the reduction to the kernel is made with the same estimates as in the previous theorems.

In any case, in all these domains and for $p$ close to $2$ the eigenvalues below $\Lambda$ are at distance at most $C|p-2|$ from those of the Laplacian (Proposition~\ref{pfB:prop-struct}). In particular there are no eigenvalues in the compact subsets of the gaps of $\sigma(-\Delta)$ below $\Lambda$. Since $\lambda_2(p)\to\lambda_2$ (Corollary~\ref{cor:deriv}), if we take $\Lambda$ larger than the first eigenvalue of the Laplacian above $\lambda_2$, we see that the possibility that
$\sigma_p(\Omega)=\{\lambda_1(p)\}\cup[\lambda_2(p),+\infty)$, which we quoted above, is excluded for $p$ close to $2$, whatever the multiplicities are.

The condition of Theorem~\ref{thm:morse} fails if a continuous group of isometries moves a critical point, but in some cases the symmetry can be used instead. In a disk $G$ is constant on $S(V)$ for each $\lambda^*$, but the same proof, modulo rotations, shows that all the eigenvalues below $\Lambda$ are
LS (Corollary~\ref{cor:disk}). In a ball of any dimension we get that, for $p$ close to $2$, the second eigenfunctions are the odd reflections of the first eigenfunction of a half-ball, as was conjectured for every $p$ in~\cite{ADS16}, and in the case of the disk by Kawohl~\cite{Kaw11}
(Corollary~\ref{cor:ball}).

The idea of the proof is the following. The difference of two eigenfunctions which are close to
the same eigenfunction $e$ of the Laplacian solves a linear equation, but this equation degenerates where
the gradients vanish. To pass to the limit $p\to2$ we need a bound for the set where the
gradient of an eigenfunction is small, and it must be uniform in $p$. This is a quantitative form
of unique continuation, and for the $p$-Laplacian in dimension $n\ge3$ even the qualitative
property is an open problem (see Remark~\ref{rem:ucp}). The point is that here it can be inherited from $e$. When we zoom in at
any point and normalize, for $p$ close to $2$ the gradient of the eigenfunction is close
to a harmonic vector field, and harmonic functions satisfy a strict three balls inequality.
Because of this, a doubling inequality for the gradient passes from one scale to the next one with the same
constant, and the errors do not accumulate. (Near the boundary of a convex domain the exponent has to be changed, but only a bounded number of times.) At the first scale the inequality is that of
$e$. With this bound, the limit of the normalized differences is in the eigenspace of $e$. If the eigenvalue is multiple this is not a contradiction, but at the next order in $p-2$ we find that the
limit is in the kernel of the second derivative of $G$ at $e$.

\medskip

\noindent\textbf{Non-LS eigenvalues.} Theorem~\ref{thm:morse} gives the discreteness near a multiple eigenvalue $\lambda^*$ of the Laplacian, if the critical points of $G$ are nondegenerate, but it does not say whether the eigenvalues of the $p$-Laplacian that emanate from $\lambda^*$ when $p$ moves away from $2$ are LS. This can also be read in the critical points of $G$ on $S(V)$. We show
that the slopes at $p=2$ of all the branches of eigenvalues that emanate from $\lambda^*$ are critical values of $G$ (Proposition~\ref{prop:slopes}), and that the slopes of the lowest and of the highest LS branches are the minimum and the maximum of $G$ (Theorem~\ref{thm:expansion}). If $\lambda^*$ is double there are no other
LS branches. So a branch whose slope is a critical value strictly between the minimum and the maximum consists of non-LS eigenvalues (Theorem~\ref{thm:criterion}). Conversely, if $\lambda^*$ is double, each isolated local extremum of $G$ gives a branch of eigenvalues
(Theorem~\ref{thm:link}).

So, if $\lambda^*$ is double and the critical points of $G$ are nondegenerate, each critical point gives at most one eigenvalue, by Theorem~\ref{thm:morse}, and each critical value gives at least one. The spectrum is finite near $\lambda^*$, and it contains non-LS eigenvalues if $G$ has a critical value which is neither the minimum nor the
maximum. In particular, the discreteness of the spectrum below $\Lambda$ and the existence of non-LS eigenvalues are compatible. If the critical points with the same critical value are related by an isometry of $\Omega$, the number of eigenvalues near $\lambda^*$ is exactly the number of critical values, and only two of them are LS
(Theorem~\ref{thm:count}).

We find both situations. There are two rectangles, which do not depend on $p$, and a double eigenvalue in each of them, where $G$ has exactly three critical values. For every $p\ne2$ close to $2$ there are exactly three eigenvalues near the double one: two are LS, and the one between them is not (Theorem~\ref{thm:rect} and
Corollary~\ref{cor:three}). We find it by reflecting the first eigenfunction of a smaller rectangle. It is strictly between $\lambda_3(p)$ and $\lambda_4(p)$ in one of the rectangles, and strictly between $\lambda_{10}(p)$ and $\lambda_{11}(p)$ in the other one, so the phenomenon is not particular to the second eigenvalue. In this way we go
further than Theorem~\ref{thm:bobkov}. In fact, in these rectangles there are as many non-LS eigenvalues as we want, if $p$ is close enough to $2$ (Remark~\ref{rem:many}), and there are non-LS eigenvalues in boxes of every dimension $n\ge2$ (Theorem~\ref{thm:dim}).

In the square, on the contrary, near the second eigenvalue $G$ has only two critical values, so there are exactly two eigenvalues, $\lambda_2(p)<\lambda_3(p)$, and both are LS. We also know their eigenfunctions, and this proves, for $p$ close to $2$, a conjecture of Kawohl~\cite{Kaw11}: $\lambda_2(p)$ is the first eigenvalue of a half of the
square, cut by a diagonal if $p>2$ and by a middle line if $p<2$ (Corollary~\ref{cor:three}). Bobkov~\cite{Bob26a} had compared these two eigenvalues for $p$ close to $2$, with a numerical computation of the slopes. This change of symmetry at $p=2$ was observed numerically by Yao and Zhou~\cite{YZ07} and by Hor\'ak~\cite{Hor11}.

Neither the boxes nor the symmetry are essential for the existence of non-LS eigenvalues: for each $p\ne2$ close to $2$ there is an open set of domains which have one (Theorem~\ref{thm:open}). Also, the LS eigenvalues that emanate from a double eigenvalue need not be simple (Proposition~\ref{prop:nonsimple}).

This part of the paper is about fixed domains and all the exponents close to $2$. In the forthcoming paper \cite{FBP26} two of us study a different question, with a different method: for each $p\ne2$, not
necessarily close to $2$, there is a domain, which depends on $p$, with a non-LS eigenvalue. Neither of the two results implies the other.

\medskip

Let us say clearly what these results do not cover. They are perturbative:
the size of the neighbourhood of $p=2$ comes from compactness arguments and
is not explicit, and it depends on $\Lambda$. So we do
not prove that the whole spectrum is discrete for any fixed $p\ne2$. Also, if a multiple eigenvalue of the Laplacian does not satisfy the condition of Theorem~\ref{thm:morse}, we do not know whether the spectrum is discrete near it, except in the symmetric cases above. Theorem~\ref{thm:null} only says that it has measure zero if $\dim K_v\le2$, for instance if the multiplicity is at most $3$.

\medskip

The paper is organized as follows. In Section~\ref{sec:prelim} we fix the
notation and prove a gradient bound which does not depend on $p$. In Section~\ref{sec:exp} we study the expansion of the eigenvalues at $p=2$. In Section~\ref{sec:pos} we prove the discreteness of
the spectrum below $\Lambda$: we first prove a general theorem under a hypothesis on the size of the gradient, and then we verify this
hypothesis in convex domains and in domains of class $C^{1,\alpha}$. In
Section~\ref{sec:noLS} we prove the results on non-LS eigenvalues, first in
boxes, then in domains with a symmetry, and finally without any symmetry, and we count the eigenvalues near a double one. In Section~\ref{sec:final} we make some
remarks and discuss some open problems. The gradient estimate up to the boundary in domains of class $C^{1,\alpha}$ is
proved in Appendix~\ref{app:L}.

Finally, in Propositions~\ref{prop:validation} and~\ref{prop:morse} we use a computer-assisted proof. To show that
the eigenvalues that we find in the two rectangles are not LS, we have to check that the slope of
their branch is strictly between those of the two LS branches. This reduces to comparing the values of
$G$ at some explicit combinations of products of sines. To count the eigenvalues in the rectangles and in the square we also have to locate the critical points of
$G$, and to check that they are nondegenerate. The integrals that appear cannot be computed in
closed form, so we estimate them with interval arithmetic, with rigorous error bounds, in Appendix~\ref{app:val}.
This is needed only for these concrete examples. All the other proofs are analytic, and in
particular those of the discreteness of the spectrum below $\Lambda$ and of the general criteria for the existence of non-LS
eigenvalues.

\section{Preliminaries}\label{sec:prelim}

Throughout, $n\ge2$ and $\Omega\subset\R^n$ is a bounded domain with Lipschitz
boundary, unless otherwise stated. We write $\|\cdot\|_q$ for the norm of
$L^q(\Omega)$. An \emph{eigenpair} of the $p$-Laplacian is a pair
$(\lambda,u)$ with $u$ an eigenfunction of eigenvalue $\lambda$, and it is
\emph{normalized} if $\|u\|_p=1$.

\subsection{LS eigenvalues, with and without symmetry}\label{ss:sym}
In Section~\ref{sec:noLS} we use the LS procedure in classes of symmetric
functions. Let $\Gamma$ be a finite group of isometries of $\R^n$ which leave
$\Omega$ invariant, let $\chi\colon\Gamma\to\{1,-1\}$ be a homomorphism, and
\[
X^\chi_p=\big\{u\in W^{1,p}_0(\Omega):\ u\circ g=\chi(g)\,u\ \text{ for all }g\in\Gamma\big\}.
\]
For instance, if $\Gamma=\{I,\sigma\}$ with $\sigma$ a reflection, we obtain
the even and the odd functions with respect to $\sigma$. We denote by
$\lambda^\chi_k(p;\Omega)$ the numbers defined by \eqref{eq:LS} with the
additional requirement $A\subset X^\chi_p$. If $\Gamma=\{I\}$ these are the
LS eigenvalues.

The numbers $\lambda^\chi_k(p;\Omega)$ are eigenvalues of $\Omega$: the LS theory in the closed subspace $X^\chi_p$ gives $u\in X^\chi_p$ which
satisfies the equation when it is tested with functions of $X^\chi_p$. If
$\varphi\in W^{1,p}_0(\Omega)$, let
\begin{equation}\label{eq:proj}
P\varphi=\frac1{|\Gamma|}\sum_{g\in\Gamma}\chi(g)\,\varphi\circ g\in X^\chi_p .
\end{equation}
Changing variables we see that
$\int|\nabla u|^{p-2}\nabla u\cdot\nabla\varphi=\int|\nabla u|^{p-2}\nabla u\cdot\nabla P\varphi$
and $\int|u|^{p-2}u\varphi=\int|u|^{p-2}u\,P\varphi$, so the equation holds
for every test function. However, these eigenvalues need not be
LS eigenvalues of $\Omega$, and this is what we will exploit.

Since the Laplacian commutes with $\Gamma$, the space $X^\chi_2$ has an
$L^2$-orthonormal basis of Dirichlet eigenfunctions of the Laplacian in
$\Omega$. We will use the following facts. The first one is classical, and
the other three follow from the definition of the genus.
\begin{enumerate}[label=\textup{(F\arabic*)},leftmargin=*]
\item\label{F1} $\lambda^\chi_k(2;\Omega)$ is the $k$-th eigenvalue, counted
with multiplicity, of the Laplacian restricted to $X^\chi_2$.
\item\label{F2} If $Z\subset X^\chi_p$ is a subspace of dimension $k$, then
$\lambda^\chi_k(p;\Omega)\le\max\{R_p(u):u\in Z\setminus\{0\}\}$: a sphere of
$Z$ is compact, symmetric and of genus $k$, and $R_p$ is homogeneous of
degree $0$.
\item\label{F3} Let $w_1,\dots,w_N$ be bounded functions and
$Y=\{u\in X^\chi_p:\int_\Omega uw_j=0,\ j=1,\dots,N\}$. Then
$\lambda^\chi_{N+1}(p;\Omega)\ge\inf\{R_p(u):u\in Y\setminus\{0\}\}$: on a set
of genus larger than $N$ the odd continuous map
$u\mapsto(\int_\Omega uw_j)_{j\le N}$ vanishes somewhere.
\item\label{F4} The sequence $j\mapsto\lambda_j(p;\Omega)$ is nondecreasing.
Hence an eigenvalue $\mu$ with
$\lambda_j(p;\Omega)<\mu<\lambda_{j+1}(p;\Omega)$ for some $j$ is not an LS
eigenvalue.
\end{enumerate}

\subsection{The functional \texorpdfstring{$G$}{G}}
Let $u\ne0$ be a Lipschitz function on $\overline\Omega$ vanishing on
$\partial\Omega$. Differentiating under the integral sign we get, for
$p\in(1,\infty)$,
\begin{equation}\label{pfA:dR}
\partial_pR_p(u)=\frac{\int_\Omega|\nabla u|^p\ln|\nabla u|-R_p(u)\int_\Omega|u|^p\ln|u|}{\int_\Omega|u|^p}
\end{equation}
(with $s^p\ln s=0$ at $s=0$), and we set
\begin{equation}\label{eq:G}
G(u)=G_\Omega(u):=\partial_pR_p(u)\big|_{p=2}
=\frac{\int_\Omega|\nabla u|^2\ln|\nabla u|-R_2(u)\int_\Omega u^2\ln|u|}{\int_\Omega u^2}.
\end{equation}
The functional $G$ is even and homogeneous of degree $0$. Moreover, since
$R_p(u(\cdot/t);t\Omega)=t^{-p}R_p(u;\Omega)$,
\begin{equation}\label{eq:Gscale}
G_{t\Omega}\big(u(\cdot/t)\big)=t^{-2}\big(G_\Omega(u)-R_2(u)\ln t\big),\qquad t>0.
\end{equation}

\subsection{Boxes}
We call \emph{box} a set $Q=\prod_{i=1}^n(0,a_i)$, or a translate of it. For a
box $T=\prod_i(0,b_i)$ and $l\in\N^n$, $\N=\{1,2,\dots\}$, let
$s_l(x)=\prod_i\sin(l_i\pi x_i/b_i)$, $x\in\R^n$. These functions are the
Dirichlet eigenfunctions of the Laplacian in $T$, which we call the
\emph{modes} of $T$. If $j\in\N^n$, the box $T=\prod_i(0,a_i/j_i)$ is the
\emph{cell} of the mode $\prod_i\sin(j_i\pi x_i/a_i)$ of $Q$. In
$R_a=(0,a)\times(0,1)$ the mode $(j,k)$, that is,
$\sin(j\pi x/a)\sin(k\pi y)$, has eigenvalue $\pi^2(j^2/a^2+k^2)$ and cell
$(0,a/j)\times(0,1/k)$. Boxes are convenient because odd reflections preserve
the equation.

\begin{lemma}[Reflection]\label{lem:reflection}
Let $T=\prod_i(0,b_i)$, $p\in(1,\infty)$, $\lambda\in\R$, and let
$u\in W^{1,p}_0(T)$ be a weak solution of $-\Delta_pu=\lambda|u|^{p-2}u$ in $T$. Let $U$ be the
extension of $u$ to $\R^n$ by successive odd reflections across the faces of
$T$ and of its translates. Then $U\in W^{1,p}_{\mathrm{loc}}(\R^n)$ is a weak
solution of
\[
-\Delta_pU=\lambda|U|^{p-2}U\qquad\text{in }\R^n.
\]
In particular, if $j\in\N^n$, $Q=\prod_i(0,j_ib_i)$ and $\varphi$ is a first
eigenfunction of $T$, then its extension is an eigenfunction of $Q$; thus
$\lambda_1(p;T)\in\sigma_p(Q)$, and $R_q(U;Q)=R_q(\varphi;T)$ for every $q$
for which the quotients are defined.
\end{lemma}

\begin{proof}
For $m\in\mathbb Z^n$ let $\tau_m=T+(m_1b_1,\dots,m_nb_n)$, let
$g_m\colon T\to\tau_m$ be the isometry which, in the $i$-th coordinate, is the
translation by $m_ib_i$ if $m_i$ is even and the reflection
$x_i\mapsto(m_i+1)b_i-x_i$ if $m_i$ is odd, and let
$\varepsilon_m=(-1)^{m_1+\dots+m_n}$. Then $U=\varepsilon_m\,u\circ g_m^{-1}$
on $\tau_m$. Since $u\in W^{1,p}_0(T)$, we have
$U\in W^{1,p}_{\mathrm{loc}}(\R^n)$.

Let $v\in C^\infty_c(\R^n)$ and put $w=\sum_m\varepsilon_m\,v\circ g_m$ on
$\overline T$; the sum is finite. Changing variables in each cell we get
\[
\int_{\R^n}|\nabla U|^{p-2}\nabla U\cdot\nabla v=\int_T|\nabla u|^{p-2}\nabla u\cdot\nabla w,
\qquad\int_{\R^n}|U|^{p-2}Uv=\int_T|u|^{p-2}uw.
\]
The function $w$ is Lipschitz, and we claim that it vanishes on $\partial T$.
To see it, let $\xi$ be in the relative interior of a face of $T$. For each
$m$, the point $g_m(\xi)$ lies on a face of $\tau_m$, and the cell
$\tau_{m'}$ on the other side of that face satisfies $g_{m'}(\xi)=g_m(\xi)$
and $\varepsilon_{m'}=-\varepsilon_m$. Hence the terms of the sum cancel in
pairs. Therefore $w\in W^{1,p}_0(T)$, and the equation of $u$ tested with
$w$ is exactly the equation of $U$ tested with $v$.

For the last statement, the restriction of $U$ to
$Q=\prod_i(0,j_ib_i)$ belongs to $W^{1,p}_0(Q)$ and solves the eigenvalue
equation in $Q$ with $\lambda=\lambda_1(p;T)$. Moreover $Q$ is the
union of $j_1\cdots j_n$ cells $\tau_m$, up to a null set, and on each of
them $|U|$ and $|\nabla U|$ are copies of $|\varphi|$ and $|\nabla\varphi|$.
Hence $R_q(U;Q)=R_q(\varphi;T)$.
\end{proof}

The same argument works for one reflection. Let $\Omega$ be invariant under the reflection $\varsigma$ in a hyperplane, and let $\Omega^+$ be the part of $\Omega$ on one side of it. If $u$ is an eigenfunction of $\Omega^+$, its odd extension is an eigenfunction of $\Omega$ with the same eigenvalue: we
test the equation of $u$ with the restriction of $v-v\circ\varsigma$ to $\Omega^+$, $v\in C^\infty_c(\Omega)$.

\subsection{A gradient bound uniform in \texorpdfstring{$p$}{p}}
In order to pass to the limit $p\to2$ we need a Lipschitz bound which does
not depend on $p$. We state it as a property of the domain.
\begin{enumerate}[label=\textup{(L)},ref=\textup{(L)},leftmargin=*]
\item\label{L} For every $\Lambda'>0$ there is $M=M(\Omega,\Lambda')$ with the
following property. Let $p\in[\frac32,3]$, $0\le\lambda\le\Lambda'$, let
$f\in L^\infty(\Omega)$ with $\|f\|_\infty\le\Lambda'$, and let $u\in W^{1,p}_0(\Omega)$
be a weak solution of
\begin{equation}\label{eq:f}
-\Delta_pu=\lambda|u|^{p-2}u+f\quad\text{in }\Omega,\qquad\|u\|_p=1.
\end{equation}
Then $u$ is Lipschitz in $\overline\Omega$ and $\|\nabla u\|_\infty\le M$.
\end{enumerate}
With $f=0$ this is a bound for the eigenfunctions of the $p$-Laplacian; in
particular, taking $p=2$, the eigenfunctions of the Laplacian are Lipschitz.
Property \ref{L} is a restriction on $\Omega$, since it fails, for
instance, in polygons with a re-entrant corner. The right-hand side $f$ is
needed because we will consider minimization problems with linear
constraints, whose Lagrange multipliers appear in the equation.

\begin{proposition}\label{prop:L}
The following domains have property \ref{L}.
\begin{enumerate}[label=\textup{(\roman*)}]
\item Bounded convex domains, and in particular convex polytopes. In
this case $M$ depends only on $n$, $\Lambda'$ and an upper bound for the
diameter of $\Omega$.
\item Bounded domains of class $C^{1,\alpha}$, $0<\alpha\le1$.
\end{enumerate}
\end{proposition}

The proof is based on two facts. The first one is the interior regularity
theorem of Lieberman~\cite[Theorem~1.7]{Lie91}; see also \cite{DiB83,Tol84}.

\begin{lemma}[Interior estimate]\label{lem:int}
There are $\beta\in(0,1)$ and, for every $M$, a constant $C_M$, depending also
on $n$, such that, if $p\in[\frac32,3]$ and $w\in W^{1,p}(B_1)$ is a weak
solution of $-\Delta_pw=g$ in the ball $B_1\subset\R^n$ with $|w|\le M$ and
$|g|\le M$, then $\|w\|_{C^{1,\beta}(\overline B_{3/4})}\le C_M$.
\end{lemma}

The point is that $\beta$ and $C_M$ do not depend on $p$. In \cite[Theorem~1.7]{Lie91} the equation is
$-\operatorname{div}\mathcal A(\nabla w)=\mathcal B$, under the structure conditions (1.10a)--(1.10d) there, in terms of an increasing function $\mathbf g$. The constants in the conclusion depend only on
$n$, on the bound for $w$, on the constants of these conditions and on the numbers $0<\mathbf g_0\le\mathbf g^0$ such that $\mathbf g_0\le\tau\mathbf g'(\tau)/\mathbf g(\tau)\le\mathbf g^0$. Here
$\mathcal A(\xi)=|\xi|^{p-2}\xi$ and $\mathbf g(\tau)=\tau^{p-1}$, so that $\tau\mathbf g'(\tau)/\mathbf g(\tau)=p-1\in[\frac12,2]$, and
\[
\partial\mathcal A(\xi)\zeta\cdot\zeta\ge\tfrac12|\xi|^{p-2}|\zeta|^2,\qquad|\partial\mathcal A(\xi)|\le C|\xi|^{p-2},\qquad|\mathcal B|\le M .
\]
Hence all of them can be chosen independently of $p\in[\frac32,3]$. The second fact is a bound for $u$.

\begin{lemma}[Uniform bound]\label{pfB:lem-sup}
Let $\Omega$ be a bounded open set and let $u$ be as in \eqref{eq:f}, with
$\|f\|_\infty\le\Lambda'$ and $\Lambda'\ge1$. Then
$\|u\|_\infty\le M_0$, with $M_0\ge1$ depending only on $n$, $|\Omega|$ and
$\Lambda'$.
\end{lemma}

\begin{proof}
Let $\kappa=\frac n{n-1}$ and $p_0=\frac{np}{n-1+p}$, so that $1\le p_0\le p$,
$p_0<n$ and $\frac{np_0}{n-p_0}=\kappa p$. The constant of the Sobolev
inequality in $W^{1,p_0}_0(\Omega)$ is at most
$c_n\,p_0(n-1)/(n-p_0)=c_n\,p\le3c_n$. With H\"older's inequality we obtain
$S=S(n,|\Omega|)\ge1$ such that $\|w\|_{\kappa p}\le S\,\|\nabla w\|_p$ for all
$w\in W^{1,p}_0(\Omega)$ and $p\in[\frac32,3]$. Let $\beta\ge0$, $T>0$,
$u_T=\min\{|u|,T\}$ and $w=u\,u_T^{\beta}$. The function
$\psi=u\,u_T^{\beta p}$ belongs to $W^{1,p}_0(\Omega)$,
$\nabla u\cdot\nabla\psi\ge u_T^{\beta p}|\nabla u|^2$, and
$|\nabla w|\le(1+\beta)u_T^{\beta}|\nabla u|$. Testing the equation with
$\psi$, and using $|u|u_T^{\beta p}\le1+|u|^{(1+\beta)p}$,
\[
\int_\Omega|\nabla w|^p\le(1+\beta)^p\int_\Omega\big(\lambda|u|^p+|f||u|\big)u_T^{\beta p}
\le2(1+\beta)^p\Lambda'\Big(|\Omega|+\int_\Omega|u|^{(1+\beta)p}\Big).
\]
Let $N_q=\max\{1,\|u\|_q\}$. Letting $T\to\infty$ we get, with
$S'=2S\Lambda'(1+|\Omega|)$,
\[
N_{(1+\beta)\kappa p}\le\big(S'(1+\beta)\big)^{1/(1+\beta)}N_{(1+\beta)p}
\]
whenever the right-hand side is finite. Taking $1+\beta=\kappa^i$,
$i=0,1,2,\dots$, and starting from $N_p=1$, we obtain
$\|u\|_\infty\le\prod_{i\ge0}(S'\kappa^i)^{\kappa^{-i}}<\infty$.
\end{proof}

In both cases we combine these two lemmas with a barrier which bounds $u$ by the
distance to the boundary, $d(x)=\operatorname{dist}(x,\partial\Omega)$. We may
assume $\Lambda'\ge1$, since \ref{L} for $\Lambda'$ follows from \ref{L} for a larger
number. Let $u$ be as in \eqref{eq:f}; by Lemmas~\ref{pfB:lem-sup}
and~\ref{lem:int} it is bounded and continuous in $\Omega$. We write
\begin{equation}\label{eq:F}
F=\Lambda'M_0^2+\Lambda',\qquad\text{so that}\qquad\big|\lambda|u|^{p-2}u+f\big|\le F .
\end{equation}

\begin{lemma}\label{pfB:lem-gradL}
Let $u$ be as in \eqref{eq:f}, with $\Lambda'\ge1$, and assume that
$|u(x)|\le C_b\,d(x)$ for all $x\in\Omega$. Then $\|\nabla u\|_\infty\le M$, with
$M$ depending only on $n$, $M_0$, $F$ and $C_b$.
\end{lemma}

\begin{proof}
Let $x\in\Omega$, $\varrho=\frac12\min\{d(x),1\}$ and
$w(y)=u(x+\varrho y)/\varrho$ for $y\in B_1$. If $d(x)\le1$, every point
$z\in B_\varrho(x)$ has $d(z)\le3\varrho$, so $|w|\le3C_b$; if $d(x)>1$, then
$|w|\le2M_0$. Moreover $|\Delta_pw|\le\varrho F\le F$ in $B_1$. By
Lemma~\ref{lem:int}, $|\nabla u(x)|=|\nabla w(0)|\le C_{M'}$ with
$M'=\max\{3C_b,2M_0,F\}$.
\end{proof}

\begin{proof}[Proof of Proposition~\ref{prop:L}(i)]
Let $\Omega$ be convex, let $D$ be an upper bound for its diameter, let
$x\in\Omega$ and let $x_0$ be a
point of $\partial\Omega$ at distance $d(x)$ from $x$. The supporting hyperplane
of $\Omega$ at $x_0$ does not meet the ball $B_{d(x)}(x)\subset\Omega$, so it is
orthogonal to $x-x_0$. Hence, in suitable coordinates, $x_0=0$,
$\Omega\subset\{0<y_1<D\}$ and $x=d(x)e_1$. Let
\[
v(y)=\int_0^{y_1}\big(F(D-\tau)\big)^{\frac1{p-1}}d\tau ,
\]
which satisfies $-\Delta_pv=F$ in $\{0<y_1<D\}$ and $v\ge0$. Since $v$
is Lipschitz and $0\le(u-v)_+\le u_+$, the function $(u-v)_+$ belongs to $W^{1,p}_0(\Omega)$, and
testing both equations with it we obtain
\[
\int_\Omega\big(|\nabla u|^{p-2}\nabla u-|\nabla v|^{p-2}\nabla v\big)\cdot\nabla(u-v)_+
=\int_\Omega\big(\lambda|u|^{p-2}u+f-F\big)(u-v)_+\le0 .
\]
By the strict monotonicity of $\xi\mapsto|\xi|^{p-2}\xi$ we get $u\le v$ in
$\Omega$, and the same argument applies to $-u$. Therefore
$|u(x)|\le v(x)\le(FD)^{1/(p-1)}d(x)\le\max\{1,FD\}^2d(x)$, because
$p\ge\frac32$. The result follows from Lemma~\ref{pfB:lem-gradL}, since
$|\Omega|$ is bounded in terms of $n$ and $D$. As $\Omega$ is convex, the bound
for the gradient implies that $u$ is Lipschitz in $\overline\Omega$.
\end{proof}

The proof of (ii) follows the same lines, but the barrier is more involved. We
give it in Appendix~\ref{app:L}.

\section{The expansion at \texorpdfstring{$p=2$}{p=2}}\label{sec:exp}

In this section we study the eigenvalues of the $p$-Laplacian near an eigenvalue $\lambda^*$ of the Laplacian, to first order in
$p-2$. We obtain the slopes of the lowest and of the highest LS eigenvalue, and we show that all the possible slopes are critical values of $G$.
This is used in the next two sections.

Let $\Gamma$ and $\chi$ be as in Section~\ref{ss:sym}. The reader interested
in the LS eigenvalues of $\Omega$ can take $\Gamma=\{I\}$. We write
$\lambda^\chi_k(p)=\lambda^\chi_k(p;\Omega)$.

\begin{theorem}[First-order expansion]\label{thm:expansion}
Assume that $\Omega$ has property \ref{L}. Let $\lambda^*$ be an eigenvalue of
the Laplacian restricted to $X^\chi_2$, of multiplicity $m\ge1$ and with
eigenspace $V\subset X^\chi_2$, so that
$\lambda^\chi_{k-1}(2)<\lambda^*=\lambda^\chi_k(2)=\dots=\lambda^\chi_{k+m-1}(2)<\lambda^\chi_{k+m}(2)$
for some $k$ \textup{(}with $\lambda^\chi_0:=-\infty$\textup{)}. Then, as
$p\to2$,
\begin{align*}
\lambda^\chi_k(p)&=\lambda^*+\min_{v\in V\setminus\{0\}}(p-2)\,G(v)+o(|p-2|),\\
\lambda^\chi_{k+m-1}(p)&=\lambda^*+\max_{v\in V\setminus\{0\}}(p-2)\,G(v)+o(|p-2|).
\end{align*}
\end{theorem}

In other words, let $G_{\min}\le G_{\max}$ be the extreme values of $G$ on
$V\setminus\{0\}$. The lowest of these eigenvalues leaves $\lambda^*$
with slope $G_{\min}$ to the right of $p=2$ and with slope $G_{\max}$ to the
left, and the highest one does the opposite.

\begin{corollary}\label{cor:deriv}
Assume that $\Omega$ has property \ref{L}.
\begin{enumerate}[label=\textup{(\roman*)}]
\item $\lambda^\chi_k(p)\to\lambda^\chi_k(2)$ as $p\to2$, for every $k$. If
$\lambda^\chi_k(2)$ is simple in $X^\chi_2$, with eigenfunction $e$, then
$\lambda^\chi_k(p)=\lambda^\chi_k(2)+(p-2)\,G(e)+o(|p-2|)$.
\item Let $T$ be the cell of a mode $v$ of a box $Q$, with eigenvalue
$\lambda^*$. Then $\lambda_1(p;T)$ is an eigenvalue of $Q$ and
$\lambda_1(p;T)=\lambda^*+(p-2)\,G_Q(v)+o(|p-2|)$.
\end{enumerate}
\end{corollary}

\begin{proof}
Part (i) follows from Theorem~\ref{thm:expansion}, since
$\lambda^\chi_k(p)\le\dots\le\lambda^\chi_{k+m-1}(p)$; if $m=1$, then $V=\R e$
and $G$ is constant on $V\setminus\{0\}$. For (ii), $\lambda_1(p;T)$ is an
eigenvalue of $Q$ by Lemma~\ref{lem:reflection}. The restriction of $v$ to $T$
is a first eigenfunction of the Laplacian in $T$, so
$\lambda_1(2;T)=\lambda^*$, which is simple in $T$, and
$G_T(v|_T)=G_Q(v)$ because $v$ is the odd reflection of $v|_T$. Then we
apply (i) in $T$, without symmetries.
\end{proof}

For $\lambda_1$ in regular domains, the formula in (i) is due to Barbatis and
Lamberti~\cite[Theorem~9]{BL16}, and Bobkov extended it to rectangles~\cite{Bob26a}.

We now prove Theorem~\ref{thm:expansion}. We need an elementary lemma, the
upper bounds given by linear competitors in \ref{F2}, and the expansion of a
minimum under linear constraints, for the lower bounds.

\begin{lemma}\label{pfA:finite}
Let $W$ be a finite-dimensional space of functions which are
Lipschitz in $\overline\Omega$ and vanish on $\partial\Omega$. There is $C$ such
that, for all $u,u'\in W$ with $\|u\|_2=\|u'\|_2=1$ and all
$p\in[\frac32,3]$,
\[
\big|R_p(u)-R_2(u)-(p-2)\,G(u)\big|\le C(p-2)^2,\qquad
|G(u)-G(u')|\le C\,\omega(\|u-u'\|_2),
\]
where $\omega(r)=r(1+|\ln r|)$, $\omega(0)=0$.
\end{lemma}

\begin{proof}
Since $W$ is finite-dimensional, there is $C_W$ with
\begin{equation}\label{pfA:equiv}
\|\nabla u\|_\infty+\|u\|_\infty\le C_W\|u\|_2\qquad(u\in W).
\end{equation}
On the compact set $\{u\in W:\|u\|_2=1\}\times[\frac32,3]$ the function
$(u,p)\mapsto\int|u|^p$ is continuous and positive, and
by~\eqref{pfA:equiv} the integrals of $|\nabla u|^p|\ln|\nabla u||^i$ and
$|u|^p|\ln|u||^i$, $i\le2$, are bounded. Hence $|\partial_p^2R_p(u)|\le C$
there, and Taylor's formula gives the first inequality.

For the second one, let $f(\rho)=\frac12\rho\ln\rho$, so that
$G(u)=\int f(|\nabla u|^2)-R_2(u)\int f(u^2)$ when $\|u\|_2=1$. As
$f'(\rho)=\frac12(1+\ln\rho)$, on bounded intervals we have
$|f(\rho)-f(\rho')|\le C\omega(|\rho-\rho'|)$. For $u,u'\in W$ of norm one,
\eqref{pfA:equiv} gives
$\big||\nabla u|^2-|\nabla u'|^2\big|+|u^2-u'^2|\le C\|u-u'\|_2$ pointwise
and $|R_2(u)-R_2(u')|\le C\|u-u'\|_2$, and the inequality follows because
$\omega$ is increasing.
\end{proof}

In particular, $G$ is continuous on the unit sphere of $W$.

\begin{proposition}[Upper bounds]\label{pfA:upper}
Under the assumptions of Theorem~\ref{thm:expansion}, let $(e_j)_{j\ge1}$ be an
$L^2$-orthonormal basis of $X^\chi_2$ of eigenfunctions of the Laplacian with
eigenvalues $\lambda^\chi_j(2)$. Then there are $C,t_0>0$ such that, for
$0<|p-2|<t_0$,
\begin{align}
\lambda^\chi_k(p)&\le\lambda^*+(p-2)\,G(v)+C\,|p-2|^2\ln^2|p-2|\qquad\text{for every }v\in V\setminus\{0\},\label{pfA:upper1}\\
\lambda^\chi_{k+m-1}(p)&\le\lambda^*+\max_{v\in V\setminus\{0\}}(p-2)\,G(v)+C\,|p-2|^2\ln^2|p-2|.\label{pfA:upper2}
\end{align}
\end{proposition}

\begin{proof}
Let $W=\operatorname{span}\{e_1,\dots,e_{k-1}\}\oplus V$, a space of
dimension $k+m-1$ of functions which are Lipschitz in $\overline\Omega$, by \ref{L}, and
vanish on $\partial\Omega$. In particular $W\subset X^\chi_p$ for every $p$. Every
$u\in W$ with $\|u\|_2=1$ can be written as
\[
u=\sum_{j<k}c_je_j+c\,v,\qquad v\in V,\ \|v\|_2=1,\ c\ge0,\ \sum_{j<k}c_j^2+c^2=1.
\]
We claim that, with $t=|p-2|$ small and $C$ depending only on $W$,
\begin{equation}\label{pfA:claim}
R_p(u)\le\lambda^*+(p-2)\,G(v)+C\,t^2\ln^2t .
\end{equation}
Put $s^2=1-c^2$. Since $v\perp e_j$,
$R_2(u)=\sum_{j<k}\lambda^\chi_j(2)c_j^2+\lambda^*c^2\le\lambda^*-\delta_0s^2$ with
$\delta_0=\lambda^*-\lambda^\chi_{k-1}(2)>0$ (if $k=1$ there are no $e_j$ and
$s=0$). Moreover $\|u-v\|_2^2=s^2+(1-c)^2\le2s^2$, because
$1-c\le1-c^2=s^2\le s$. By Lemma~\ref{pfA:finite},
\[
R_p(u)\le R_2(u)+(p-2)\,G(u)+Ct^2\le\lambda^*+(p-2)\,G(v)-\delta_0s^2+C\,t\,\omega(s)+Ct^2 .
\]
If $s\le t$, then $t\,\omega(s)\le t^2(1+|\ln t|)$. If $s\ge t$, then
$\omega(s)\le s(1+|\ln t|)$ and
$-\delta_0s^2+Ct(1+|\ln t|)s\le C^2t^2(1+|\ln t|)^2/(4\delta_0)$. This
proves~\eqref{pfA:claim}.

Now~\eqref{pfA:upper2} follows from~\ref{F2} with $Z=W$
and~\eqref{pfA:claim}. For~\eqref{pfA:upper1} we may assume $\|v\|_2=1$ and
we take $Z=\operatorname{span}\{e_1,\dots,e_{k-1},v\}$ in~\ref{F2}: the
elements of norm one of $Z$ have the above form with $\pm v$ in place of
$v$, and $G$ is even.
\end{proof}

The lower bounds come from~\ref{F3}, with constraints given by
eigenfunctions of the Laplacian.

\begin{proposition}[A lower bound under linear constraints]\label{pfA:lower}
Assume that $\Omega$ has property \ref{L} and let $w_1,\dots,w_N\in X^\chi_2$
\textup{(}$N\ge0$\textup{)} be $L^2$-orthonormal eigenfunctions of the
Dirichlet Laplacian. For $p\in(1,\infty)$ let
\[
Y_p=\Big\{u\in X^\chi_p:\int_\Omega uw_j=0,\ j=1,\dots,N\Big\},\qquad
\ell(p)=\inf\{R_p(u):u\in Y_p\setminus\{0\}\}.
\]
Complete $w_1,\dots,w_N$ to an orthonormal basis of $X^\chi_2$ of eigenfunctions, let
$\lambda_0$ be the least eigenvalue of the remaining ones and $E$ the span
of the remaining ones with eigenvalue $\lambda_0$; thus
$\ell(2)=\lambda_0$, and $E\setminus\{0\}$ is the set of minimizers of
$R_2$ in $Y_2$. Then, as $p\to2$,
\[
\ell(p)=\lambda_0+\min_{v\in E\setminus\{0\}}(p-2)\,G(v)+o(|p-2|).
\]
\end{proposition}

\begin{proof}
The space $E$ is finite-dimensional and its elements are Lipschitz, by
\ref{L}; in particular $E\subset Y_p$ for every $p$. By Lemma~\ref{pfA:finite}, for $v\in E$ with $\|v\|_2=1$ and
$p\in[\frac32,3]$,
\begin{equation}\label{pfA:Lup}
\ell(p)\le R_p(v)\le\lambda_0+(p-2)\,G(v)+C(p-2)^2 .
\end{equation}
This gives the upper bound, and shows that $\ell(p)\le\Lambda_0$ for some
constant $\Lambda_0$ and all $p\in[\frac32,3]$. In the rest of the proof
$p\in[\frac32,3]$.

\emph{Minimizers and their equation.} By the direct method there is
$u_p\in Y_p$ with $\|u_p\|_p=1$ and $\int|\nabla u_p|^p=\ell(p)$: the set
$Y_p$ is weakly closed in $W^{1,p}_0(\Omega)$, which is compactly embedded in
$L^p(\Omega)$. Let $\varphi\in W^{1,p}_0(\Omega)$, let $P\varphi$ be given by
\eqref{eq:proj}, and let
$\tilde\varphi=P\varphi-\sum_j\big(\int\varphi w_j\big)w_j$. Since
$\int(P\varphi)w_j=\int\varphi w_j$, we have $\tilde\varphi\in Y_p$. The
function $t\mapsto R_p(u_p+t\tilde\varphi)$ has a minimum at $t=0$, so
$\int|\nabla u_p|^{p-2}\nabla u_p\cdot\nabla\tilde\varphi=\ell(p)\int|u_p|^{p-2}u_p\tilde\varphi$.
Here $P\varphi$ can be replaced by $\varphi$, as in Section~\ref{ss:sym}, so in
terms of $\varphi$ this reads
\[
\int_\Omega |\nabla u_p|^{p-2}\nabla u_p\cdot\nabla\varphi=\ell(p)\int_\Omega |u_p|^{p-2}u_p\varphi+\sum_{j=1}^N\alpha_j\int_\Omega w_j\varphi,
\]
with
$\alpha_j=\int|\nabla u_p|^{p-2}\nabla u_p\cdot\nabla w_j-\ell(p)\int|u_p|^{p-2}u_pw_j$.
That is, $u_p$ is a weak solution of
\begin{equation}\label{pfA:EL}
-\Delta_pu_p=\ell(p)|u_p|^{p-2}u_p+\sum_{j=1}^N\alpha_jw_j\qquad\text{in }\Omega,
\end{equation}
and by H\"older's inequality
$|\alpha_j|\le\ell(p)^{(p-1)/p}\|\nabla w_j\|_p+\ell(p)\|w_j\|_p$,
which is bounded independently of $p$. The function $u_p$ is not an
eigenfunction: the Lagrange multipliers $\alpha_j$ appear on the right-hand
side.

\emph{A Lipschitz bound uniform in $p$.} The right-hand side
of~\eqref{pfA:EL} has the form required in \ref{L}, because
$\|\sum_j\alpha_jw_j\|_\infty$ is bounded independently of $p$. Hence there
is $M$ with $\|\nabla u_p\|_\infty\le M$ for all $p\in[\frac32,3]$. As $u_p$
vanishes on $\partial\Omega$, the functions $u_p$ are also equibounded, and they
belong to $H^1_0(\Omega)\cap Y_2$. Since $|s^p-s^2|\le C|p-2|$ for $s$ in a
bounded interval, $\int|\nabla u_p|^2=\ell(p)+O(|p-2|)$ and
$\int u_p^2=1+O(|p-2|)$.

\emph{Convergence.} Let $p_n\to2$, $p_n\ne2$. By Arzel\`a--Ascoli a
subsequence of $u_{p_n}$ converges uniformly to some $u$ with $\int u^2=1$
and $\int uw_j=0$ for all $j$; moreover $u\in H^1_0(\Omega)$ and the gradients
converge weakly in $L^2$. By~\eqref{pfA:Lup},
$\limsup\ell(p_n)\le\lambda_0$, so
\[
\lambda_0\le\int|\nabla u|^2\le\liminf\int|\nabla u_{p_n}|^2
\le\limsup\ell(p_n)\le\lambda_0.
\]
Hence $u\in E$, the norms $\|\nabla u_{p_n}\|_2$ converge to
$\|\nabla u\|_2$, and therefore $\nabla u_{p_n}\to\nabla u$ in $L^2$ and,
for a further subsequence, almost everywhere.

\emph{The lower bound.} Since $u_p\in H^1_0(\Omega)\cap Y_2$, we have
$R_2(u_p)\ge\lambda_0$, and therefore
\begin{equation}\label{pfA:key}
\ell(p)-\lambda_0\ \ge\ R_p(u_p)-R_2(u_p)=\int_2^p\partial_rR_r(u_p)\,dr.
\end{equation}
By~\eqref{pfA:dR}, $\partial_rR_r(u)$ is a combination of the integrals of
$|\nabla u|^r\ln|\nabla u|$, $|\nabla u|^r$, $|u|^r\ln|u|$ and $|u|^r$.
Along the subsequence of the previous step, for any $r_n$ between $2$ and
$p_n$ the integrands are uniformly bounded and converge almost everywhere
to those of $u$ with $r=2$. By dominated convergence,
$\partial_rR_r(u_{p_n})\to G(u)$ uniformly for $r$ between $2$ and $p_n$,
and~\eqref{pfA:key} gives
\[
\ell(p_n)-\lambda_0\ \ge\ (p_n-2)\,G(u)-o(|p_n-2|)\ \ge\ \min_{v\in E\setminus\{0\}}(p_n-2)\,G(v)-o(|p_n-2|).
\]
Since every sequence $p_n\to2$ has a subsequence with this property, the
lower bound follows.
\end{proof}

\begin{proof}[Proof of Theorem~\ref{thm:expansion}]
Let $(e_j)$ be the basis of Proposition~\ref{pfA:upper}, so that
$e_k,\dots,e_{k+m-1}$ span $V$. The upper bounds are~\eqref{pfA:upper1},
applied to a $v$ which minimizes $(p-2)G$ on $V\setminus\{0\}$,
and~\eqref{pfA:upper2}. Such a $v$ exists because $G$ is continuous on the
unit sphere of $V$ (Lemma~\ref{pfA:finite}) and homogeneous of degree $0$.
The error term $|p-2|^2\ln^2|p-2|$ is $o(|p-2|)$.

\emph{Lower bound for $\lambda^\chi_k$.} We apply~\ref{F3} and
Proposition~\ref{pfA:lower} with $N=k-1$ and $w_j=e_j$, $j<k$. Here
$\lambda_0=\lambda^*$ and $E=V$, so
\[
\lambda^\chi_k(p)\ \ge\ \ell(p)=\lambda^*+\min_{v\in V\setminus\{0\}}(p-2)\,G(v)+o(|p-2|).
\]

\emph{Lower bound for $\lambda^\chi_{k+m-1}$.} Fix $v_0\in V$ with
$\|v_0\|_2=1$ and let $w_1,\dots,w_N$, $N=k+m-2$, be the functions
$e_1,\dots,e_{k-1}$ together with an orthonormal basis of the orthogonal
complement of $v_0$ in $V$. The remaining eigenfunctions are $v_0$ and
$e_j$, $j\ge k+m$. Since $\lambda^\chi_{k+m}(2)>\lambda^*$, we have
$\lambda_0=\lambda^*$ and $E=\R v_0$. By~\ref{F3} and
Proposition~\ref{pfA:lower},
\[
\lambda^\chi_{k+m-1}(p)\ \ge\ \lambda^*+(p-2)\,G(v_0)+o(|p-2|).
\]
Choosing $v_0$ as a maximizer of $G$ on the unit sphere of $V$ we get the
lower bound for $p>2$, and choosing a minimizer we get it for $p<2$.
\end{proof}

\begin{proposition}[Slopes are critical values of $G$]\label{prop:slopes}
Assume that $\Omega$ has property \ref{L}, and let $\lambda^*$ be an eigenvalue
of the Laplacian in $\Omega$ with eigenspace $V$. Let $p_i\to2$, $p_i\ne2$, and
let $(\lambda_i,u_i)$ be normalized eigenpairs of the $p_i$-Laplacian with
$\lambda_i\to\lambda^*$. Then, for a subsequence, $u_i\to v$ in $H^1_0(\Omega)$,
where $v\in V$ has $\|v\|_2=1$ and is a critical point of $G$ on
$V\setminus\{0\}$, and
\[
\frac{\lambda_i-\lambda^*}{p_i-2}\longrightarrow G(v).
\]
\end{proposition}

\begin{proof}
For $v,w\in V$ let
$B(v,w)=\int_\Omega\ln|\nabla v|\,\nabla v\cdot\nabla w-\lambda^*\int_\Omega v\ln|v|\,w$,
with $\xi\ln|\xi|=0$ at $\xi=0$. The function $|\xi|^2\ln|\xi|$ is of class
$C^1$, with gradient $(2\ln|\xi|+1)\xi$, and the elements of $V$ are Lipschitz.
Since $\int\nabla v\cdot\nabla w=\lambda^*\int vw$ for $v,w\in V$, we obtain
that $G$ is of class $C^1$ on $V\setminus\{0\}$ and, if $\|v\|_2=1$,
\begin{equation}\label{eq:dG}
G(v)=B(v,v),\qquad G'(v)[w]=2\Big(B(v,w)-G(v)\int_\Omega vw\Big)\quad(w\in V).
\end{equation}

Let $t_i=p_i-2$. By \ref{L} the functions $u_i$ and $\nabla u_i$ are bounded
independently of $i$, and for $\xi$ in a bounded set
$|(|\xi|^{t_i}-1)\xi|\le C|t_i|$. For a subsequence, $u_i\to v$ uniformly and
weakly in $H^1_0(\Omega)$, and $\|v\|_2=1$. Passing to the limit in the equation,
$-\Delta v=\lambda^*v$, so $v\in V$. Moreover
$\int|\nabla u_i|^2=\lambda_i+O(|t_i|)\to\lambda^*=\int|\nabla v|^2$, so the
convergence is strong in $H^1_0(\Omega)$ and, for a further subsequence,
$\nabla u_i\to\nabla v$ almost everywhere. Let $w\in V$. We test the equation of $u_i$ with $w$
and subtract $\int\nabla u_i\cdot\nabla w=\lambda^*\int u_iw$. Dividing by $t_i$,
\[
\int_\Omega\frac{|\nabla u_i|^{t_i}-1}{t_i}\nabla u_i\cdot\nabla w
-\lambda_i\int_\Omega\frac{|u_i|^{t_i}-1}{t_i}u_iw=\frac{\lambda_i-\lambda^*}{t_i}\int_\Omega u_iw .
\]
The integrands on the left-hand side are bounded, and
$t_i^{-1}(|\xi_i|^{t_i}-1)\xi_i\to\xi\ln|\xi|$ if $\xi_i\to\xi$. By dominated
convergence the left-hand side tends to $B(v,w)$. Taking $w=v$ we get
$(\lambda_i-\lambda^*)/t_i\to B(v,v)=G(v)$, and then
$B(v,w)=G(v)\int vw$ for every $w\in V$, that is, $G'(v)=0$ by \eqref{eq:dG}.
\end{proof}

So, near a multiple eigenvalue $\lambda^*$, all the limit slopes of eigenvalues, LS
or not, are critical values of $G$ on $V$.

\section{Below \texorpdfstring{$\Lambda$}{Lambda} the spectrum is discrete}\label{sec:pos}

In this section we show that, for $p$ close to $2$ and below a fixed level, the spectrum
of the $p$-Laplacian is finite if the critical points of $G$ on the eigenspaces of the
Laplacian are nondegenerate. This always holds if the eigenvalues of the Laplacian are simple, and
then all the eigenvalues are simple and LS. We also show that, without this condition, the spectrum has measure zero if the multiplicities are at most $3$. As in the introduction, let $(e_j)_{j\ge1}$ be an $L^2$-orthonormal basis of Dirichlet
eigenfunctions of the Laplacian in $\Omega$, with eigenvalues
$\lambda_1<\lambda_2\le\cdots$, so that $\lambda_j=\lambda_j(2)$, and let
$\sigma(-\Delta)$ be the set of these eigenvalues.

For $\lambda^*\in\sigma(-\Delta)$ we denote by $V$ its eigenspace, by
$S(V)=\{v\in V:\|v\|_2=1\}$ its unit sphere, and by $d^*$ the distance from $\lambda^*$ to
$\sigma(-\Delta)\setminus\{\lambda^*\}$. We call \emph{cluster of
$\lambda^*$} the set of the normalized eigenpairs $(\lambda,u)$ of the
$p$-Laplacian with $|\lambda-\lambda^*|\le d^*/2$. For $p=2$ it is the set of the pairs
$(\lambda^*,v)$ with $v\in S(V)$. The numbers $\lambda$ of these pairs are the eigenvalues of the cluster.

\subsection{Consequences of the main theorems}
In this section we prove Theorems~\ref{thm:main}, \ref{thm:morse} and~\ref{thm:null}. We begin with some comments and consequences. In Theorem~\ref{thm:main} the only assumption is the simplicity of the eigenvalues of the Laplacian. If they are
multiple the eigenvalues of the $p$-Laplacian need be neither LS nor simple, as we will see in
Section~\ref{sec:noLS}. The condition of Theorem~\ref{thm:morse} is natural because, by Proposition~\ref{prop:slopes}, the
eigenfunctions of the cluster of $\lambda^*$ converge, as $p\to2$, to critical points of $G$ on
$S(V)$. If $\lambda^*$ is simple, then $S(V)$ has two points and there is nothing to assume. If it is
double, in Theorem~\ref{thm:count} we count the eigenvalues of the cluster, and we apply the result to the
square and to two other rectangles.

A critical point which is moved by a continuous group of isometries of $\Omega$ is always degenerate, because its orbit consists of critical points. The simplest case
is the disk, where $G$ is constant on $S(V)$, and it can be solved with the same proof.

\begin{corollary}[The disk]\label{cor:disk}
Let $\Omega\subset\R^2$ be a disk and $\Lambda\notin\sigma(-\Delta)$. For $p\ne2$ close to $2$ the set
$\sigma_p(\Omega)\cap[0,\Lambda)$ is finite and all its elements are LS eigenvalues, one for each eigenvalue
of the Laplacian below $\Lambda$. If $\lambda_k=\lambda_{k+1}<\Lambda$, then
$\lambda_k(p)=\lambda_{k+1}(p)$, and the normalized eigenfunctions of this eigenvalue are the
rotations of one of them.
\end{corollary}

For the second eigenvalue the same argument works in every dimension.

\begin{corollary}[The ball]\label{cor:ball}
Let $\Omega\subset\R^n$, $n\ge2$, be a ball, let $\Omega^+$ be a half-ball and $\Lambda\in(\lambda_2,\lambda_{n+2})$. For $p$ close to $2$,
$\sigma_p(\Omega)\cap[0,\Lambda)=\{\lambda_1(p),\lambda_2(p)\}$ and
\[
\lambda_2(p)=\dots=\lambda_{n+1}(p)=\lambda_1(p;\Omega^+).
\]
The eigenfunctions of this eigenvalue are the multiples of the rotations of the extension by odd reflection of the first eigenfunction of $\Omega^+$.
\end{corollary}

For every $p>1$ it is known that $\lambda_2(p)\le\dots\le\lambda_{n+1}(p)\le\lambda_1(p;\Omega^+)$, see~\cite{ABP18}, and that the second eigenfunctions are not radial, see~\cite{ADS16}. That they are antisymmetric was
conjectured in~\cite[Remark~4.2]{ADS16}. In the case of the disk, Kawohl~\cite[Section~5]{Kaw11} conjectured that their nodal line is a diameter.

In boxes we can also identify the eigenvalues and the eigenfunctions in Theorem~\ref{thm:main}. In a box, \eqref{S}
holds for every $\Lambda>\lambda_1$, $\Lambda\notin\sigma(-\Delta)$, with the corresponding $N$, if
the numbers $a_i^{-2}$ are linearly independent over the rationals.

\begin{corollary}[Boxes]\label{cor:box}
Let $\Omega=Q$ be a box in Theorem~\ref{thm:main}, and let $Q'_k$ be the cell of the mode
$e_k$, $k\le N$. Then, for $p$ close to $2$, $\lambda_k(p;Q)=\lambda_1(p;Q'_k)$, and its
eigenfunctions are the multiples of the extension by odd reflections of the first
eigenfunction of $Q'_k$. In particular they have the same nodal set as $e_k$.
\end{corollary}

\begin{proof}
By Corollary~\ref{cor:deriv}(ii), $\lambda_1(p;Q'_k)$ is an eigenvalue of $Q$ which tends to
$\lambda_k$ as $p\to2$. For $p$ close to $2$ it is smaller than $\Lambda$, so it is one of
the numbers $\lambda_j(p;Q)$, $j\le N$. Since $\lambda_j(p;Q)\to\lambda_j$ by
Corollary~\ref{cor:deriv}(i), and $\lambda_1,\dots,\lambda_N$ are different, it is
$\lambda_k(p;Q)$. By Lemma~\ref{lem:reflection} the reflection of the first eigenfunction of
$Q'_k$ is one of its eigenfunctions, and the eigenvalue is simple. Finally, the first
eigenfunction does not vanish in $Q'_k$, so the zero set of its reflection in $Q$ consists
of the walls between the cells, and it is the nodal set of $e_k$.
\end{proof}

For a generic domain of class $C^q$, $q>n$, all the eigenvalues of the Laplacian are
simple. This goes back to Uhlenbeck~\cite{Uhl76}; the statement that we use is contained
in~\cite[Theorem~3.1]{PZ26}. Hence we obtain the following.

\begin{corollary}[Generic domains]\label{cor:generic}
Let $q>n\ge2$ be an integer, let $\mathcal M$ be a smooth compact connected $n$-manifold with
boundary which can be embedded in $\R^n$, and let
$\operatorname{Emb}^q(\mathcal M,\R^n)$ be the space of its embeddings of class
$C^q$. There is a residual subset of $\operatorname{Emb}^q(\mathcal M,\R^n)$ such that,
if $\Omega$ is the interior of the image of one of its elements, then for every
$\Lambda>0$ which is not an eigenvalue of the Laplacian in $\Omega$ there is
$\delta=\delta(\Lambda,\Omega)>0$ such that, for $0<|p-2|<\delta$, the set
$\sigma_p(\Omega)\cap[0,\Lambda)$ is finite and consists of simple LS eigenvalues.
\end{corollary}

These domains are of class $C^{1,1}$, and \eqref{S} holds for every $\Lambda>\lambda_1$ which is not an
eigenvalue. If $\Lambda<\lambda_1$ the set is empty for $p$ close to $2$, because
$\lambda_1(p)\to\lambda_1$. For the second eigenvalue we only need that $\lambda_2$ is
simple: we take $\lambda_2<\Lambda<\lambda_3$ in Theorem~\ref{thm:main}, and
$\lambda_2(p)$ is the only eigenvalue in $(\lambda_1(p),\Lambda)$.

\begin{corollary}\label{cor:lambda2}
Let $\Omega\subset\R^n$, $n\ge2$, be a bounded domain which is convex or of class $C^{1,\alpha}$, such that the
second eigenvalue of the Laplacian is simple. Then, for $p$ close to $2$, the second
eigenvalue $\lambda_2(p;\Omega)$ of the $p$-Laplacian is simple and isolated.
\end{corollary}

Recall that, in general, it is not known whether $\lambda_2(p)$ is isolated. In a box,
$\lambda_2$ is simple if the largest side is attained only once, and then the eigenfunctions
of $\lambda_2(p)$ are odd with respect to the hyperplane which bisects the
largest side. There is no contradiction with
Theorem~\ref{thm:bobkov}, because the quantifiers are in the opposite order.
There $p$ is fixed and the rectangle tends to the square, while here the
rectangle is fixed and $p\to2$. In fact, fix $\Lambda\in(5\pi^2,8\pi^2)$, so that \eqref{S}
holds in $R_a$ for $a>1$ close to $1$. Then $\delta(\Lambda,R_a)\to0$ as $a\to1^+$: given
$p_0>2$ close to $2$, for $a>1$ close to $1$ the $p_0$-Laplacian has a non-LS
eigenvalue in $R_a$ below $\Lambda$, so $\delta(\Lambda,R_a)\le p_0-2$.

\begin{remark}\label{rem:cluster}
Each cluster is studied separately. So, if $\lambda_k$ is a simple eigenvalue of the Laplacian in one of
these domains, even if there are multiple eigenvalues below it, then for $p$ close to $2$ the only
eigenvalue of the $p$-Laplacian at distance at most $d^*/2$ from $\lambda_k$ is
$\lambda_k(p)$, and it is simple.
Together with Proposition~\ref{pfB:prop-struct}(a), this shows that in these domains, for every $\Lambda$ and for $p$ close to $2$, the non-LS eigenvalues below
$\Lambda$ can only appear near multiple eigenvalues of the Laplacian.
\end{remark}

\subsection{The hypothesis on the gradient}
The $p$-Laplacian degenerates where the gradient vanishes, and the difficulty
is to control the set where the gradient is small. We isolate what we need in the following
property of an eigenvalue $\lambda^*$ of the Laplacian.
\begin{enumerate}[label=\textup{(N)},ref=\textup{(N)},leftmargin=*]
\item\label{N} There are $\gamma\in(0,1]$, $\delta_0>0$ and $C_N$ such that,
if $|p-2|<\delta_0$ and $(\lambda,u)$ is an eigenpair of the cluster of $\lambda^*$, then
\[
\int_\Omega|\nabla u|^{-\gamma}\,dx\le C_N .
\]
\end{enumerate}

\begin{theorem}\label{thm:cond}
Assume that $\Omega$ has property \ref{L} and that $\lambda^*\in\sigma(-\Delta)$ has property
\ref{N}. Let $v\in S(V)$ be a nondegenerate critical point of $G$. Then there are
$\eta,\delta>0$ such that, for $0<|p-2|<\delta$, the cluster of $\lambda^*$ contains at most one
eigenpair $(\lambda,u)$ with $\|u-v\|_2<\eta$.
\end{theorem}

Hypothesis \ref{N} is a quantitative form of unique continuation, uniform as
$p\to2$. If $-\Delta_pu=f$ with $f$ bounded away from zero, estimates of this kind are due to
Damascelli and Sciunzi~\cite{DS04}, who test the linearized equation with negative powers of the gradient. An eigenfunction
changes sign, and near its nodal set that argument does not apply. For the $p$-Laplace equation in
dimension $n\ge3$ even the qualitative unique continuation is an open problem,
see~\cite{GM14}, and \cite{Mer26} for the case of axially symmetric solutions. However, for $p$ close to $2$ the eigenfunctions of the cluster
inherit it from those of the Laplacian.

\begin{proposition}[Small gradients]\label{prop:grad}
Let $\Omega$ be a bounded domain which is convex or of class $C^{1,\alpha}$. Then every
$\lambda^*\in\sigma(-\Delta)$ has property \ref{N}.
\end{proposition}

We first prove Theorem~\ref{thm:cond}, by linearizing the equation between two eigenfunctions of
the same cluster. Linearizations with the weight $|\nabla u|^{p-2}$ were used before to study
positive solutions, for instance by Aftalion and Pacella~\cite{AP04}. Then we deduce Theorems~\ref{thm:main}, \ref{thm:morse} and~\ref{thm:null} and
Corollaries~\ref{cor:disk} and~\ref{cor:ball} from Proposition~\ref{prop:grad}, which is proved in the last two subsections.

\subsection{The \texorpdfstring{$p$}{p}-Laplacian as a perturbation}
In what follows we assume \ref{L}, we fix $\lambda^*\in\sigma(-\Delta)$, with $V$ and $d^*$ as above, $p\in[\frac32,3]$ and $t=p-2$.
We fix $\Lambda'\ge\lambda^*+d^*+1$, so that all the eigenpairs
of the cluster have $\lambda\le\Lambda'$. By
\ref{L} with $f=0$ there is $M_0\ge1$ such that
\[
\|u\|_\infty\le M_0,\qquad\|\nabla u\|_\infty\le M_0
\]
for every normalized eigenpair $(\lambda,u)$ with $\lambda\le\Lambda'$. This includes the case $p=2$, and in particular $u\in S(V)$. Hence $u\in W^{1,q}_0(\Omega)$ for every
$q<\infty$. We denote by $C$ and $c$ positive constants which depend only on
$\Omega$, $\lambda^*$ and $\Lambda'$. Let
\[
h_p(\xi)=\xi-|\xi|^{p-2}\xi\quad(\xi\in\R^n),\qquad\eta_p(s)=s-|s|^{p-2}s\quad(s\in\R).
\]
Since $|\xi|\,\big|1-|\xi|^{t}\big|\le|t|\,|\xi|\,|\ln|\xi||\max\{1,|\xi|^t\}$ and
$t\ge-\frac12$, we have
\begin{equation}\label{pfB:hp}
|h_p(\xi)|\le C|t|\quad\text{if }|\xi|\le M_0,\qquad|\eta_p(s)|\le C|t|\quad\text{if }|s|\le M_0 .
\end{equation}

\begin{lemma}[Residual identity]\label{pfB:lem-res}
Let $(\lambda,u)$ be a normalized eigenpair with $\lambda\le\Lambda'$. Then,
for every $\psi\in H^1_0(\Omega)$,
\begin{equation}\label{pfB:eq-res}
\int_\Omega\nabla u\cdot\nabla\psi-\lambda\int_\Omega u\psi=\rho_u(\psi):=\int_\Omega h_p(\nabla u)\cdot\nabla\psi-\lambda\int_\Omega\eta_p(u)\psi,
\end{equation}
and $|\rho_u(\psi)|\le C|t|\,\|\nabla\psi\|_2$. Moreover
$\big|\|u\|_2^2-1\big|\le C|t|$, and $\int_\Omega|u|^s\ge c>0$ for every
$s\in[\frac32,3]$.
\end{lemma}

\begin{proof}
For $\psi\in W^{1,p}_0(\Omega)$, \eqref{pfB:eq-res} is the eigenvalue
equation. All the integrands are bounded multiples of
$|\nabla\psi|$ and $|\psi|$, so by density \eqref{pfB:eq-res} holds for
$\psi\in H^1_0(\Omega)$. The bound for $\rho_u$ follows from
\eqref{pfB:hp} and Poincar\'e's inequality, and the estimate of
$\|u\|_2$ from $\int|u|^p=1$ and $|\tau^p-\tau^2|\le C|t|$ for
$0\le\tau\le M_0$. Finally, $1=\int|u|^p\le M_0^{p-s}\int|u|^s$ if $s\le p$,
and $1=\int|u|^p\le|\Omega|^{1-p/s}\big(\int|u|^s\big)^{p/s}$ if $s>p$.
\end{proof}

With the residual identity we can localize the eigenvalues and describe the
eigenfunctions.

\begin{proposition}[Localization and structure]\label{pfB:prop-struct}
Let $(\lambda,u)$ be a normalized eigenpair with $\lambda\le\Lambda'$.
\begin{enumerate}[label=\textup{(\alph*)}]
\item $\operatorname{dist}(\lambda,\sigma(-\Delta))\le C|t|$.
\item Let $\lambda^*\in\sigma(-\Delta)$ with eigenspace $V$,
$d^*=\operatorname{dist}(\lambda^*,\sigma(-\Delta)\setminus\{\lambda^*\})$, and
assume $|\lambda-\lambda^*|\le d^*/2$. Write $u=v+r$ with $v\in V$ and
$r\perp V$ in $L^2$. Then, with $C$ depending also on $\lambda^*$,
\[
\|\nabla r\|_2\le C|t|,\qquad\big|\|v\|_2-1\big|\le C|t|,\qquad|\lambda-\lambda^*|\le C|t|.
\]
\end{enumerate}
\end{proposition}

\begin{proof}
Let $u=\sum_jc_je_j$. For $\psi=\sum_j\psi_je_j\in H^1_0(\Omega)$ the
left-hand side of \eqref{pfB:eq-res} is $\sum_j(\lambda_j-\lambda)c_j\psi_j$.

(a) Take $\psi=\sum_j\operatorname{sgn}(\lambda_j-\lambda)c_je_j$, so that
$\|\nabla\psi\|_2=\|\nabla u\|_2\le C$. Then
$\operatorname{dist}(\lambda,\sigma(-\Delta))\|u\|_2^2\le\sum_j|\lambda_j-\lambda|c_j^2=\rho_u(\psi)\le C|t|$,
and $\|u\|_2^2\ge c$ by Lemma~\ref{pfB:lem-res}.

(b) For $\lambda_j\ne\lambda^*$ we have $|\lambda_j-\lambda|\ge c_0\lambda_j$
with $c_0=\min\{\frac12,d^*/(4\lambda^*+2d^*)\}$: if $\lambda_j\ge2\lambda$, then
$\lambda_j-\lambda\ge\lambda_j/2$, and otherwise $|\lambda_j-\lambda|\ge d^*/2$
and $\lambda_j<2\lambda^*+d^*$. Taking
$\psi=\sum_{\lambda_j\ne\lambda^*}\operatorname{sgn}(\lambda_j-\lambda)c_je_j$,
for which $\|\nabla\psi\|_2=\|\nabla r\|_2$, we get
$c_0\|\nabla r\|_2^2\le\rho_u(\psi)\le C|t|\|\nabla r\|_2$. The second
inequality follows from $\|v\|_2^2=\|u\|_2^2-\|r\|_2^2$ and
Lemma~\ref{pfB:lem-res}. Finally, with $\psi=v$ the left-hand side of
\eqref{pfB:eq-res} is $(\lambda^*-\lambda)\|v\|_2^2$, and
$|\rho_u(v)|\le C|t|\|\nabla v\|_2$.
\end{proof}

In particular, if $(\lambda,u)$ belongs to the cluster of $\lambda^*$ and $|t|$ is small, then
\begin{equation}\label{pfB:eq-close}
\|\nabla(u-v)\|_2\le C|t|\qquad\text{for some }v\in S(V).
\end{equation}

\subsection{Proof of Theorem~\ref{thm:cond}}
Let $\varphi(\xi)=|\xi|^{p-2}\xi$. For
two normalized eigenfunctions $u,u'$ of the cluster, let $u_s=u'+s(u-u')$, $0\le s\le1$, and
\[
m=\int_0^1|\nabla u_s|^{p-2}\,ds,\qquad c=(p-1)\int_0^1|u_s|^{p-2}\,ds,\qquad
A=\int_0^1D\varphi(\nabla u_s)\,ds .
\]
Since $D\varphi(\xi)=|\xi|^{p-2}\big(I+(p-2)\,\xi\otimes\xi/|\xi|^2\big)$ has
eigenvalues $|\xi|^{p-2}$ and $(p-1)|\xi|^{p-2}$, wherever $m<\infty$ the
matrix $A$ is symmetric and
\begin{equation}\label{pfB:eq-A}
\min\{1,p-1\}\,m\,I\le A\le\max\{1,p-1\}\,m\,I,\qquad
\varphi(\nabla u)-\varphi(\nabla u')=A\,\nabla(u-u'),
\end{equation}
and $|u|^{p-2}u-|u'|^{p-2}u'=c\,(u-u')$ wherever $c<\infty$. For $p<2$ the
integrands are singular where $\nabla u_s=0$ or $u_s=0$, but they are
integrable in $s$ unless the segment is reduced to the point $0$.

The bound in \ref{N} concerns only the gradient. A bound for the function
itself follows from it.

\begin{lemma}[Only the gradient matters]\label{pfB:lem-upart}
Let $\gamma\in(0,1]$ and let $(\lambda,u)$ be a normalized eigenpair with
$p\in[\frac32,3]$, $\lambda\le\Lambda'$ and
$\int_\Omega|\nabla u|^{-\gamma}\le C_N$. Then $u\ne0$ and $\nabla u\ne0$
almost everywhere, and $\int_\Omega|u|^{-\gamma/8}\le C$, with $C$ depending
only on $\Omega$, $\Lambda'$ and $C_N$.
\end{lemma}

\begin{proof}
Let $0<b<1$ and $\varepsilon>0$. The function
$\psi=u(u^2+\varepsilon^2)^{-b/2}$ is Lipschitz and vanishes on
$\partial\Omega$, and
$\nabla\psi=\nabla u\,(u^2+\varepsilon^2)^{-b/2}\big(1-b u^2/(u^2+\varepsilon^2)\big)$.
Testing the equation with $\psi$ and letting $\varepsilon\to0$ (by monotone
convergence, and recalling that $\nabla u=0$ almost everywhere in
$\{u=0\}$), we get
\[
\int_{\{u\ne0\}}|\nabla u|^p|u|^{-b}\le\frac{\lambda}{1-b}\int_\Omega|u|^{p-b}\le\frac{C}{1-b}.
\]
By assumption $\nabla u\ne0$ almost everywhere, hence $u\ne0$ almost
everywhere. By H\"older's inequality, for $0<\vartheta<1$,
\[
\int_\Omega|u|^{-b\vartheta}=\int_\Omega\big(|\nabla u|^p|u|^{-b}\big)^{\vartheta}|\nabla u|^{-p\vartheta}\le\Big(\int_\Omega|\nabla u|^p|u|^{-b}\Big)^{\vartheta}\Big(\int_\Omega|\nabla u|^{-p\vartheta/(1-\vartheta)}\Big)^{1-\vartheta}.
\]
We take $b=\frac12$ and $\vartheta=\gamma/(p+\gamma)$, so that
$p\vartheta/(1-\vartheta)=\gamma$ and
$b\vartheta=\gamma/(2p+2\gamma)\ge\gamma/8$. Then
$\int_\Omega|u|^{-b\vartheta}\le C$, and $|u|^{-\gamma/8}\le1+|u|^{-b\vartheta}$.
\end{proof}

\begin{lemma}[The coefficients]\label{pfB:lem-NNq}
Assume \ref{N}. For every $q<\infty$ there are $\delta_q>0$ and $C_q$ such that, if $0<|t|<\delta_q$ and $u,u'$ are
eigenfunctions of the cluster, then $m$ and $c$ are finite almost everywhere and
\[
\|m^{-1}\|_q+\big\|t^{-1}(A-I)\big\|_q+\big\|t^{-1}(c-1)\big\|_q\le C_q .
\]
\end{lemma}

\begin{proof}
Fix $x$ and let
$\xi=\nabla u(x)$, $\xi'=\nabla u'(x)$, $\xi_s=\xi'+s(\xi-\xi')$ and
$a=\max\{|\xi|,|\xi'|\}\ge|\xi'|$. Recall that $|\xi_s|\le M_0$. We claim that
\begin{equation}\label{eq:segment}
\int_0^1|\xi_s|^{-\varepsilon}\,ds\le4a^{-\varepsilon}\qquad\text{if }0<\varepsilon\le\tfrac12 .
\end{equation}
Let $\ell=|\xi-\xi'|$. If $\ell\le a/2$, then $|\xi_s|\ge a-\ell\ge a/2$ for all $s$. If $\ell>a/2$, let $s_0\in\R$ be the
parameter of the point of the line $\{\xi_s\}$ closest to the origin. Then
$|\xi_s|\ge|s-s_0|\ell\ge|s-s_0|a/2$, and
$\int_0^1|\xi_s|^{-\varepsilon}ds\le(a/2)^{-\varepsilon}\int_0^1|s-s_0|^{-\varepsilon}ds\le(a/2)^{-\varepsilon}\frac{2^\varepsilon}{1-\varepsilon}\le4a^{-\varepsilon}$.

For $m^{-1}$, if $t<0$ then $m\ge M_0^{-1/2}$. If $t>0$, by Jensen's inequality and \eqref{eq:segment},
$m^{-1}\le\int_0^1|\xi_s|^{-t}ds\le4|\nabla u'|^{-t}$. On the other hand
\[
A-I=\int_0^1\Big((|\xi_s|^t-1)I+t|\xi_s|^t\,\frac{\xi_s\otimes\xi_s}{|\xi_s|^2}\Big)ds,
\]
and $|\tau^t-1|\le|t|\,|\ln\tau|\max\{1,\tau^t\}\le C_\varepsilon|t|\,\tau^{-\varepsilon}$ if $0<\tau\le M_0$ and
$|t|\le\varepsilon/2$. So \eqref{eq:segment} gives $|A-I|\le C_\varepsilon|t|\,|\nabla u'|^{-\varepsilon}$ and, by the same argument in one variable,
$|c-1|\le C_\varepsilon|t|\,|u'|^{-\varepsilon}$. By \ref{N} and Lemma~\ref{pfB:lem-upart} it is enough to take
$\varepsilon=\gamma/(8q)$.
\end{proof}

\begin{lemma}\label{lem:C2}
Assume \ref{N}. Then $G$ is of class $C^2$ on $V\setminus\{0\}$ and, if $v\in S(V)$ is a critical point and
$z,w\in V$ are orthogonal to $v$ in $L^2$,
\begin{multline}\label{eq:hess}
\tfrac12G''(v)[z,w]=\int_\Omega\Big(\ln|\nabla v|\,\nabla z\cdot\nabla w+\frac{(\nabla v\cdot\nabla z)(\nabla v\cdot\nabla w)}{|\nabla v|^2}\Big)\\
-\lambda^*\int_\Omega(\ln|v|+1)\,zw-G(v)\int_\Omega zw .
\end{multline}
\end{lemma}

\begin{proof}
Let $B(v,w)$ be as in the proof of Proposition~\ref{prop:slopes}. The map $\xi\mapsto\xi\ln|\xi|$ is absolutely continuous on
segments, and its derivative at $\xi\ne0$ is $\ln|\xi|\,I+\xi\otimes\xi/|\xi|^2$. By \ref{N} with $p=2$, by
\eqref{eq:segment}, and by the homogeneity, the integrals of its norm on the segment between $\nabla v$ and $\nabla v'$, $v,v'\in V$, are bounded
in $L^q(\Omega)$ for every $q<\infty$ if $v,v'$ are in a compact subset of $V\setminus\{0\}$, and the same
is true for $s\mapsto s\ln|s|$. As $\nabla v\ne0$ and $v\ne0$ almost everywhere, Vitali's theorem shows that
$B(\cdot,w)$ is of class $C^1$ on $V\setminus\{0\}$, and that it can be differentiated under the integral sign. On $V\setminus\{0\}$ we have
$G(v)=\|v\|_2^{-2}B(v,v)$ and, as $\int\nabla v\cdot\nabla w=\lambda^*\int vw$,
\[
G'(v)[w]=2\|v\|_2^{-2}\Big(B(v,w)-G(v)\int_\Omega vw\Big).
\]
So $G$ is of class $C^2$. We differentiate this formula in the direction $z$ at a critical point $v$ with $\|v\|_2=1$, where
$B(v,\cdot)=G(v)\int v\,\cdot$. The derivative of the factor $\|v\|_2^{-2}$ is multiplied by $0$, and that of $G(v)$ by $\int vw=0$. What remains is \eqref{eq:hess}.
\end{proof}

\begin{proof}[Proof of Theorem~\ref{thm:cond}]
If the theorem is false there are $p_n\to2$, $p_n\ne2$, and two different eigenpairs $(\lambda_n,u_n)$ and
$(\lambda_n',u_n')$ of the $p_n$-Laplacian in the cluster of $\lambda^*$ such that $u_n\to v$ and $u_n'\to v$ in
$L^2(\Omega)$. Then
\[
v_n:=u_n-u_n'\ne0,
\]
since $u_n=u_n'$ would give $\lambda_n=\lambda_n'$. We write $t_n=p_n-2$ and
$m_n,c_n,A_n$ for the functions defined above, associated with $u_n$ and
$u_n'$.

\step{Step 1: convergence of the coefficients} By \eqref{pfB:eq-close} and Proposition~\ref{pfB:prop-struct}(b),
$u_n,u_n'\to v$ in $H^1_0(\Omega)$ and $\lambda_n,\lambda_n'\to\lambda^*$. By
\ref{L} and the Arzel\`a--Ascoli theorem the convergence is also uniform
in $\overline\Omega$. Passing to a subsequence,
$\nabla u_n,\nabla u_n'\to\nabla v$ almost everywhere. By \ref{N} with $p=2$ and Lemma~\ref{pfB:lem-upart}, $v\ne0$ and
$\nabla v\ne0$ almost everywhere. At a point $x$ where $\nabla u_n(x),\nabla u_n'(x)\to\nabla v(x)\ne0$ the segments between
$\nabla u_n(x)$ and $\nabla u_n'(x)$ shrink to $\nabla v(x)$, so $t_n^{-1}(A_n-I)$ converges to the matrix below, and we argue in the same way with $c_n$. Together with
Lemma~\ref{pfB:lem-NNq} (applied with $2q$ in place of $q$) and Vitali's theorem, this gives, for
every $q<\infty$,
\begin{equation}\label{pfB:eq-coef}
\frac{A_n-I}{t_n}\to\ln|\nabla v|\,I+\frac{\nabla v\otimes\nabla v}{|\nabla v|^2},\qquad
\frac{c_n-1}{t_n}\to\ln|v|+1\qquad\text{in }L^q(\Omega).
\end{equation}
In particular $A_n\to I$ and $c_n\to1$ in $L^q(\Omega)$. Moreover, by \eqref{pfB:hp},
\begin{equation}\label{pfB:eq-unif}
|u_n'|^{p_n-2}u_n'\to v,\qquad
b_n:=p_n\int_0^1|u_{n,s}|^{p_n-2}u_{n,s}\,ds\to2v\qquad\text{uniformly in }\overline\Omega,
\end{equation}
where $u_{n,s}=u_n'+s(u_n-u_n')$.

\step{Step 2: the linearized equation} Subtracting the equations of $u_n$
and $u_n'$ and using \eqref{pfB:eq-A}, for every Lipschitz function $\psi$ in
$\overline\Omega$ vanishing on $\partial\Omega$,
\begin{equation}\label{pfB:eq-lin}
\int_\Omega A_n\nabla v_n\cdot\nabla\psi=\lambda_n\int_\Omega c_nv_n\psi+(\lambda_n-\lambda_n')\int_\Omega|u_n'|^{p_n-2}u_n'\,\psi .
\end{equation}
The eigenvalue equations hold for such $\psi$ because
$|\nabla u_n|^{p_n-2}\nabla u_n$ is bounded. Let
\[
E_n^2=\int_\Omega A_n\nabla v_n\cdot\nabla v_n+\int_\Omega v_n^2,\qquad z_n=\frac{v_n}{E_n},\qquad\mu_n=\frac{\lambda_n-\lambda_n'}{E_n}.
\]
Here $0<E_n<\infty$, since $v_n\ne0$ and
$A_n\nabla v_n\cdot\nabla v_n=(\varphi(\nabla u_n)-\varphi(\nabla u_n'))\cdot\nabla v_n$
is bounded and nonnegative. Thus
\begin{equation}\label{pfB:eq-norm}
\int_\Omega A_n\nabla z_n\cdot\nabla z_n+\int_\Omega z_n^2=1 .
\end{equation}

\step{Step 3: compactness} Fix $s$ with $\frac{2n}{n+2}<s<2$, so that
$W^{1,s}_0(\Omega)$ is compactly embedded in $L^r(\Omega)$ for every
$r<s^*=\frac{ns}{n-s}$, and $s^*>2$. By \eqref{pfB:eq-A} and
\eqref{pfB:eq-norm}, $\int m_n|\nabla z_n|^2\le2$, and by H\"older's
inequality
\[
\int_\Omega|\nabla z_n|^s\le\Big(\int_\Omega m_n|\nabla z_n|^2\Big)^{s/2}\Big(\int_\Omega m_n^{-s/(2-s)}\Big)^{(2-s)/2}\le C
\]
by Lemma~\ref{pfB:lem-NNq}. Passing to a subsequence, $z_n\rightharpoonup z$ weakly in
$W^{1,s}_0(\Omega)$ and $z_n\to z$ in $L^r(\Omega)$ for every $r<s^*$, in
particular in $L^2(\Omega)$.

\step{Step 4: the limit is in $V$} We take $\psi=e_j$ in
\eqref{pfB:eq-lin}, which is allowed by \ref{L}, and divide by $E_n$:
\begin{equation}\label{pfB:eq-linz}
\int_\Omega\nabla z_n\cdot\nabla e_j+\int_\Omega(A_n-I)\nabla z_n\cdot\nabla e_j=\lambda_n\int_\Omega c_nz_ne_j+\mu_n\int_\Omega|u_n'|^{p_n-2}u_n'\,e_j .
\end{equation}
The second term is bounded by
$\|\nabla e_j\|_\infty\|A_n-I\|_{s'}\|\nabla z_n\|_s\to0$, and $c_nz_n\to z$ in
$L^1(\Omega)$ by \eqref{pfB:eq-coef}. The same is true if $e_j$ is replaced by $v$. Then the last integral tends to
$\int v^2=1$ by \eqref{pfB:eq-unif}, and all the other terms are bounded.
Hence $(\mu_n)$ is bounded and, passing to a subsequence, $\mu_n\to\mu$.
Since $e_j$ and $\nabla e_j$ are bounded, the identity
$\int\nabla\psi\cdot\nabla e_j=\lambda_j\int\psi e_j$ extends by density
from $\psi\in C^\infty_c(\Omega)$ to $\psi\in W^{1,s}_0(\Omega)$. Letting $n\to\infty$ in
\eqref{pfB:eq-linz},
\[
(\lambda_j-\lambda^*)\int_\Omega ze_j=\mu\int_\Omega ve_j\qquad\text{for all }j\ge1 .
\]
Since $v\in V$, $v\ne0$, we get $\mu=0$, and $z\in L^2(\Omega)$ is orthogonal to every $e_j$ with
$\lambda_j\ne\lambda^*$. Therefore $z\in V$.

\step{Step 5: $z=0$} Since $\int|u_n|^{p_n}=\int|u_n'|^{p_n}=1$ and
$|a|^p-|a'|^p=p\int_0^1|a_s|^{p-2}a_s\,ds\,(a-a')$ with $a_s=a'+s(a-a')$, we
have $\int b_nv_n=0$, that is, $\int b_nz_n=0$. By \eqref{pfB:eq-unif}, $\int vz=0$. If $\lambda^*$ is simple, this gives $z=0$. In general
we have to go to the next order. Let $w\in V$. We divide \eqref{pfB:eq-lin}, with $\psi=w$, by $E_n$, we subtract
$\int\nabla z_n\cdot\nabla w=\lambda^*\int z_nw$, and we divide by $t_n$:
\begin{equation}\label{eq:second}
\int_\Omega\frac{A_n-I}{t_n}\nabla z_n\cdot\nabla w=\frac{\lambda_n-\lambda^*}{t_n}\int_\Omega c_nz_nw
+\lambda^*\int_\Omega\frac{c_n-1}{t_n}z_nw+\frac{\mu_n}{t_n}\int_\Omega|u_n'|^{p_n-2}u_n'\,w .
\end{equation}
By Proposition~\ref{prop:slopes}, $(\lambda_n-\lambda^*)/t_n\to G(v)$. By \eqref{pfB:eq-coef}, and since $\nabla z_n\rightharpoonup\nabla z$ weakly in
$L^s$ and $z_n\to z$ in $L^2$, all the terms except the last one converge. Taking $w=v$, whose last integral tends to $1$, we see that
$\mu_n/t_n$ is bounded. If now $w\in V$ is orthogonal to $v$, the last integral tends to $\int vw=0$, and the last
term tends to $0$. In the limit we obtain, by \eqref{eq:hess},
\[
G''(v)[z,w]=0\qquad\text{for every }w\in V\text{ with }\int_\Omega vw=0 .
\]
As $\int vz=0$ and $v$ is nondegenerate, $z=0$. Hence $z_n\to0$ in $L^r(\Omega)$ for every $r<s^*$.

\step{Step 6: contradiction} We take $\psi=v_n$ in \eqref{pfB:eq-lin} and
divide by $E_n^2$:
\[
\int_\Omega A_n\nabla z_n\cdot\nabla z_n=\lambda_n\int_\Omega c_nz_n^2+\mu_n\int_\Omega|u_n'|^{p_n-2}u_n'\,z_n .
\]
The last term tends to $0$ because $(\mu_n)$ is bounded and $z_n\to0$ in
$L^2$. For the first one we choose $r\in(2,s^*)$ and $q=r/(r-2)$; then
$\int c_nz_n^2\le\|c_n\|_q\|z_n\|_r^2\to0$. So both terms of the left-hand
side of \eqref{pfB:eq-norm} tend to $0$, a contradiction.
\end{proof}

\subsection{Proof of Theorems~\ref{thm:main} and~\ref{thm:morse}}
We use Proposition~\ref{prop:grad}, which is proved below. By
Proposition~\ref{prop:L} the domains of the statements have property \ref{L}.

\begin{proof}[Proof of Theorem~\ref{thm:morse}]
The critical points of $G$ on $S(V)$ are isolated, because they are nondegenerate, so they are finitely many. Let $\eta$ and $\delta$ be the smallest of the constants of
Theorem~\ref{thm:cond} for these points. For $|t|$ small, every eigenfunction $u$ of the cluster satisfies $\|u-v\|_2<\eta$ for some of
these points $v$. Otherwise there would be eigenpairs $(\lambda_i,u_i)$ of the cluster, with $p_i\to2$, at distance
at least $\eta$ from all of them. By Proposition~\ref{pfB:prop-struct}(b) $\lambda_i\to\lambda^*$, and this contradicts Proposition~\ref{prop:slopes}. So
the number of eigenpairs is at most $2M$ and, since $(\lambda,-u)$ is also an eigenpair, close to $-v$, it is at most $M$ up to sign. The last statement follows, because
by Proposition~\ref{pfB:prop-struct}(a) every eigenvalue below $\Lambda$ is, for $p$ close to $2$, in the cluster of
one of the finitely many eigenvalues of the Laplacian below $\Lambda$.
\end{proof}

\begin{proof}[Proof of Theorem~\ref{thm:main}]
Let $k\le N$. As $\lambda_k$ is simple, $S(V)=\{\pm e_k\}$, and by Theorem~\ref{thm:morse}, for $p$ close to $2$, the cluster of $\lambda_k$ has at most one eigenpair up to
sign. By Corollary~\ref{cor:deriv}(i) it contains the eigenpairs of $\lambda_k(p)$. So $\lambda_k(p)$ is simple, and it is the only
eigenvalue of the cluster. By Proposition~\ref{pfB:prop-struct}(a) there are no other eigenvalues below $\Lambda$. The numbers $\lambda_k(p)$, $k\le N$, are
different and smaller than $\Lambda$ because they tend to $\lambda_k$, and the expansion is Corollary~\ref{cor:deriv}(i).
\end{proof}

\begin{proof}[Proof of Corollary~\ref{cor:disk}]
We may assume that the disk is centred at the origin. The eigenvalues of the Laplacian are $j_{m,i}^2$, up to a constant factor, where $j_{m,i}$ are the positive zeros of
the Bessel functions $J_m$, $m\ge0$. These numbers are different, by a theorem of
Siegel~\cite{Sie29}; see also \cite[\S15.28]{Wat44}. So the eigenvalues are simple if $m=0$, and double if $m\ge1$, with eigenspace $V$ spanned by $h(r)\cos m\vartheta$ and
$h(r)\sin m\vartheta$, in polar coordinates. For the simple ones we argue as in the previous proof.

Let $\lambda^*=\lambda_k=\lambda_{k+1}$ be double, and for a function $w$ let $w^\phi$ be its composition with the rotation of angle $\phi$. We claim that, for $p\ne2$ close to $2$, if $(\lambda,u)$ and
$(\lambda',u')$ are in the cluster of $\lambda^*$, then $u=u'^\phi$ for some $\phi$. Then $\lambda=\lambda'$, and the cluster has only one
eigenvalue. By Corollary~\ref{cor:deriv}(i) both $\lambda_k(p)$ and $\lambda_{k+1}(p)$ are in the cluster, so they are equal to it. This proves
the corollary.

If the claim is false there are $p_n\to2$ and eigenpairs $(\lambda_n,u_n)$, $(\lambda_n',u_n')$ such that $u_n$ is not a rotation of $u_n'$. Changing
$u_n'$ by a rotation, we may assume that $\phi\mapsto\|u_n-u_n'^\phi\|_2$ is minimal at $\phi=0$. Passing to a subsequence $u_n\to v$ and $u_n'\to v'$, with $v,v'\in S(V)$,
which are one a rotation of the other, and the minimality gives $v'=v$. As $u_n'$ is Lipschitz and $\|u_n'^\phi\|_2$ does not depend on $\phi$, differentiating
$\int u_nu_n'^\phi$ at $\phi=0$ we get $\int u_n\partial_\vartheta u_n'=0$, and hence
$\int(u_n-u_n')\,\partial_\vartheta u_n'=0$. We now follow the proof of Theorem~\ref{thm:cond}. Steps 1--4 do not change, and in Step~5 we have
$z\in V$, $\int zv=0$ and, dividing by $E_n$ and passing to the limit, $\int z\,\partial_\vartheta v=0$. Since $\partial_\vartheta v\in V$ is not zero and it is orthogonal to $v$, $z=0$. Step~6
gives the contradiction.
\end{proof}

\begin{proof}[Proof of Corollary~\ref{cor:ball}]
Let $\Omega$ be centred at the origin. The eigenspace $V$ of $\lambda_2$ is the set of the functions $(a\cdot x)f(|x|)$, $a\in\R^n$, for a fixed radial function $f$, so its dimension is $n$ and the rotations are transitive on $S(V)$. Let
$(\lambda_i,u_i)$ and $(\lambda_i',u_i')$ be eigenpairs of the cluster of $\lambda_2$, for $p_i\to2$, such that $u_i$ is not a rotation of $u_i'$, and change $u_i'$ by a rotation which minimizes the distance to $u_i$ in $L^2(\Omega)$. As
in the previous proof, both sequences converge to the same $v=(a\cdot x)f$, and for every skew-symmetric matrix $A$ the limit $z\in V$ of the normalized differences satisfies
$\int_\Omega z\,(Ax\cdot\nabla v)=0$. Since $Ax\cdot\nabla v=(a\cdot Ax)f$ and the vectors $A^{\mathsf T}a$ are all the vectors orthogonal to $a$, $z$ is a multiple of $v$. But $\int zv=0$, so $z=0$, and Step~6 of the proof of Theorem~\ref{thm:cond} gives a contradiction. Hence
for $p$ close to $2$ the cluster has only one eigenvalue, which by Corollary~\ref{cor:deriv}(i) is equal to $\lambda_2(p),\dots,\lambda_{n+1}(p)$, and its normalized eigenfunctions are the rotations of one of them. The odd reflection of the first
eigenfunction of $\Omega^+$ is an eigenfunction with eigenvalue $\lambda_1(p;\Omega^+)$, which tends to $\lambda_1(2;\Omega^+)=\lambda_2$ as $p\to2$, so it is in the cluster. The first eigenvalue of the Laplacian is simple, and we conclude with
Proposition~\ref{pfB:prop-struct}(a).
\end{proof}

\subsection{Degenerate critical points}
In the proof of Theorem~\ref{thm:cond} the nondegeneracy of $v$ is used only at the end of Step~5. Without it, the same proof shows that two eigenfunctions close to $v$ are separated by their projections onto $K_v$. Moreover the eigenvalues are critical values of the Rayleigh quotient, so their difference is at most quadratic in the distance between the eigenfunctions. Then we argue as in Sard's
theorem. This is the scheme of Pohozaev~\cite{Poh68}, who does the reduction to the kernel with the inverse function theorem, which we cannot use here.

\begin{lemma}\label{lem:kernel}
Assume that $\Omega$ has property \ref{L} and that $\lambda^*\in\sigma(-\Delta)$ has property \ref{N}. Let $v\in S(V)$ be a critical point of $G$ and let $P$ be the orthogonal projection of $L^2(\Omega)$ onto $K_v$. There are $\eta,\delta,C>0$ such that, if $0<|p-2|<\delta$ and $(\lambda,u)$, $(\lambda',u')$ are
eigenpairs of the cluster of $\lambda^*$ with $\|u-v\|_2<\eta$ and $\|u'-v\|_2<\eta$, then
\[
\|u-u'\|_2\le C\|P(u-u')\|_2,\qquad|\lambda-\lambda'|\le C\|P(u-u')\|_2^2 .
\]
\end{lemma}

\begin{proof}
Let $d=u-u'$, let $A$ and $c$ be the coefficients associated with $u$ and $u'$, as in \eqref{pfB:eq-A}, and let $E^2=\int_\Omega A\nabla d\cdot\nabla d+\int_\Omega d^2$. We first show that $E\le C\|Pd\|_2$. If this is false for every choice of the constants, we take $\eta=\delta=\frac1n$ and $C=n$, and we find $p_n\to2$, $p_n\neq2$, and eigenpairs of the cluster as in the proof of
Theorem~\ref{thm:cond}, with $u_n,u_n'\to v$ in $L^2(\Omega)$, $u_n\ne u_n'$ and $\|P(u_n-u_n')\|_2\le\frac1nE_n$. Steps 1--5 of that proof give, for a subsequence, $z_n\to z$ in $L^2(\Omega)$ with $z\in K_v$. As $Pz_n\to0$, we have $z=Pz=0$, and Step~6 gives a contradiction. Since $\|d\|_2\le E$, this proves the first inequality.

For the second one, let $\varphi(\xi)=|\xi|^{p-2}\xi$. The function $s\mapsto\varphi(\xi'+s(\xi-\xi'))\cdot(\xi-\xi')$ is nondecreasing, because $|\xi|^p$ is convex, so
\[
0\le|\xi|^p-|\xi'|^p-p\,\varphi(\xi')\cdot(\xi-\xi')\le p\,\big(\varphi(\xi)-\varphi(\xi')\big)\cdot(\xi-\xi') .
\]
We integrate this inequality with $\xi=\nabla u$ and $\xi'=\nabla u'$, and the same inequality in $\R$ with $u$ and $u'$. Since $\int|\nabla u|^p=\lambda$, $\int|\nabla u'|^p=\lambda'$ and $\int|u|^p=\int|u'|^p=1$, we get
\[
0\le\lambda-\lambda'-p\int_\Omega\varphi(\nabla u')\cdot\nabla d\le p\int_\Omega A\nabla d\cdot\nabla d,\qquad
0\le-p\int_\Omega|u'|^{p-2}u'd\le p\int_\Omega c\,d^2 .
\]
By the equation of $u'$ the two integrals of the left are equal up to the factor $\lambda'$. Therefore
\[
|\lambda-\lambda'|\le p\int_\Omega A\nabla d\cdot\nabla d+p\lambda'\int_\Omega c\,d^2 .
\]
We take $\delta$ smaller, so that Lemma~\ref{pfB:lem-NNq} can be applied with the exponents of Steps 3 and 6 of the proof of Theorem~\ref{thm:cond}. Then, as in those steps, $\|d\|_r\le CE$ and $\int cd^2\le\|c\|_q\|d\|_r^2\le CE^2$, with $r\in(2,s^*)$ and $q=\frac r{r-2}$. So $|\lambda-\lambda'|\le CE^2\le C\|Pd\|_2^2$.
\end{proof}

\begin{lemma}\label{lem:sard}
Let $k\in\{1,2\}$, let $D\subset\R^k$ be bounded and let $f\colon D\to\R$ satisfy $|f(x)-f(y)|\le C_0|x-y|^2$ for $x,y\in D$. Then $f(D)$ has measure zero, and if $k=1$ its Hausdorff dimension is at most $\frac12$.
\end{lemma}

\begin{proof}
If $k=1$, we cover $D$ with $C/\epsilon$ sets of diameter at most $\epsilon$. Their images have diameter at most $C_0\epsilon^2$, and the sum of the powers $\tau$ of these diameters is at most $C\epsilon^{2\tau-1}$, which tends to $0$ if $\tau>\frac12$. Let $k=2$. The statement follows from Whitney's extension theorem and the theorem of Bates~\cite{Bat93}, but there is a direct proof. The function $f$ extends to $\overline D$ with the same inequality, so we may assume that $D$ is compact. If $D'\subset D$ is a null set, for each $\epsilon>0$ we cover it
with balls of radii $r_i$ such that $\sum r_i^2<\epsilon$, and then $|f(D')|\le C\epsilon$. So it is enough to consider the set $D_0$ of the points of density of $D$, by Lebesgue's theorem. Let $x\in D_0$ and $\epsilon\in(0,1)$. For $r$ small, every ball of radius $\epsilon r$ contained in $B_{2r}(x)$ contains points of $D$. So each
$y\in D\cap B_r(x)$ can be joined to $x$ by a chain of at most $C/\epsilon$ points of $D$, with consecutive distances at most $3\epsilon r$, and
\[
|f(x)-f(y)|\le\frac C\epsilon\,C_0(3\epsilon r)^2\le C\epsilon r^2 .
\]
Hence $|f(D\cap B_r(x))|\le C\epsilon r^2$. By Vitali's covering lemma, applied to the balls $B_{r/5}(x)$ with $r\le1$, $D_0$ is covered by countably many balls $B_{r_i}(x_i)$ of this kind, with $\sum r_i^2\le C$, and $|f(D_0)|\le C\epsilon$ for every $\epsilon$.
\end{proof}

\begin{proof}[Proof of Theorem~\ref{thm:null}]
Let $\lambda^*\in\sigma(-\Delta)$, $\lambda^*<\Lambda$. By Proposition~\ref{prop:grad} it has property \ref{N}. The set of the critical points of $G$ on $S(V)$ is compact, so it is covered by finitely many balls $\{\|u-v_i\|_2<\eta_i\}$, where $v_i$ is a critical point and $\eta_i$ is the constant of Lemma~\ref{lem:kernel}. As in the proof of
Theorem~\ref{thm:morse}, for $p$ close to $2$ all the eigenfunctions of the cluster are in the union of these balls. Consider those which are in the $i$-th ball. By Lemma~\ref{lem:kernel} the eigenvalue is a function $f$ of the projection of the eigenfunction onto $K_{v_i}$, and $f$ satisfies the hypothesis of
Lemma~\ref{lem:sard} with $k=\dim K_{v_i}$. If $k=0$ there is only one eigenvalue. So the eigenvalues of the cluster are a set of measure zero, of dimension at most $\frac12$ if $k\le1$ for all $i$, and we conclude with Proposition~\ref{pfB:prop-struct}(a). If the multiplicity of $\lambda^*$ is $m$, then $\dim K_v\le m-1$.
\end{proof}

\begin{remark}[A weaker hypothesis]\label{rem:weak}
If $\lambda_k$ is simple, the proof does not need the full strength of \ref{N}. It is enough that, for $p$ close to $2$, the cluster of $\lambda_k$ contains \emph{one}
eigenpair $(\hat\lambda,u^*)$ such that, for each $q<\infty$, $\int_\Omega|\nabla u^*|^{-q|p-2|}\,dx$ is bounded as $p\to2$. To see this we compare any other eigenfunction with $u'=u^*$. The gradient of $e_k$ vanishes only in a null set, by analyticity, and this is enough to define the limits. Only the convergences $A_n\to I$ and
$c_n\to1$ are used, without dividing by $t_n$, and $\int_0^1|\xi_s|^{-|t|}ds\le4|\nabla u^*|^{-|t|}$. The bound for $c_n$ follows as in
Lemma~\ref{pfB:lem-upart}, using the hypothesis with $q$ large. This could be useful in other domains. For multiple eigenvalues we also have to bound $\ln|\nabla u|$ in
$L^q$, and for this the weaker hypothesis is not enough.
\end{remark}

\subsection{Small gradients: one scale}
We now prove Proposition~\ref{prop:grad}. The idea is the following. Garofalo and Lin~\cite{GL86} showed that the solutions of a linear
elliptic equation satisfy a doubling inequality, and that this makes them Muckenhoupt
weights. In particular some negative power of them is integrable. Their proof uses the monotonicity of a frequency
function, and nothing similar is available for the $p$-Laplacian. But for $p$ close to $2$
we can compare with the Laplacian at each scale. The error at each scale is small, but it does not decrease with the scale. The errors do not
accumulate because
harmonic functions satisfy a \emph{strict} three balls inequality if the exponent is not one
of those of the homogeneous solutions. In this way the doubling inequality passes from one
scale to the next one with the same constant. This argument was used by Lin and
Shen~\cite[Lemma~3.2]{LS19} in periodic homogenization. In the interior we apply it to $\nabla u$ and not
to $u$, and so we also cover the critical points where $u\ne0$. At the boundary we apply it to $u$. If the domain is of class
$C^{1,\alpha}$, at small scales it looks like a half-space, and the exponents to be avoided are integers. If it is convex,
the exponents depend on the point and on the scale, and we will have to change the exponent of the inequality a finite number of times.

We denote by $B_r(x)$ the ball of $\R^n$ with centre $x$ and radius
$r$, and $B_r=B_r(0)$. Let $\rho=\frac14$. We call \emph{admissible} the numbers $\nu>n$ such
that $\frac{\nu-n}2$ is not an integer. For a function $w$ defined in $\Omega$,
$y\in\overline\Omega$ and $r>0$ let
\[
D_w(y,r)=\int_{B_r(y)\cap\Omega}|\nabla w|^2,\qquad H_w(y,r)=\int_{B_r(y)\cap\Omega}w^2 .
\]
The constants $C$ do not depend on $p$, on the solution, on the point or on the
scale.

\begin{lemma}[Harmonic functions]\label{lem:harm}
Let $\Phi\colon B_1\to\R^m$ have harmonic components, $\Phi\in L^2(B_1)$, $\Phi\not\equiv0$, and let
$H(r)=\int_{B_r}|\Phi|^2$. If $\nu$ is admissible and $H(\rho)\ge\rho^\nu H(1)$, then
$H(\rho^2)>\rho^\nu H(\rho)$.
\end{lemma}

\begin{proof}
Expanding in homogeneous harmonic polynomials, $H(r)=\sum_{j\ge0}a_jr^{2j+n}$ with
$a_j\ge0$. By the Cauchy--Schwarz inequality $H(\rho)^2\le H(1)H(\rho^2)$, with equality
only if there is just one $a_j\ne0$. If $H(\rho^2)\le\rho^\nu H(\rho)$, then
\[
H(\rho)^2\le H(1)H(\rho^2)\le\rho^\nu H(1)H(\rho)\le H(\rho)^2 .
\]
So there is equality, and $\rho^{2j+n}H(1)=H(\rho)=\rho^\nu H(1)$ for some integer $j$,
which is not possible.
\end{proof}

We now zoom in at an interior point. The function $u$ may be much larger than its
oscillation there, so we subtract a constant. The next lemma says that at small scales the
right-hand side of the equation is almost constant.

\begin{lemma}[Rescaling]\label{lem:resc}
There are $\sigma_0,\delta_*>0$ and $C$ such that the following holds for $|p-2|<\delta_*$,
$0\le\lambda\le\Lambda'$ and $0<r\le\sigma_0$. Let $w\in C^1(B_r(y))$ be a solution of
$-\Delta_pw=\lambda|w|^{p-2}w$ in $B_r(y)$ with $0<\int_{B_r(y)}|\nabla w|^2<\infty$, let $a$ be
its average in $B_r(y)$, and
\[
v(x)=\frac{w(y+rx)-a}A,\qquad A^2=r^{2-n}\int_{B_r(y)}|\nabla w|^2 .
\]
Then $\int_{B_1}|\nabla v|^2=1$ and $\sup_{B_{1/2}}|\nabla v|\le C$. Moreover, if $p_i\to2$,
$r_i\to0$ and $v_i$ are such functions, a subsequence converges in $C^1_{\mathrm{loc}}(B_1)$
to a function $h$ such that $\Delta h$ is constant in $B_1$. In particular the components of
$\nabla h$ are harmonic.
\end{lemma}

\begin{proof}
The first equality is clear, and $\|v\|_{L^2(B_1)}\le C$ by Poincar\'e's inequality. Changing
variables, with $b=a/A$,
\[
-\Delta_pv=g:=r^p\lambda\,|b+v|^{p-2}(b+v)\qquad\text{in }B_1 .
\]
We may assume $\lambda>0$. We have to control $b$, which can be very large. Let
$\beta=r^p\lambda|b|^{p-1}$. By the elementary inequalities for $s\mapsto|s|^{p-2}s$,
\begin{equation}\label{eq:gb}
\big|g-\beta\operatorname{sgn}b\big|\le Cr^p\lambda\big(E+|v|^{p-1}\big),\qquad
E=\begin{cases}|b|^{p-2}|v|,&p>2,\\0,&p\le2.\end{cases}
\end{equation}
Let $\varphi\in C^\infty_c(B_1)$ with $0\le\varphi\le1$ and $\varphi=1$ in $B_{1/2}$. Testing the
equation with $\varphi$ we get $\big|\int g\varphi\big|\le C\int|\nabla v|^{p-1}\le C$, because
$p-1\le2$. Hence, by \eqref{eq:gb}, $\beta\le C+Cr^p\lambda|b|^{(p-2)_+}$. If $p>2$ we use that
$|b|^{p-2}\le\epsilon|b|^{p-1}+C_\epsilon$ with $\epsilon$ small. So $\beta\le C$ in all cases and,
if $p>2$,
\begin{equation}\label{eq:bsmall}
r^p\lambda|b|^{p-2}=(r^p\lambda)^{\frac1{p-1}}\beta^{\frac{p-2}{p-1}}\le Cr^{\frac p{p-1}} .
\end{equation}
Since $|v|\le1+|v|^{p-1}$ if $p>2$, we obtain $|g|\le C(1+|v|^{p-1})$. We fix $\delta_*$ such that
$W^{1,2}(B_1)\subset L^p(B_1)$ for $|p-2|<\delta_*$, so that $v$ is bounded in $L^p(B_1)$. Let
$\varphi\in C^\infty_c(B_1)$, $0\le\varphi\le1$, $\kappa\ge0$, $\tau>0$ and $V_\tau=|v|\min\{|v|,\tau\}^\kappa$. As
$v\in C^1(B_1)$ we can test the equation with $\varphi^pv\min\{|v|,\tau\}^{\kappa p}$. By Young's inequality,
\begin{equation}\label{eq:moser}
\int_{B_1}|\nabla(\varphi V_\tau)|^p\le C(1+\kappa)^p\int_{B_1}\big(\varphi^p+|\nabla\varphi|^p\big)\big(1+|v|^{(1+\kappa)p}\big) .
\end{equation}
We apply to $\varphi V_\tau\in W^{1,p}_0(B_1)$ the Sobolev inequality of the proof of Lemma~\ref{pfB:lem-sup}, we let $\tau\to\infty$, and we iterate with
$1+\kappa=(\frac n{n-1})^i$ and with functions $\varphi$ which are equal to $1$ in balls whose radii decrease to $s$. As in that lemma, starting from the bound in $L^p(B_1)$, this bounds $v$ in $L^\infty(B_s)$ for each
$s<1$, uniformly in $p$. By Lemma~\ref{lem:int}, applied in small balls, $v$ is bounded in
$C^{1,\beta'}(B_s)$ for each $s<1$ and some $\beta'\in(0,1)$, also uniformly in $p$.

Given sequences as in the statement, a subsequence satisfies $v_i\to h$ in
$C^1_{\mathrm{loc}}(B_1)$ and $\beta_i\operatorname{sgn}b_i\to\beta_0$. By \eqref{eq:gb} and
\eqref{eq:bsmall}, $g_i\to\beta_0$ locally uniformly. As $|\xi|^{p_i-2}\xi\to\xi$ locally
uniformly, $-\Delta h=\beta_0$.
\end{proof}

\begin{lemma}[One scale, in the interior]\label{lem:one}
For each admissible $\nu$ there are $\sigma(\nu)\in(0,\sigma_0]$ and
$\delta(\nu)\in(0,\delta_*]$ such that, if $|p-2|<\delta(\nu)$, $0<r\le\sigma(\nu)$, $w$ is as in
Lemma~\ref{lem:resc} and
\[
D_w(y,\rho r)\ge\rho^\nu D_w(y,r),\qquad\text{then}\qquad D_w(y,\rho^2r)\ge\rho^\nu D_w(y,\rho r) .
\]
Hence $D_w(y,\rho^{i+1}r)\ge\rho^\nu D_w(y,\rho^ir)>0$ for every $i\ge0$.
\end{lemma}

\begin{proof}
If the first statement is false there are $p_i\to2$, $r_i\to0$ and functions $v_i$ as in
Lemma~\ref{lem:resc} with $\int_{B_\rho}|\nabla v_i|^2\ge\rho^\nu$ and
$\int_{B_{\rho^2}}|\nabla v_i|^2<\rho^\nu\int_{B_\rho}|\nabla v_i|^2$. Let $h$ be the limit of a
subsequence and $H(r)=\int_{B_r}|\nabla h|^2$. Then $H(1)\le1$ by Fatou's lemma, so
$H(\rho)\ge\rho^\nu\ge\rho^\nu H(1)$, and $H(\rho^2)\le\rho^\nu H(\rho)$. This contradicts
Lemma~\ref{lem:harm} with $\Phi=\nabla h$. The last statement follows by induction, because the
hypotheses are satisfied again at the scale $\rho r$.
\end{proof}

Next we consider the points of the boundary. We need the analogue of Lemma~\ref{lem:harm}. We say that an open set
$K\ne\R^n$ is a \emph{convex cone} if it is convex and $sK=K$ for $s>0$. Given a nonempty open set $S\subset S^{n-1}$, $S\neq S^{n-1}$, let
$\mu_1(S)\le\mu_2(S)\le\cdots$ be the eigenvalues of the Dirichlet Laplacian in $S$, let $\alpha_j(S)\ge0$ be such that
$\alpha_j(\alpha_j+n-2)=\mu_j$, and $\beta_j(S)=2\alpha_j(S)+n$. If $K$ is a convex cone, $\alpha_j(K\cap S^{n-1})$ are the degrees of the homogeneous
harmonic functions in $K$ which vanish on $\partial K$, and $h=|x|^{\alpha_j}\varphi_j(x/|x|)$ satisfies $\int_{B_r\cap K}h^2=Cr^{\beta_j}$. For a half-space the numbers $\beta_j$
are $n+2i$, $i\ge1$.

\begin{lemma}[Harmonic functions in convex sets]\label{lem:conv}
Let $K\subset\R^n$, $K\ne\R^n$, be a nonempty open convex set with $0\in\partial K$. Let $h\not\equiv0$ be harmonic in $K\cap B_1$, equal to $0$ in
$B_1\setminus K$, with $h\in H^1(B_s)$ for every $s<1$ and $h\in L^2(B_1)$, and let $H(r)=\int_{B_r}h^2$. Then
\[
H(\rho)^2\le H(1)H(\rho^2),
\]
and if there is equality there are a convex cone $T$ and an index $j$ such that $K\cap B_1=T\cap B_1$ and $H(r)=H(1)r^{\beta}$ for $r\le1$, with
$\beta=\beta_j(T\cap S^{n-1})$.
\end{lemma}

\begin{proof}
This is the monotonicity of the frequency function of Almgren, which for convex domains was used in~\cite{AEK95}. We give a proof
which does not need any regularity at the boundary. Let $D(r)=\int_{B_r}|\nabla h|^2$ and $I(r)=\int_{\partial B_r}h^2$.
Let $\zeta\ge0$ be a Lipschitz function of $|x|$ with compact support in $[0,1)$. For $\tau>0$ small let $h_\tau(x)=h\big((1+\tau\zeta(|x|))x\big)$. If $x\notin K$ then
$(1+\tau\zeta)x\notin K$, because $0\in\overline K$ and $K$ is convex. So $h_\tau=0$ in $B_1\setminus K$, and $h_\tau=h$ near $\partial B_1$. Since $h$ is harmonic in $K\cap B_1$ and
$h_\tau-h\in H^1_0(K\cap B_1)$ (recall that $\partial K$ is Lipschitz), the Dirichlet integral of $h$ is at most that of $h_\tau$, in a ball $B_s$, $s<1$, which contains the support of $\zeta(|x|)$. Changing variables and
differentiating at $\tau=0^+$, with $X(x)=\zeta(|x|)x$,
\[
0\le\int_{B_1}\big(2\,DX\,\nabla h\cdot\nabla h-|\nabla h|^2\operatorname{div}X\big)
=\int_{B_1}(2-n)\zeta|\nabla h|^2-|x|\zeta'(|x|)\big(|\nabla h|^2-2h_r^2\big),
\]
where $h_r$ is the radial derivative. Letting $\zeta$ approach the characteristic function of $[0,r]$, for almost every $r<1$
\[
rD'(r)\ge(n-2)D(r)+2r\int_{\partial B_r}h_r^2 .
\]
Testing the equation of $h$ with $\zeta h$ we get in the same way $D(r)=\int_{\partial B_r}hh_r$. Moreover
$I'(r)=\frac{n-1}rI(r)+2\int_{\partial B_r}hh_r$, and $I(r)>0$, because $r^{1-n}I(r)$ is nondecreasing, so otherwise $I=0$ in $(0,r)$, $h=0$ in $K\cap B_r$ and, as $K\cap B_1$ is connected, $h\equiv0$. Hence $N(r)=rD(r)/I(r)$ is locally
absolutely continuous and, by the Cauchy--Schwarz inequality,
\[
\frac{N'}N\ge\frac{2}{D\,I}\Big(\int_{\partial B_r}h_r^2\int_{\partial B_r}h^2-\Big(\int_{\partial B_r}hh_r\Big)^2\Big)\ge0 .
\]
As $rI'/I=n-1+2N$, the function $\ln I$ is convex in $\ln r$. Since $H(r)=\int_0^1rI(\theta r)\,d\theta$ and a sum of functions
whose logarithm is convex has the same property, $\ln H$ is a convex function of $\ln r$. This is the inequality.

If there is equality, $\ln H$ is linear in $\ln r$ for $\rho^2\le r\le1$. By the case of equality in H\"older's inequality, which gives the convexity of the integral,
for almost every $\theta\in(0,1)$ the function $\ln I(\theta r)$ is linear in $\ln r$ there, with the same slope. The intervals $[\theta\rho^2,\theta]$ overlap and cover $(0,1)$. So $I(r)=I_0r^{\beta-1}$ for $0<r<1$, $H(r)=H(1)r^\beta$, and $N$ is constant,
$N=\alpha$ with $\beta=2\alpha+n$. Then there is equality in the Cauchy--Schwarz inequality, $h_r=\alpha h/r$, and $h(sx)=s^\alpha h(x)$ if $0<s\le1$
and $x\in K\cap B_1$, where the segment joining $0$ to $x$ is contained in $K$, except for $0$. Let $T=\bigcup_{s>0}sK$, which is a convex cone, different from $\R^n$
because it is contained in the half-space determined by a supporting hyperplane of $K$ at $0$. The function $h$ extends to $T$ as a homogeneous harmonic function
$\widetilde h$, which is real analytic. If $K\cap B_1\ne T\cap B_1$, there is $x_0\in\partial K\cap T\cap B_1$. Near $x_0$, $\partial K$ is a graph in polar coordinates over the
sphere, because the rays of $T$ meet $\partial K$ at most once, and $\widetilde h=0$ there, because $h$ is continuous in $\overline K\cap B_1$, as $\partial K$ is Lipschitz. By homogeneity $\widetilde h=0$ in a neighbourhood of $x_0$, hence in $T$, and $h\equiv0$, a contradiction. So
$K\cap B_1=T\cap B_1$, and the restriction of $\widetilde h$ to $T\cap S^{n-1}$ is an eigenfunction, with eigenvalue $\alpha(\alpha+n-2)$.
\end{proof}

For $c\in\partial\Omega$ and $r>0$ let $\Omega_{c,r}=\{x\in\R^n:c+rx\in\Omega\}$. If $\Omega$ is convex let
\[
\beta_j(c,r)=\beta_j\big(2\,\Omega_{c,r}\cap S^{n-1}\big),
\]
where $2\,\Omega_{c,r}\cap S^{n-1}=\{\omega\in S^{n-1}:c+\tfrac r2\omega\in\Omega\}$. This set decreases if $r$ increases, because $c\in\overline\Omega$ and $\Omega$ is convex. By the monotonicity of the
Dirichlet eigenvalues, and with $\beta_j=+\infty$ if the set is empty,
\begin{equation}\label{eq:mono}
\beta_j(c,r)\ \text{is a nondecreasing function of }r .
\end{equation}

At the boundary of a convex domain the blow-ups are convex sets which need not be cones, and we have to compare the exponents $\beta_j(c,r)$ with those of the limit. For this we use the following lemma.

\begin{lemma}[Convergence of the exponents]\label{lem:beta}
Let $T\subset\R^n$, $T\ne\R^n$, be a nonempty open convex cone, let $S=T\cap S^{n-1}$, and let $S_i\subset S^{n-1}$ be open sets. Assume that every compact subset of $S$ is contained in $S_i$ for $i$ large, and that every compact subset
of $S^{n-1}\setminus\overline S$ is disjoint from $S_i$ for $i$ large. Then $\beta_j(S_i)\to\beta_j(S)$ for every $j$.
\end{lemma}

\begin{proof}
It is enough to show that $\mu_j(S_i)\to\mu_j(S)$. Let $\epsilon>0$. Since $C^\infty_c(S)$ is dense in $H^1_0(S)$, there is a subspace of $C^\infty_c(S)$ of dimension $j$ where the Rayleigh quotient of the sphere is at most
$\mu_j(S)+\epsilon$. Its functions are supported in a fixed compact subset of $S$, which is contained in $S_i$ for $i$ large. So $\limsup\mu_j(S_i)\le\mu_j(S)$.

For the other inequality we take a subsequence such that $\mu_j(S_i)\to\ell=\liminf\mu_j(S_i)$. Let $\varphi_{1,i},\dots,\varphi_{j,i}$ be orthonormal eigenfunctions in $S_i$ for the first $j$ eigenvalues, extended by $0$ to $S^{n-1}$. They are
bounded in $H^1(S^{n-1})$, so for a further subsequence $\varphi_{l,i}\to\varphi_l$ weakly in $H^1(S^{n-1})$ and strongly in $L^2(S^{n-1})$, and $\varphi_1,\dots,\varphi_j$ are orthonormal. By the hypothesis they vanish almost everywhere in
$S^{n-1}\setminus\overline S$. Now, $S$ is a Lipschitz domain of the sphere, because near each of its boundary points $x_0$ it is the image of the convex set $T\cap(x_0+x_0^\perp)$ by the radial projection, which is a diffeomorphism there. Hence $\partial S$ is a null set, and a function of
$H^1(S^{n-1})$ which vanishes almost everywhere outside $S$ belongs to $H^1_0(S)$. So $\varphi_l\in H^1_0(S)$. If $\sum_la_l^2=1$, by the weak convergence
\[
\int_{S^{n-1}}\Big|\nabla\sum_la_l\varphi_l\Big|^2\le\liminf_{i\to\infty}\int_{S^{n-1}}\Big|\nabla\sum_la_l\varphi_{l,i}\Big|^2\le\lim_{i\to\infty}\mu_j(S_i)=\ell ,
\]
and by the variational characterization $\mu_j(S)\le\ell$.
\end{proof}

\begin{lemma}[One scale, at the boundary]\label{lem:oneb}
Let $\Omega$ be a bounded domain which is convex or of class $C^{1,\alpha}$, let $N_0>n$ and $\varepsilon>0$. There are
$\sigma,\delta,\theta>0$ with the following property. Let $u$ be an eigenfunction of
the $p$-Laplacian with eigenvalue at most $\Lambda'$, $|p-2|<\delta$, $n\le\nu\le N_0$,
$0<r\le\sigma$ and $c\in\partial\Omega$, and assume that
$H_u(c,\rho r)\ge\rho^\nu H_u(c,r)$. Then
\begin{enumerate}[label=\textup{(\roman*)}]
\item $H_u(c,\rho^2r)\ge\rho^\nu H_u(c,\rho r)$, provided that $|\nu-\beta_j(c,r)|\ge\varepsilon$ for every $j$ if $\Omega$ is convex, and that
$|\nu-n-2i|\ge\varepsilon$ for every integer $i$ if not;
\item if $y\in\Omega$, $c$ is a point of $\partial\Omega$ at minimal distance $d$ from $y$,
and $\frac{\rho^2}8\le\frac dr\le\frac\rho8$, then
\[
D_u\big(y,\tfrac{\rho d}2\big)\ge\theta\,r^{-2}H_u(c,r)\qquad\text{and}\qquad D_u\big(y,\tfrac d2\big)\le\theta^{-1}r^{-2}H_u(c,r).
\]
\end{enumerate}
\end{lemma}

\begin{proof}
If $H_u(c,r)=0$, then $u=0$ in $B_r(c)\cap\Omega$ and all the statements are trivial. So we assume that $H_u(c,r)>0$. Let $v(x)=u(c+rx)/A$ in $\Omega_{c,r}\cap B_1$, with $A^2=r^{-n}H_u(c,r)$, and $v=0$ in $B_1\setminus\Omega_{c,r}$. Then
\[
\int_{B_1}v^2=1,\qquad-\Delta_pv=r^p\lambda|v|^{p-2}v\quad\text{in }\Omega_{c,r}\cap B_1 .
\]

\emph{Bounds.} Let $\varphi\in C^\infty_c(B_1)$, $\varphi\ge0$. Testing the equation with $\varphi^pv\min\{|v|,\tau\}^{\kappa p}$, $\kappa\ge0$, as
in \eqref{eq:moser}, and letting $\tau\to\infty$, we have
\[
\int_{B_1}|\nabla(\varphi|v|^{1+\kappa})|^p\le C(1+\kappa)^p\int_{B_1}(\varphi^p+|\nabla\varphi|^p)|v|^{(1+\kappa)p}.
\]
Here there is no additional constant, because the equation is homogeneous. By Moser's iteration, for $s<s'<1$,
$\sup_{B_s}|v|\le C(s'-s)^{-C}\|v\|_{L^p(B_{s'})}$. If $p>2$ the right-hand side is at most
$C(s'-s)^{-C}(\sup_{B_{s'}}|v|)^{1-2/p}\le\frac12\sup_{B_{s'}}|v|+C(s'-s)^{-C}$, and by a standard iteration argument $\sup_{B_s}|v|\le C_s$ for all $s<1$. The first
inequality with $\kappa=0$ gives a bound for $v$ in $W^{1,p}(B_s)$ and, by Lemma~\ref{lem:int}, $v$ is bounded in $C^{1,\beta'}$ in the compact subsets of
$\Omega_{c,r}\cap B_1$, in terms of the distance to the boundary.

\emph{Compactness.} Consider now sequences $p_i\to2$, $r_i\to0$, $c_i\in\partial\Omega$ and the corresponding functions $v_i$. For a subsequence the sets $\Omega_i=\Omega_{c_i,r_i}$ converge, locally in the Hausdorff
distance, to an open convex set $K\ne\R^n$ with $0\in\partial K$. If $\Omega$ is of class $C^{1,\alpha}$ then $K$ is a half-space. If it is convex, we observe that $\Omega_i$
contains the convex hull of $0$ and of a ball whose radius and whose distance to $0$ are comparable to $r_i^{-1}$, with constants which depend only on $\Omega$. So $K$ contains a cone with nonempty interior. In both cases the
compact subsets of $K$ are contained in $\Omega_i$ for $i$ large, and those of $\R^n\setminus\overline K$ do not meet $\Omega_i$. By the previous bounds, for a further
subsequence, $v_i\to h$ in $L^2(B_s)$ for every $s<1$ and in $C^1_{\mathrm{loc}}(K\cap B_1)$. The function $h$ is harmonic in $K\cap B_1$ and zero in $B_1\setminus K$. Since
$v_i$ is bounded in $W^{1,q}(B_s)$ for each $q<2$ by a constant which does not depend on $q$, $h\in H^1(B_s)$. Finally $\int_{B_1}h^2\le1$.

(i) If it is false there are sequences as above, and $\nu_i\to\nu$, such that $\int_{B_\rho}v_i^2\ge\rho^{\nu_i}$ and
$\int_{B_{\rho^2}}v_i^2<\rho^{\nu_i}\int_{B_\rho}v_i^2$. Let $H(r)=\int_{B_r}h^2$. Then $H(\rho)\ge\rho^\nu\ge\rho^\nu H(1)$, so $h\not\equiv0$, and $H(\rho^2)\le\rho^\nu H(\rho)$. Hence
\[
H(\rho)^2\le H(1)H(\rho^2)\le\rho^\nu H(1)H(\rho)\le H(\rho)^2 .
\]
So there is equality in Lemma~\ref{lem:conv}, with $\beta=\nu$: there are a convex cone $T$ and $j$ such that $K\cap B_1=T\cap B_1$ and $\nu=\beta_j(T\cap S^{n-1})$. If $\Omega$ is
of class $C^{1,\alpha}$, $T$ is a half-space and $\nu-n$ is an even integer, a contradiction. If $\Omega$ is convex, let
$S_i=2\Omega_i\cap S^{n-1}$ and $S=T\cap S^{n-1}$. In the ball $B_1$ the sets $K$ and $T$ coincide, so $2K\cap S^{n-1}=S$ and $2\overline K\cap S^{n-1}=\overline S$. Hence, by the convergence of $\Omega_i$ to $K$, the sets $S_i$ satisfy the hypotheses of Lemma~\ref{lem:beta} (for $i$ large they are nonempty and different from the whole sphere), and
$\beta_j(c_i,r_i)=\beta_j(S_i)\to\beta_j(S)=\nu$. This contradicts $|\nu_i-\beta_j(c_i,r_i)|\ge\varepsilon$.

(ii) Let $z=(y-c)/r$, so that $\frac{\rho^2}8\le|z|\le\frac\rho8$ and $B_{|z|}(z)\subset\Omega_{c,r}$. In
$B_{|z|/2}(z)$ the distance to the boundary is at least $\rho^2/16$, so $|\nabla v|\le C$ there by the bounds above, and this is the second inequality. If the first one fails for every choice of the constants, there are sequences as above and points
$z_i\to z$ with $\int_{B_{\rho|z_i|/2}(z_i)}|\nabla v_i|^2\to0$. As $B_{|z_i|}(z_i)\subset\Omega_i$, we have $B_{|z|}(z)\subset K$, and $\nabla h=0$ in $B_{\rho|z|/2}(z)$. So $h$ is constant in
$K\cap B_1$, which is connected, and then $h=0$, because it vanishes on $\partial K\cap B_1$. But $\int_{B_\rho}h^2\ge\rho^{N_0}$, a contradiction.
\end{proof}

\subsection{Small gradients: all the scales}
If $\Omega$ is of class $C^{1,\alpha}$, Lemma~\ref{lem:oneb}(i) can be applied again and again with the same $\nu$. If $\Omega$ is convex the exponents
$\beta_j(c,r)$ move with the scale and can approach $\nu$. But as $r$ decreases they only move down, and we can avoid them by increasing $\nu$ a bounded number of times.

\begin{lemma}[Iteration]\label{lem:iter}
Let $\Omega$ be as in Lemma~\ref{lem:oneb} and $\nu\ge n$. There are $\sigma,\delta>0$ such that, if $u$ is an eigenfunction with eigenvalue at most $\Lambda'$, $|p-2|<\delta$, $c\in\partial\Omega$,
$0<r\le\sigma$ and $H_u(c,\rho r)\ge\rho^\nu H_u(c,r)$, then
\[
H_u(c,\rho^{i+1}r)\ge\rho^{\nu+1}H_u(c,\rho^ir)\qquad\text{for all }i\ge0 .
\]
\end{lemma}

\begin{proof}
If $\Omega$ is of class $C^{1,\alpha}$ we choose $\nu'\in[\nu,\nu+1]$ such that $|\nu'-n-2i|\ge\frac14$ for every integer $i$, and we apply Lemma~\ref{lem:oneb}(i) with this exponent, inductively.

Let $\Omega$ be convex. Let $J$ be the number of the eigenvalues $\mu$ of the Laplacian in the whole sphere $S^{n-1}$, repeated according to their multiplicity, such that $2\alpha+n\le\nu+2$, where $\alpha\ge0$ is the solution of $\alpha(\alpha+n-2)=\mu$. Since $\mu_j(S)$ is at
least the $j$-th eigenvalue of the sphere for every $S\subset S^{n-1}$, we have
\begin{equation}\label{eq:J}
\beta_j(c,r)\le\nu+2\quad\Longrightarrow\quad j\le J .
\end{equation}
Let $\varepsilon=\frac1{4(J+1)}$ and $\nu_l=\nu+\frac l{J+1}$, $l=0,\dots,J$, and let $\sigma$ and $\delta$ be the constants of Lemma~\ref{lem:oneb} for $\varepsilon$ and $N_0=\nu+1$. Let
$r_i=\rho^ir$. We say that $l$ is \emph{blocked} at the step $i$ by $j$ if $|\nu_l-\beta_j(c,r_i)|<\varepsilon$. Let $l_{-1}=0$ and, for $i\ge0$, let $l_i$ be the smallest $l\ge l_{i-1}$ which is not blocked at the step $i$.

We have to show that $l_i$ exists, that is, that we do not go beyond $J$. Each number $l$ that we skip is blocked at some step $i(l)$ by some $j(l)$, and we have
$i(l)\le i(l')$ if $l<l'$. Suppose that $j(l)=j(l')=j$ with $l<l'$. By \eqref{eq:mono},
\[
\beta_j(c,r_{i(l')})\le\beta_j(c,r_{i(l)})<\nu_l+\varepsilon<\nu_{l'}-\varepsilon ,
\]
and $l'$ is not blocked by $j$ at the step $i(l')$, a contradiction. So the numbers $j(l)$ are different, and by \eqref{eq:J} they are at most $J$. Therefore we skip at most $J$ of the $J+1$ numbers.

Now we prove by induction that $H_u(c,\rho r_i)\ge\rho^{\nu_{l_i}}H_u(c,r_i)$ for all $i\ge0$. For $i=0$ this holds because $\nu_{l_0}\ge\nu$. If it holds for $i$, since $l_i$ is not blocked at
this step Lemma~\ref{lem:oneb}(i) gives $H_u(c,\rho r_{i+1})\ge\rho^{\nu_{l_i}}H_u(c,r_{i+1})$, and $l_{i+1}\ge l_i$. As $\nu_{l_i}\le\nu+1$, the lemma is proved.
\end{proof}

To begin the iteration we use the eigenfunctions of the Laplacian.

\begin{lemma}[Finite order]\label{lem:fin}
Let $\Omega$ be as in Lemma~\ref{lem:oneb}, let $e$ be a Dirichlet eigenfunction of the Laplacian in $\Omega$ and $c\in\partial\Omega$. There is $\nu\ge n$ such that
$H_e(c,\rho r)>\rho^\nu H_e(c,r)$ for some arbitrarily small $r$. If $y\in\Omega$, the same is true for $D_e(y,\cdot)$.
\end{lemma}

\begin{proof}
It is enough to show that $H_e(c,\rho^i)\ge\rho^{il}$ for some $l$ and infinitely many $i$. Indeed, if $\nu>l$ and the statement is false for $\nu$, then $H_e(c,\rho^ir)\le\rho^{i\nu}H_e(c,r)$ for some $r=\rho^{i_0}$ and all $i$, and this is a contradiction. The same applies to $D_e$, and at the points $y\in\Omega$ we use that $e$ is real analytic and not constant.

Let $c\in\partial\Omega$ and let $\lambda$ be the eigenvalue of $e$. The function $\widetilde e(x,\tau)=e(x)e^{\sqrt\lambda\,\tau}$ is harmonic in $\Omega\times\R$ and vanishes on
the boundary, and
\[
\int_{B_r(c,0)}\widetilde e^{\,2}\le2r\,e^{2\sqrt\lambda\,r}H_e(c,r),
\]
where $B_r(c,0)$ is a ball of $\R^{n+1}$ and $\widetilde e=0$ outside of $\Omega\times\R$. If $\Omega$ is convex, by the proof of Lemma~\ref{lem:conv} the logarithm of the left-hand side is a convex function of $\ln r$, so it is at least $l\ln r-C$ for some $l$. If $\Omega$ is of class
$C^{1,\alpha}$, the left-hand side satisfies a doubling inequality for small $r$, by~\cite[Theorem~2.2]{KN98}, which is a local result and holds in every dimension; see also~\cite{AE97}. Moreover $\widetilde e$ does not vanish identically near $(c,0)$, by analyticity. In both cases the left-hand side is not smaller than a power of $r$.
\end{proof}

\begin{proposition}[Doubling]\label{prop:doub}
Let $\Omega$ be a bounded domain which is convex or of class $C^{1,\alpha}$, and let $\lambda^*\in\sigma(-\Delta)$. There are $\nu$, $c_0>0$ and $\delta_0>0$ such that, if $|p-2|<\delta_0$ and
$(\lambda,u)$ is an eigenpair of the cluster of $\lambda^*$, for every $y\in\Omega$
there is $r_y\le\sigma_0$ with $c_0d(y)\le r_y\le d(y)$, where $d(y)=\operatorname{dist}(y,\partial\Omega)$, such that $D_u(y,r_y)\ge c_0\,d(y)^\nu$
and
\[
D_u(y,\rho^{i+1}r_y)\ge\rho^\nu D_u(y,\rho^ir_y)\qquad\text{for all }i\ge0 .
\]
\end{proposition}

\begin{proof}
The set $\overline\Omega\times S(V)$ is compact. By \eqref{pfB:eq-close}, for $p$ close to $2$ the eigenfunctions of the cluster are as close as we want, in $H^1_0(\Omega)$, to
$S(V)$. So it is enough to show that each $(\bar y,e)\in\overline\Omega\times S(V)$ has a neighbourhood $U$ such that the statement holds, with constants which depend on $U$, if $y\in\Omega$, $u$ is close to $e$ in $H^1_0(\Omega)$ and $p$ is close to $2$. Then we
cover $\overline\Omega\times S(V)$ with finitely many of these neighbourhoods, and we take the largest $\nu$ and the smallest of the other constants; the inequalities are weaker for larger $\nu$, because $d$ is bounded.
We use that $D_u(y,r)$ and $H_u(y,r)$ are continuous functions of $y$ and $u$ for a fixed $r$.

\step{Interior points} Let $\bar y\in\Omega$. By Lemma~\ref{lem:fin} there are an admissible $\nu$ and $r_0\le\min\{\sigma(\nu),\frac12d(\bar y)\}$, where $\sigma(\nu)$ is that of Lemma~\ref{lem:one}, such that
$D_e(\bar y,\rho r_0)>\rho^\nu D_e(\bar y,r_0)>0$. The inequality is strict and $r_0$ is fixed, so for $y$ close to $\bar y$ and $u$ close to $e$ we have
$D_u(y,\rho r_0)\ge\rho^\nu D_u(y,r_0)$, $D_u(y,r_0)\ge\frac12D_e(\bar y,r_0)$ and $r_0\le d(y)$.
By Lemma~\ref{lem:one} the result follows there with $r_y=r_0$.

\step{Boundary points} Let $\bar y\in\partial\Omega$. We choose, in this order: $\nu_1\ge n$ given by Lemma~\ref{lem:fin} at $\bar y$; the constants $\sigma$ of Lemma~\ref{lem:iter} for $\nu_1$, and $\sigma'$ and $\theta$ of Lemma~\ref{lem:oneb}(ii) for
$N_0=\nu_1+1$; an admissible $\nu_2\ge\nu_1+1$ with $\rho^{\nu_2}\le\theta^2$; then
$r_0\le\min\{\sigma,\sigma',\sigma(\nu_2)\}$ such that $H_e(\bar y,\rho r_0)>\rho^{\nu_1}H_e(\bar y,r_0)$, where $\sigma(\nu_2)$ is that of Lemma~\ref{lem:one}; and finally $s\le\frac{\rho r_0}8$ such that, if
$c\in\partial\Omega\cap B_{2s}(\bar y)$, $u$ is close to $e$ and $p$ is close to $2$,
\[
H_u(c,\rho r_0)\ge\rho^{\nu_1}H_u(c,r_0),\qquad H_u(c,r_0)\ge\tfrac12H_e(\bar y,r_0)>0 .
\]
By Lemma~\ref{lem:iter},
$H_u(c,\rho^{i+1}r_0)\ge\rho^{\nu_1+1}H_u(c,\rho^ir_0)$ for all $i\ge0$. Let
$y\in\Omega\cap B_s(\bar y)$, $d=d(y)<s$, and let $c\in\partial\Omega$ with $|y-c|=d$, so that
$c\in B_{2s}(\bar y)$. We take $i\ge0$ such that $R=\rho^ir_0$ satisfies
$\frac{\rho^2}8\le\frac dR\le\frac\rho8$. By Lemma~\ref{lem:oneb}(ii), with exponent $\nu_1+1$,
\[
D_u\big(y,\tfrac{\rho d}2\big)\ge\theta R^{-2}H_u(c,R)\ge\theta^2D_u\big(y,\tfrac d2\big)\ge\rho^{\nu_2}D_u\big(y,\tfrac d2\big) .
\]
As $\frac d2\le\sigma(\nu_2)$, Lemma~\ref{lem:one} gives the inequalities of the
statement with $r_y=\frac d2$ and exponent $\nu_2$. Finally,
\[
D_u\big(y,\tfrac d2\big)\ge\theta R^{-2}H_u(c,R)\ge\theta R^{-2}\rho^{i(\nu_1+1)}H_u(c,r_0)\ge C^{-1}d^{\,\nu_1+1} .\qedhere
\]
\end{proof}

\begin{proof}[Proof of Proposition~\ref{prop:grad}]
Let $u$ be as in Proposition~\ref{prop:doub} and $f=|\nabla u|^2$, which is a continuous function.

\step{Step 1: a reverse H\"older inequality} There are $\kappa\in(0,1)$ and $C$ such that, for
$y\in\Omega$ and $0<s\le\kappa d(y)$,
\begin{equation}\label{eq:rh}
\sup_{B_s(y)}f\le\frac C{|B_s|}\int_{B_s(y)}f,\qquad
\sup_{B_{4\sqrt n\,s}(y)}f\le C\sup_{B_s(y)}f .
\end{equation}
Indeed, by Lemma~\ref{lem:resc}, $\sup_{B_{r/2}(y)}f\le Cr^{-n}D_u(y,r)$ if $r=\rho^ir_y$. Given
$s$ we choose $i\ge0$ with $8\sqrt n\,s\le\rho^ir_y<32\sqrt n\,s$, which is possible if
$8\sqrt n\,\kappa\le c_0$. Applying Proposition~\ref{prop:doub} a number of times which depends only
on $n$ we get $D_u(y,\rho^ir_y)\le CD_u(y,s)$, and both inequalities follow.

\step{Step 2: a cube} Let $K_0$ be a cube whose side is at most $\kappa'd(y)$ for all $y\in K_0$,
with $\kappa'$ small depending on $\kappa$ and $n$. For a cube $K$ let $S_K=\sup_Kf$. By
\eqref{eq:rh} there is $C_1\ge1$ such that, for every dyadic subcube $K$ of $K_0$,
$S_K\le C_1|K|^{-1}\int_Kf$ and $S_{\widehat K}\le C_1S_K$, where $\widehat K$ is the dyadic
parent of $K\ne K_0$. Moreover $S_K>0$. Let $\tau=\frac1{2C_1}$. From
\[
\frac{S_K}{C_1}\le\frac1{|K|}\int_Kf\le\tau S_K+S_K\,\frac{|\{f\ge\tau S_K\}\cap K|}{|K|}
\]
we get $|\{f<\tau S_K\}\cap K|\le(1-\tau)|K|$. Let $\mathcal F_1$ be the family of the maximal
dyadic subcubes $K$ of $K_0$ with $S_K<\tau S_{K_0}$. They are disjoint, they cover
$\{f<\tau S_{K_0}\}\cap K_0$ up to a null set because $f$ is continuous, their total measure is
at most $(1-\tau)|K_0|$, and $S_K\ge\tau S_{K_0}/C_1$ because $\widehat K\notin\mathcal F_1$. We
repeat the construction in each cube of $\mathcal F_1$, and so on. With $\tau_1=\tau/C_1$ we obtain
\[
|\{f<\tau_1^{\,j}S_{K_0}\}\cap K_0|\le(1-\tau)^j|K_0|,\qquad j\ge0 .
\]
Hence, if $\gamma\in(0,1]$ is so small that $\tau_1^{-\gamma/2}(1-\tau)<1$,
\[
\int_{K_0}|\nabla u|^{-\gamma}=\int_{K_0}f^{-\gamma/2}\le C\,|K_0|\,S_{K_0}^{-\gamma/2} .
\]

\step{Step 3: conclusion} We decompose $\Omega$ into Whitney cubes $K_j$ as in Step~2, with side
comparable to the distance to the boundary. Let $y_j$ be the
centre of $K_j$ and $d_j=d(y_j)$. Applying Proposition~\ref{prop:doub} a bounded number of times we
find a ball $B\subset K_j$ with centre $y_j$ and radius comparable to $d_j$ such that
$D_u(y_j,r_{y_j})\le C\int_Bf$, and then
$S_{K_j}\ge C^{-1}d_j^{-n}D_u(y_j,r_{y_j})\ge C^{-1}d_j^{\,\nu}$. If also $\gamma\nu<2$, we get
\[
\int_\Omega|\nabla u|^{-\gamma}\le C\sum_j|K_j|\,d_j^{-\gamma\nu/2}\le C\int_\Omega d^{-\gamma\nu/2}\le C .
\qedhere
\]
\end{proof}

This completes the proofs of Theorems~\ref{thm:main}, \ref{thm:morse} and~\ref{thm:null}.

\begin{remark}\label{rem:ucp}
There is no contradiction with the fact that unique continuation for the $p$-Laplacian is
open if $n\ge3$. The numbers $\sigma(\nu)$ and $\delta(\nu)$ of Lemma~\ref{lem:one} depend on $\nu$,
that is, on a bound for the doubling at \emph{one} scale, and here this bound comes from the eigenfunctions of the Laplacian. If
a solution vanishes in an open set, there is no such bound at small scales near the boundary of this
set, and for a fixed $p\ne2$ the argument says nothing about an arbitrary solution.
\end{remark}

\section{Non-LS eigenvalues}\label{sec:noLS}

In this section we look for eigenvalues which are trapped between the LS eigenvalues that emanate from a multiple eigenvalue of the
Laplacian, first in boxes, then in domains with an axial symmetry, and finally without any symmetry. At the end we count the eigenvalues near a double one.

\subsection{The criterion}
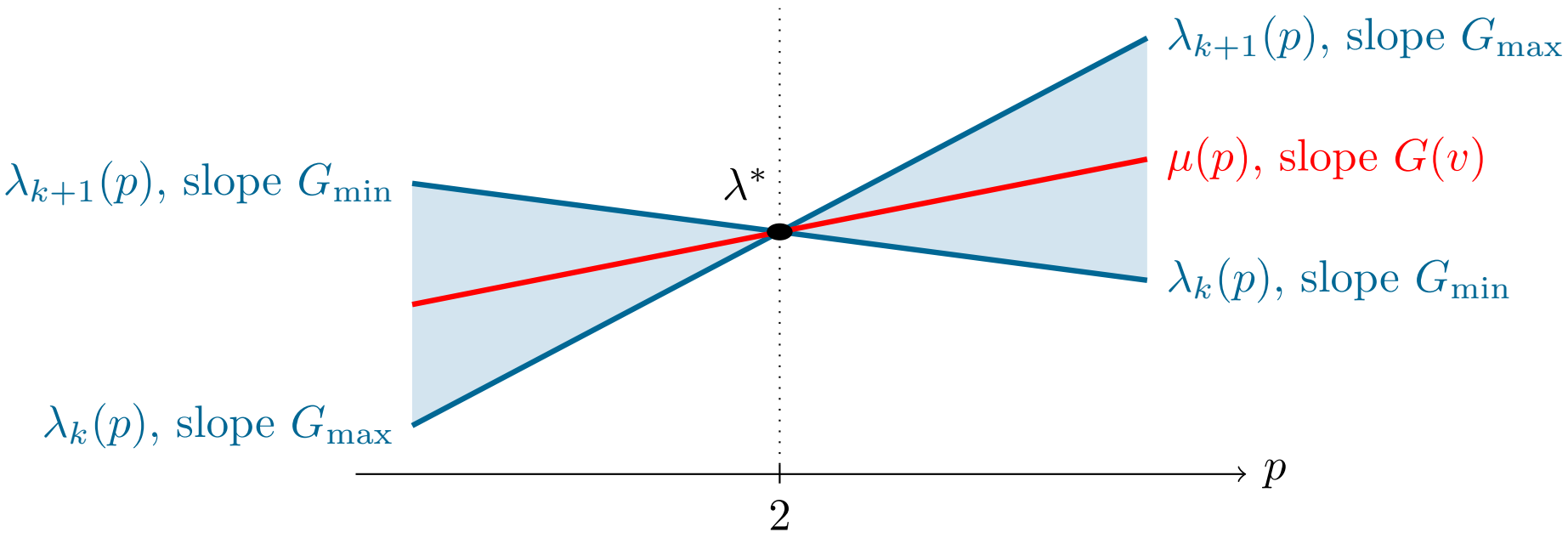
\begin{figure}[ht]
\centering
\begin{tikzpicture}[xscale=2.2,yscale=1.45]
\fill[MidnightBlue!12] (-1.3,-1.04)--(0,0)--(-1.3,0.26)--cycle;
\fill[MidnightBlue!12] (1.3,-0.26)--(0,0)--(1.3,1.04)--cycle;
\draw[->] (-1.5,-1.3)--(1.65,-1.3) node[right]{\small $p$};
\draw (0,-1.35)--(0,-1.25); \node[below] at (0,-1.35) {\small $2$};
\draw[dotted] (0,-1.25)--(0,1.2);
\draw[very thick,MidnightBlue] (-1.3,-1.04)--(0,0)--(1.3,-0.26) node[right]{\small $\lambda_k(p)$, slope $G_{\min}$};
\draw[very thick,MidnightBlue] (-1.3,0.26)--(0,0)--(1.3,1.04) node[right]{\small $\lambda_{k+1}(p)$, slope $G_{\max}$};
\draw[very thick,red] (-1.3,-0.39)--(1.3,0.39) node[right]{\small $\mu(p)$, slope $G(v)$};
\node[MidnightBlue,left] at (-1.3,0.26) {\small $\lambda_{k+1}(p)$, slope $G_{\min}$};
\node[MidnightBlue,left] at (-1.3,-1.04) {\small $\lambda_k(p)$, slope $G_{\max}$};
\fill (0,0) circle (1.3pt); \node[above] at (-0.12,0.08) {\small $\lambda^*$};
\end{tikzpicture}
\caption{The mechanism for a double eigenvalue $\lambda^*$ of the Laplacian
(a common linear term has been subtracted). By Theorem~\ref{thm:expansion}
the two LS eigenvalues near $\lambda^*$ are, to first order, the boundary of
the shaded region. An eigenvalue $\mu(p)$ whose slope $G(v)$ lies
strictly between $G_{\min}$ and $G_{\max}$ stays inside the region for
$p\ne2$, so it is not LS.}\label{fig:mechanism}
\end{figure}

Consider a multiple eigenvalue $\lambda^*$ of the Laplacian. By
Theorem~\ref{thm:expansion}, to first order the LS eigenvalues of the cluster
fill a wedge with vertex at $(2,\lambda^*)$. A branch of eigenvalues which
leaves $\lambda^*$ with a slope strictly inside the wedge is trapped. See
Figure~\ref{fig:mechanism}.

\begin{theorem}[Criterion]\label{thm:criterion}
Assume that $\Omega$ has property \ref{L}. Let
$\lambda^*=\lambda_k(2)=\dots=\lambda_{k+m-1}(2)$ be an eigenvalue of the
Dirichlet Laplacian in $\Omega$ of multiplicity $m\ge2$ and eigenspace $V$,
and let $v\in V$ be such that
\begin{equation}\label{eq:between}
\min_{V\setminus\{0\}}G<G(v)<\max_{V\setminus\{0\}}G .
\end{equation}
Let $\mu(p)$, for $p$ close to $2$, be eigenvalues of the $p$-Laplacian in
$\Omega$ with
\begin{equation}\label{eq:mu}
\mu(p)=\lambda^*+(p-2)\,G(v)+o(|p-2|).
\end{equation}
Then there is $\delta>0$ such that
$\lambda_k(p)<\mu(p)<\lambda_{k+m-1}(p)$ for $0<|p-2|<\delta$. In particular,
if $m=2$, then $\mu(p)$ is a non-LS eigenvalue for $0<|p-2|<\delta$.
\end{theorem}

\begin{proof}
Let $G_{\min}$ and $G_{\max}$ be the extreme values in \eqref{eq:between} and
$\gamma=\min\{G(v)-G_{\min},\,G_{\max}-G(v)\}>0$. By
Theorem~\ref{thm:expansion}, for $p>2$ we have
$\lambda_k(p)=\lambda^*+(p-2)G_{\min}+o(p-2)$ and
$\lambda_{k+m-1}(p)=\lambda^*+(p-2)G_{\max}+o(p-2)$, and for $p<2$ the roles
of $G_{\min}$ and $G_{\max}$ are exchanged. In both cases
$\mu(p)-\lambda_k(p)$ and $\lambda_{k+m-1}(p)-\mu(p)$ are at least
$\gamma|p-2|-o(|p-2|)$, which is positive for $|p-2|$ small. If $m=2$, then
$\mu(p)$ is not LS by~\ref{F4}.
\end{proof}

To verify \eqref{eq:between} it is enough to find
$v',v''\in V$ with $G(v')<G(v)<G(v'')$. It remains to find the branch
$\mu(p)$. We do it in three ways: with the reflections of
Corollary~\ref{cor:deriv}(ii), in boxes; with the symmetry classes, in domains
with a symmetry; and with a linking argument, which does not use any symmetry.

\subsection{Boxes}
We need a double eigenvalue whose two modes are not related by a symmetry. In
the rectangle $R_a$ two modes $(j,k)\ne(j',k')$ have the same eigenvalue when
$a^2=(j'^2-j^2)/(k^2-k'^2)$. We use two such accidental degeneracies. In
\emph{case A} we take $a^2=8/3$ and
$\lambda^*=\frac{35}{8}\pi^2=\lambda_3(2)=\lambda_4(2)$, with modes
$v_1=(1,2)$ and $v_2=(3,1)$. In \emph{case B} we take $a^2=7/5$ and
$\lambda^*=\frac{108}{7}\pi^2=\lambda_{10}(2)=\lambda_{11}(2)$, with modes
$v_1=(3,3)$ and $v_2=(4,2)$.

\begin{proposition}[Enclosures of $G$]\label{prop:validation}
Let $v_1,v_2$ be the modes above, normalized as
$\frac{2}{\sqrt a}\sin(j\pi x/a)\sin(k\pi y)$, and
$v^*=\cos\theta^*v_1+\sin\theta^*v_2$, with $\theta^*=1.00094$ in case A and
$\theta^*=0.92875$ in case B \textup{(}exact decimal numbers\textup{)}. Then,
in case A,
\[
G(v_1)\in[77.281,\,77.284],\qquad G(v_2)\in[73.561,\,73.563],\qquad G(v^*)\in[72.448,\,72.451],
\]
and in case B,
\[
G(v_1)\in[347.597,\,347.600],\qquad G(v_2)\in[353.478,\,353.480],\qquad G(v^*)\in[357.027,\,357.030].
\]
In particular $G(v^*)<G(v_2)<G(v_1)$ in case A and $G(v_1)<G(v_2)<G(v^*)$
in case B: in both cases $G(v_2)$ is strictly intermediate. Moreover, for every
$\theta\in[\theta^*,\pi-\theta^*]$, we have
$G(\cos\theta\,v_1+\sin\theta\,v_2)<G(v_1)$ in case A and
$G(\cos\theta\,v_1+\sin\theta\,v_2)>G(v_1)$ in case B.
\end{proposition}

Each value of $G$ is a combination of two integrals of elementary functions.
We enclose these integrals rigorously with interval arithmetic in
Appendix~\ref{app:val}. The last statement of the proposition will be used only in
Theorem~\ref{thm:open}. Propositions~\ref{prop:validation} and~\ref{prop:morse} are the only steps in our proofs
which use the computer, and they are only needed for concrete rectangles and boxes. Here we only use the order of these values of $G$,
and not the values themselves. In each case, the three intervals above are at distance greater than $1$ from each other.

\begin{theorem}[Two rectangles]\label{thm:rect}
Let $R_a=(0,a)\times(0,1)$.
\begin{enumerate}[label=\textup{(\Alph*)}]
\item If $a=\sqrt{8/3}$, there is $\delta>0$ such that, for every
$p\in(2-\delta,2+\delta)$ with $p\ne2$,
\[
\lambda_3(p;R_a)\;<\;\lambda_1\big(p;(0,\tfrac a3)\times(0,1)\big)\;<\;\lambda_4(p;R_a).
\]
\item If $a=\sqrt{7/5}$, there is $\delta>0$ such that, for every
$p\in(2-\delta,2+\delta)$ with $p\ne2$,
\[
\lambda_{10}(p;R_a)\;<\;\lambda_1\big(p;(0,\tfrac a4)\times(0,\tfrac12)\big)\;<\;\lambda_{11}(p;R_a).
\]
\end{enumerate}
In particular, in both cases the reflection eigenvalue in the middle is a
non-LS eigenvalue of $R_a$ for every such $p$.
\end{theorem}

\begin{proof}
In
$R_a$ with $a^2=8/3$ the mode $(j,k)$ has eigenvalue
$\frac{\pi^2}8(3j^2+8k^2)$. The equation $3j^2+8k^2=35$ has only the
solutions $(1,2)$ and $(3,1)$, and the smaller values of $3j^2+8k^2$ are
$11$ and $20$, attained once each. Hence $\lambda^*=\frac{35}8\pi^2$ is
double and $\lambda^*=\lambda_3(2)=\lambda_4(2)$. With $a^2=7/5$ the
eigenvalue of the mode $(j,k)$ is $\frac{\pi^2}7(5j^2+7k^2)$. The equation
$5j^2+7k^2=108$ has only the solutions $(3,3)$ and $(4,2)$, and the smaller
values of $5j^2+7k^2$ are $12,27,33,48,52,68,73,83,87$, attained once each.
Hence $\lambda^*=\frac{108}7\pi^2=\lambda_{10}(2)=\lambda_{11}(2)$.

So in both cases $m=2$ and, by Proposition~\ref{prop:validation}, the extreme values $G_{\min}$ and $G_{\max}$ of
$G$ on $V\setminus\{0\}$ satisfy
\begin{align*}
G_{\min}&\le G(v^*)<G(v_2)<G(v_1)\le G_{\max}&&\text{in case A},\\
G_{\min}&\le G(v_1)<G(v_2)<G(v^*)\le G_{\max}&&\text{in case B}.
\end{align*}
Thus~\eqref{eq:between} holds for $v=v_2$, the mode $(3,1)$ in case A and
the mode $(4,2)$ in case B, whose cells are $(0,\frac a3)\times(0,1)$ and
$(0,\frac a4)\times(0,\frac12)$ respectively. By
Corollary~\ref{cor:deriv}(ii), Theorem~\ref{thm:criterion} applies with $k=3$
and with $k=10$ to the first eigenvalues of these cells, and it gives the two chains of
inequalities. By~\ref{F4}, the eigenvalue in the middle is not LS.
\end{proof}

Here the domain is fixed, both sides of $p=2$ are covered, and
the non-LS eigenvalue is identified. In case A it is neither $\lv$ nor
$\lh$. To pass to higher dimensions we multiply the rectangle by a large
cube.

\begin{theorem}[Boxes in every dimension]\label{thm:dim}
For every $n\ge2$ there are a box $Q_n\subset\R^n$ and $\delta_n>0$ such that
$Q_n$ has a non-LS eigenvalue for every $p\in(2-\delta_n,2+\delta_n)$ with
$p\ne2$. One can take $Q_n=R_a\times(0,c)^{n-2}$ with $a^2=8/3$ or $a^2=7/5$
and any sufficiently large $c$ with $c^2\notin\Q$; the non-LS eigenvalue is
$\lambda_1\big(p;T\times(0,c)^{n-2}\big)$, where $T$ is the cell of
Theorem~\ref{thm:rect}.
\end{theorem}

Let
$d\ge1$ and
\[
w_c(z)=\prod_{i=1}^d\sqrt{2/c}\,\sin(\pi z_i/c),\qquad z\in(0,c)^d,
\]
the normalized first eigenfunction of the cube $(0,c)^d$. The next lemma
says that, up to an additive constant, $G$ on $V\otimes w_c$ converges to
$G$ on $V$, uniformly.

\begin{lemma}[Lifting]\label{pfA:lift}
Let $R\subset\R^2$ be a rectangle and $V$ an eigenspace of the Dirichlet
Laplacian in $R$, with eigenvalue $\lambda_V$. Then there are numbers $K_c$
such that
\[
\sup\big\{\big|G_{R\times(0,c)^d}(v\otimes w_c)-G_R(v)-K_c\big|:\ v\in V,\ \|v\|_2=1\big\}\longrightarrow0
\qquad(c\to\infty).
\]
\end{lemma}

\begin{proof}
Let $w=w_c$, $u=v\otimes w$ and $f(\rho)=\frac12\rho\ln\rho$. Then
$\int u^2=1$ and $R_2(u)=\lambda_V+\varepsilon_c$, with
$\varepsilon_c=d\pi^2/c^2$. First,
$\int u^2\ln|u|=\int_Rv^2\ln|v|+\int w^2\ln w$. Second,
$|\nabla u|^2=w^2\big(|\nabla v|^2+v^2q\big)$ with $q=|\nabla w|^2/w^2$, so
\[
\int|\nabla u|^2\ln|\nabla u|=\frac12\int\big(w^2|\nabla v|^2+v^2|\nabla w|^2\big)\ln w^2
+\int w^2f\big(|\nabla v|^2+v^2q\big).
\]
The first term equals
$\frac12\lambda_V\int w^2\ln w^2+\frac12\int|\nabla w|^2\ln w^2$ and does
not depend on $v$. We compare the second one with
$\int w^2f(|\nabla v|^2)=\int_R|\nabla v|^2\ln|\nabla v|$. There is $M$
with $|\nabla v|^2,v^2\le M$ on the unit sphere of $V$, and for
$0\le\rho\le M$, $r\ge0$ we have $|f(\rho+r)-f(\rho)|\le C\omega_1(r)$ with
the increasing function $\omega_1(r)=r(1+|\ln r|)+r\ln(1+r)$. With
$\zeta=z/c$,
\[
\Big|\int w^2f\big(|\nabla v|^2+v^2q\big)-\!\int_R|\nabla v|^2\ln|\nabla v|\Big|
\le C\!\int_{(0,1)^d}\prod_i\sin^2(\pi\zeta_i)\,\omega_1\Big(\frac{M\pi^2}{c^2}\sum_i\cot^2(\pi\zeta_i)\Big)d\zeta .
\]
The integrand tends to $0$ pointwise as $c\to\infty$, and for $c\ge1$ it
is dominated by
$C\prod_i\sin^2(\pi\zeta_i)\,\big(1+\sum_i\cot^2(\pi\zeta_i)\big)^{1+\beta}$,
which is integrable if $0<\beta<\frac12$. By dominated convergence the
difference tends to $0$, uniformly in $v$. Finally,
$R_2(u)\int u^2\ln|u|=(\lambda_V+\varepsilon_c)\big(\int_Rv^2\ln|v|+\int w^2\ln w\big)$,
and its part depending on $v$ is $\lambda_V\int_Rv^2\ln|v|+O(\varepsilon_c)$,
uniformly on the unit sphere of $V$. Collecting the terms which do not
depend on $v$ into $K_c$ gives the statement.
\end{proof}

\begin{proof}[Proof of Theorem~\ref{thm:dim}]
For $n=2$ this is Theorem~\ref{thm:rect}. Let $n\ge3$, $d=n-2$, let
$R=R_a$ be one of the two rectangles of Theorem~\ref{thm:rect}, and let
$V=\operatorname{span}\{v_1,v_2\}$, $\lambda_V=\lambda^*$ and $v^*$ be as in
Proposition~\ref{prop:validation}. Let $c^2\notin\Q$ and
$Q=R\times(0,c)^d$.

The eigenvalues of $Q$ are $\pi^2(j^2/a^2+k^2)+\pi^2c^{-2}\sum_il_i^2$ with
$j,k,l_i\in\N$. If such a number equals $\lambda^*_c:=\lambda_V+d\pi^2/c^2$,
then $(\sum_il_i^2-d)/c^2$ is rational, because $a^2\in\Q$ and
$\lambda_V/\pi^2\in\Q$. Since $c^2\notin\Q$, this forces $\sum_il_i^2=d$,
that is, all $l_i=1$, and then $(j,k)$ is one of the two modes of $V$.
Thus the eigenspace of $\lambda^*_c$ is exactly $V\otimes w_c$. It has
dimension $2$, it is spanned by the products of sines $v_i\otimes w_c$, and
the cell of $v_i\otimes w_c$ is the product of the cell of $v_i$ with
$(0,c)^d$.

By Lemma~\ref{pfA:lift}, the differences
$G(v_2\otimes w_c)-G(v_1\otimes w_c)$ and
$G(v_2\otimes w_c)-G(v^*\otimes w_c)$ converge, as $c\to\infty$, to the
corresponding differences for $G_R$. By
Proposition~\ref{prop:validation} the latter are nonzero and have opposite
signs. So for $c$ large, with $c^2\notin\Q$, \eqref{eq:between} holds in
$Q$ for $v=v_2\otimes w_c$, and Theorem~\ref{thm:criterion} and
Corollary~\ref{cor:deriv}(ii) apply with $m=2$. The non-LS eigenvalue is $\lambda_1(p;T\times(0,c)^d)$, where $T$ is
the cell of $v_2$.
\end{proof}

\subsection{Domains with an axial symmetry}
Boxes are not essential, and the first way to see it is to use a symmetry. Let
$\Omega$ be invariant under a reflection $\sigma$, and let $\lambda^*$ be a double
eigenvalue of the Laplacian whose eigenspace is generated by an even function
$e$ and an odd function $o$ with respect to $\sigma$. Then $\lambda^*$ is
\emph{simple} in the class of odd functions, and also in the class of even
functions. Hence each class gives a well defined branch of eigenvalues of
$\Omega$ through $\lambda^*$, and its slope is given by
Corollary~\ref{cor:deriv}(i).

\begin{theorem}[Domains with an axial symmetry]\label{thm:sym}
Let $\Omega$ be a bounded domain which is convex or of class $C^{1,\alpha}$, or
more generally a domain with property \ref{L}, and which is invariant under a
reflection $\sigma$.
Let $\lambda^*=\lambda_k(2)=\lambda_{k+1}(2)$ be a double eigenvalue of the
Dirichlet Laplacian in $\Omega$ with eigenspace
$V=\operatorname{span}\{e,o\}$, where $e$ is even and $o$ is odd with respect
to $\sigma$. Let $v$ be one of the functions $e$, $o$, and assume that
\[
\min_{V\setminus\{0\}}G<G(v)<\max_{V\setminus\{0\}}G .
\]
Then there is $\delta>0$ such that, for $0<|p-2|<\delta$, the $p$-Laplacian in
$\Omega$ has a non-LS eigenvalue $\mu(p)\in(\lambda_k(p),\lambda_{k+1}(p))$,
which has an eigenfunction with the same parity as $v$.
\end{theorem}

\begin{proof}
Let $\Gamma=\{I,\sigma\}$ and $\chi(\sigma)=1$ if $v=e$, $\chi(\sigma)=-1$ if
$v=o$. Then $V\cap X^\chi_2=\R v$, so $\lambda^*$ is a simple eigenvalue of the
Laplacian restricted to $X^\chi_2$, say $\lambda^*=\lambda^\chi_j(2)$. Let
$\mu(p)=\lambda^\chi_j(p;\Omega)$. As we saw in Section~\ref{ss:sym}, it is an
eigenvalue of $\Omega$ with an eigenfunction in $X^\chi_p$, and by
Corollary~\ref{cor:deriv}(i) it satisfies \eqref{eq:mu}. The result follows
from Theorem~\ref{thm:criterion} with $m=2$.
\end{proof}

The same proof works for any finite group $\Gamma$ of isometries of $\Omega$ and
any homomorphism $\chi$ into $\{1,-1\}$ such that $V\cap X^\chi_2$ has dimension
one. The rectangles of Theorem~\ref{thm:rect} are examples of this situation,
since their two modes have different parity with respect to one of the axes.

The symmetry has another consequence. In these rectangles neither
$e$ nor $o$ is a minimum of $G$ (in case A) or a maximum (in case B). In such a
situation one of the two LS eigenvalues is not simple.

\begin{proposition}[LS eigenvalues which are not simple]\label{prop:nonsimple}
Let $\Omega$, $\sigma$, $\lambda^*$, $e$ and $o$ be as in Theorem~\ref{thm:sym}, and
let $G_{\min}$ and $G_{\max}$ be the extreme values of $G$ on $V\setminus\{0\}$.
If $G_{\min}<\min\{G(e),G(o)\}$ then, for $p\ne2$ close to $2$, the LS eigenvalue
with slope $G_{\min}$, which is $\lambda_k(p)$ if $p>2$ and $\lambda_{k+1}(p)$ if
$p<2$, is not simple. If $G_{\max}>\max\{G(e),G(o)\}$, the same holds for the one
with slope $G_{\max}$.

In particular, for the rectangle $R_a$ with $a^2=8/3$, $\lambda_3(p)$ is not
simple for $p>2$ close to $2$, and $\lambda_4(p)$ is not simple for $p<2$ close to
$2$. If $a^2=7/5$, the same holds for $\lambda_{11}(p)$ if $p>2$ and for
$\lambda_{10}(p)$ if $p<2$.
\end{proposition}

\begin{proof}
We prove the first statement; the second one is identical. Let $\mu(p)$ be that
LS eigenvalue, so that $\mu(p)=\lambda^*+(p-2)G_{\min}+o(|p-2|)$ by
Theorem~\ref{thm:expansion}. Suppose that $\mu(p_i)$ is simple for some
$p_i\to2$, $p_i\ne2$, with normalized eigenfunction $u_i$. Since $u_i\circ\sigma$
is also a normalized eigenfunction, $u_i\circ\sigma=\pm u_i$, and passing to a
subsequence the sign does not depend on $i$. By Proposition~\ref{prop:slopes}, for
a further subsequence $u_i\to v\in V$ with $\|v\|_2=1$ and $G(v)=G_{\min}$. Then
$v\circ\sigma=\pm v$, so $v$ is a multiple of $e$ or of $o$, and
$G_{\min}\in\{G(e),G(o)\}$, a contradiction.

In case A the mode $(1,2)$ is odd and the mode $(3,1)$ is even with respect to
$(x,y)\mapsto(x,1-y)$, and $G_{\min}\le G(v^*)<G(v_2)<G(v_1)$ by
Proposition~\ref{prop:validation}. In case B the mode $(3,3)$ is even and the mode
$(4,2)$ is odd with respect to $(x,y)\mapsto(a-x,y)$, and
$G_{\max}\ge G(v^*)>G(v_2)>G(v_1)$.
\end{proof}

\subsection{Domains without symmetry}
In the previous proposition $G$ has two different minima on the projective line of
$V$, namely $v$ and $v\circ\sigma$. Between them there is a maximum on each of the
two arcs. One of them is the global maximum and gives the other LS eigenvalue. If
the other one is smaller, then it should give a non-LS eigenvalue. We now show
that this is indeed the case, and that the symmetry plays no role.

Let $\lambda^*=\lambda_k(2)=\lambda_{k+1}(2)$ be a double eigenvalue of the
Laplacian in $\Omega$, let $\{a,b\}$ be an $L^2$-orthonormal basis of its
eigenspace $V$, and
\[
v(\theta)=\cos\theta\,a+\sin\theta\,b,\qquad g(\theta)=G(v(\theta)),
\]
which is a continuous $\pi$-periodic function.

\begin{theorem}[Domains without symmetry]\label{thm:link}
Assume that $\Omega$ has property \ref{L}, and let $\lambda^*$ and $g$ be as above.
Suppose that there are $r_1<\theta_0<r_2$, with $r_2-r_1\le\pi$, such that
\begin{equation}\label{eq:isol}
g(\theta_0)=\max_{[r_1,r_2]}g>\max\{g(r_1),g(r_2)\}\quad\text{or}\quad
g(\theta_0)=\min_{[r_1,r_2]}g<\min\{g(r_1),g(r_2)\}.
\end{equation}
Then, for $p\ne2$ close to $2$, there is an eigenvalue of the $p$-Laplacian in
$\Omega$ with $\mu(p)=\lambda^*+(p-2)\,g(\theta_0)+o(|p-2|)$. If moreover
$\min g<g(\theta_0)<\max g$, then $\lambda_k(p)<\mu(p)<\lambda_{k+1}(p)$, and
$\mu(p)$ is not an LS eigenvalue.
\end{theorem}

For instance, \eqref{eq:isol} holds if $\theta_0$ is a strict local extremum of $g$.
The proof is a linking argument. We need two lemmas.

\begin{lemma}\label{lem:deform}
Let $X=W^{1,p}_0(\Omega)\setminus\{0\}$ and $0<A<A'$, and suppose that there are no
eigenvalues of the $p$-Laplacian in $[A,A']$. Then there is a continuous map
$\eta\colon[0,1]\times X\to X$ such that $\eta_0(u)=u$, the function
$\tau\mapsto R_p(\eta_\tau(u))$ is nonincreasing, and $R_p(\eta_1(u))\le A$ if
$R_p(u)\le A'$.
\end{lemma}

\begin{proof}
This is the classical deformation lemma; we only explain how to use it here. The
functional $R_p$ is of class $C^1$ in $X$ and homogeneous of degree $0$, and its
critical values are the eigenvalues. It satisfies the Palais--Smale condition on
the unit sphere of $X$, by the compactness of the embedding
$W^{1,p}_0(\Omega)\subset L^p(\Omega)$ and the $(S_+)$ property of the
$p$-Laplacian. So there are $\varepsilon',c>0$ such that $\|R_p'(u)\|\ge c$ if
$\|u\|=1$ and $A-\varepsilon'\le R_p(u)\le A'+\varepsilon'$, a set where $\|R_p'\|$ is
also bounded. We take a locally
Lipschitz pseudo-gradient field on the unit sphere, we extend it to $X$ as a
homogeneous field of degree $1$, and we multiply it by a cut-off function of
$R_p(u)$. The resulting field $\mathcal V$ is locally Lipschitz and
$\|\mathcal V(u)\|\le C\|u\|$, so the flow of $-\mathcal V$ is defined for all
times and does not reach the origin. As long as $R_p\in[A,A']$, $R_p$ decreases
along the flow at a rate bounded away from zero, and $\eta$ is the flow with the
time rescaled.
\end{proof}

Let $e_1,\dots,e_{k-1}$ be orthonormal eigenfunctions of the Laplacian for the
eigenvalues smaller than $\lambda^*$, and for $u\in X$ let
\[
\alpha(u)=\Big(\int_\Omega ue_j\Big)_{j<k}\in\R^{k-1},\qquad
\beta(u)=\Big(\int_\Omega ua,\int_\Omega ub\Big)\in\R^2 .
\]

\begin{lemma}\label{lem:ltheta}
Let $t=p-2$. There is a function $\omega_0(t)=o(|t|)$ such that, if $u\in X$,
$\alpha(u)=0$ and $\beta(u)=s(\cos\theta,\sin\theta)$ for some $s\in\R$, then
$R_p(u)\ge\lambda^*+t\,g(\theta)-\omega_0(t)$.
\end{lemma}

\begin{proof}
The function $u$ is orthogonal to $e_1,\dots,e_{k-1}$ and to
$v(\theta+\frac\pi2)$. For fixed $\theta$ this is Proposition~\ref{pfA:lower}
with these $k$ constraints and $E=\R v(\theta)$. For the uniformity we repeat its
proof with $\theta_i\to\theta$ and $p_i\to2$. The minimizers $u_i$ are bounded in
the Lipschitz norm by \ref{L}, and a subsequence converges to $\pm v(\theta)$ in
$H^1_0(\Omega)$, with gradients converging almost everywhere. Since
$R_2(u_i)\ge\lambda^*$, as in \eqref{pfA:key} we get
$R_{p_i}(u_i)-\lambda^*\ge(p_i-2)g(\theta)+o(|p_i-2|)$, and
$g(\theta_i)\to g(\theta)$.
\end{proof}

\begin{proof}[Proof of Theorem~\ref{thm:link}]
The last statement is Theorem~\ref{thm:criterion}. For the first one we may assume
$\theta_0=0$, that is, $v(\theta_0)=a$. Then $r_1<0<r_2$ and
$|r_1|,|r_2|<\pi$. Let $c_0=g(0)$,
$\gamma_0=\min_i|g(r_i)-c_0|>0$ and $0<\varepsilon<\gamma_0/4$. It is enough to show
that, for $|t|$ small, there is an eigenvalue in $[A,A']$, with
\[
A=\lambda^*+tc_0-\varepsilon|t|,\qquad A'=\lambda^*+tc_0+\varepsilon|t| .
\]
Then we can take as $\mu(p)$ an eigenvalue at minimal distance from $\lambda^*+tc_0$,
which exists because $\sigma_p(\Omega)$ is closed. Suppose that there are no
eigenvalues in $[A,A']$, and let $\eta$ be given by Lemma~\ref{lem:deform}. For $x\in\R^{k-1}$, $|x|\le1$, let
\[
U(x,\theta)=\sum_{j<k}x_je_j+\sqrt{1-|x|^2}\,v(\theta).
\]
By \eqref{pfA:claim}, uniformly in $x$ and $\theta$,
\begin{equation}\label{eq:Uup}
R_p\big(U(x,\theta)\big)\le\lambda^*+t\,g(\theta)+Ct^2\ln^2|t| ,
\end{equation}
and if $|x|=1$ the left-hand side is at most $\lambda_{k-1}(2)+C|t|<A$. Since $t$
can be positive or negative, there are two cases.

\emph{Case 1: $tg$ has a maximum at $0$ in $[r_1,r_2]$.} Let
$\Delta=\{|x|\le1\}\times[r_1,r_2]$ and
\[
F_\tau(x,\theta)=\Big(\alpha(\eta_\tau(U)),\int_\Omega\eta_\tau(U)\,b\Big)\in\R^k,\qquad U=U(x,\theta).
\]
By \eqref{eq:Uup}, for $|t|$ small $R_p(U)\le A'$ in $\Delta$, and $R_p(U)<A$ on
$\partial\Delta$, because $tg(r_i)\le tc_0-\gamma_0|t|$. If
$F_\tau(x,\theta)=0$, then Lemma~\ref{lem:ltheta} with $\theta=0$ gives
$R_p(\eta_\tau(U))\ge\lambda^*+tc_0-\omega_0(t)>A$. As $R_p$ does not increase
along $\eta$, $F_\tau$ does not vanish on $\partial\Delta$, for any $\tau$. Now
$F_0(x,\theta)=(x,\sqrt{1-|x|^2}\sin\theta)$ has only one zero in the interior of
$\Delta$, the origin, where its Jacobian is positive. So
$\deg(F_1,\Delta,0)=\deg(F_0,\Delta,0)=1$, and $F_1$ vanishes at some
$(x,\theta)$. At this point $A<R_p(\eta_1(U))\le A$, a contradiction.

\emph{Case 2: $tg$ has a minimum at $0$ in $[r_1,r_2]$.} Now let
$\Delta=\{|x|\le1\}\subset\R^{k-1}$ and $U(x)=U(x,0)$. By \eqref{eq:Uup},
$R_p(U(x))\le A'$ in $\Delta$ and $R_p(U(x))<A$ if $|x|=1$. Let
$\mathcal C=\{s(\cos\theta,\sin\theta):s\ge0,\ r_1\le\theta\le r_2\}$, a closed
sector of the plane. If $\alpha(u)=0$ and $\beta(u)\in\mathcal C$, then
Lemma~\ref{lem:ltheta} gives, for some $\theta\in[r_1,r_2]$,
\begin{equation}\label{eq:sector}
R_p(u)\ge\lambda^*+tg(\theta)-\omega_0(t)\ge\lambda^*+tc_0-\omega_0(t)>A .
\end{equation}
If moreover $\beta(u)\in\partial\mathcal C$, we can take $\theta=r_i$ (also if
$\beta(u)=0$), and then
$R_p(u)\ge\lambda^*+tc_0+\gamma_0|t|-\omega_0(t)>A'$. For $\tau\in[0,1]$ let
\[
f_\tau(x)=\alpha\big(\eta_\tau(U(x))\big),\qquad
O_\tau=\big\{|x|<1:\ \beta\big(\eta_\tau(U(x))\big)\in\operatorname{int}\mathcal C\big\}.
\]
A zero $x$ of $f_\tau$ with $\beta(\eta_\tau(U(x)))\in\mathcal C$ cannot have
$\beta(\eta_\tau(U(x)))\in\partial\mathcal C$, because $R_p(\eta_\tau(U(x)))\le A'$, and
it cannot have $|x|=1$, because there $R_p<A$. So $f_\tau$ has no zeros on
$\partial O_\tau$, and by the generalized homotopy invariance of the degree,
$\deg(f_\tau,O_\tau,0)$ does not depend on $\tau$. For $\tau=0$ we have
$f_0(x)=x$ and $\beta(U(0))=(1,0)\in\operatorname{int}\mathcal C$, so the degree is
$1$. Hence there is $x$ with $\alpha(\eta_1(U(x)))=0$ and
$\beta(\eta_1(U(x)))\in\mathcal C$, and \eqref{eq:sector} contradicts
$R_p(\eta_1(U(x)))\le A$.
\end{proof}

For a fixed $p$, the construction in the previous proof is stable under small
perturbations of the domain, even if they break the symmetry and the multiplicity
of $\lambda^*$. This gives, for the domains considered here, a positive answer
to a version of a question of Bobkov~\cite[Remark~3.5]{Bob26a} about the stability
of non-LS eigenvalues under nonsymmetric perturbations.

\begin{theorem}[An open set of domains]\label{thm:open}
Let $\Omega_0$ be one of the boxes of Theorems~\ref{thm:rect} and~\ref{thm:dim}
\textup{(}with $c$ large enough\textup{)}, or
any domain with property \ref{L} and an angle $\theta_0$ as in
Theorem~\ref{thm:link} with $\min g<g(\theta_0)<\max g$. There is $\delta>0$ and,
for each $p$ with $0<|p-2|<\delta$, there is $\rho(p)>0$ such that every domain
$\Omega=\Phi(\Omega_0)$, with $\Phi$ bi-Lipschitz and
$\|D\Phi-I\|_\infty<\rho(p)$, has a non-LS eigenvalue of the $p$-Laplacian in
$(\lambda_k(p;\Omega),\lambda_{k+1}(p;\Omega))$.
\end{theorem}

\begin{proof}
We first check that the boxes satisfy the hypothesis. In the rectangle of case
A let $a=v_1$, $b=v_2$ and $[r_1,r_2]=[\theta^*,\pi-\theta^*]$. By the symmetry
$(x,y)\mapsto(x,1-y)$ we have $g(\pi-\theta)=g(\theta)$, so
$g(r_1)=g(r_2)=G(v^*)$, while $g(\frac\pi2)=G(v_2)>G(v^*)$. Hence the maximum
$g(\theta_0)$ of $g$ in $[r_1,r_2]$ satisfies \eqref{eq:isol}, and
$\min g\le G(v^*)<g(\theta_0)<G(v_1)\le\max g$ by the last statement of
Proposition~\ref{prop:validation}. Case B is analogous, with a minimum and the
symmetry $(x,y)\mapsto(a-x,y)$. By Lemma~\ref{pfA:lift}, up to an additive constant
the functions $g$ of the boxes $R_a\times(0,c)^{n-2}$ converge uniformly to that of
$R_a$ as $c\to\infty$, so they inherit these strict inequalities for $c$ large.

Let now $\varepsilon$ be as in the proof of Theorem~\ref{thm:link}, and so small
that, for $|t|$ small, $\lambda_k(p;\Omega_0)<A$ and $A'<\lambda_{k+1}(p;\Omega_0)$. We
fix such a $p\ne2$. For $u\in W^{1,p}_0(\Omega_0)\setminus\{0\}$ let
$\widetilde R(u)=R_p(u\circ\Phi^{-1};\Omega)$. Since $u\mapsto u\circ\Phi^{-1}$ is
an isomorphism between the Sobolev spaces, this functional is even, homogeneous
of degree $0$ and of class $C^1$, it satisfies the Palais--Smale condition, and its
critical values are the eigenvalues of the $p$-Laplacian in $\Omega$. Moreover
$|\widetilde R-R_p|\le C\rho R_p$ if $\|D\Phi-I\|_\infty<\rho$, and hence
$|\lambda_j(p;\Omega)-\lambda_j(p;\Omega_0)|\le C\rho\lambda_j(p;\Omega_0)$ for all $j$.
In the proof of Theorem~\ref{thm:link} the functional is compared with $A$ and $A'$
in four places: from above on the sets $U(\Delta)$ and $U(\partial\Delta)$, and
from below on the functions admissible in Lemma~\ref{lem:ltheta}, for
$\theta=\theta_0$ or $\theta\in[r_1,r_2]$, and for $\theta=r_i$. For $p$ fixed, all these inequalities are strict
with a positive margin, and the error is relative to $R_p$, so they hold for
$\widetilde R$ if $\rho$ is small enough,
and the same proof gives an eigenvalue of $\Omega$ in $[A,A']$. For $\rho$ small,
$\lambda_k(p;\Omega)<A$ and $A'<\lambda_{k+1}(p;\Omega)$, so it is not an LS
eigenvalue.
\end{proof}

Thus, for a fixed $p$, the existence of non-LS eigenvalues requires neither a
symmetry nor a multiple eigenvalue of the Laplacian: it is enough to be close to a
domain with a double one.

\subsection{Some remarks}

\begin{remark}[Other minimax sequences]\label{rem:other}
The genus can be replaced by other topological indices. Let $(\nu_j(p))_j$ be
a nondecreasing sequence of eigenvalues such that $\nu_j(p)\ge\lambda_j(p)$
and $\nu_j(p)\le\max\{R_p(u):u\in Z\setminus\{0\}\}$ for every subspace
$Z\subset W^{1,p}_0(\Omega)$ of dimension $j$. Then
Theorem~\ref{thm:expansion}, without symmetries, holds for $\nu_j$: the upper
bounds use the genus only through~\ref{F2}, and the lower bounds are
inherited from $\lambda_j$. Hence the non-LS eigenvalues of this section do
not belong to such a sequence either. This applies to the sequence of
Dr\'abek and Robinson~\cite{DR99}, defined with odd continuous images of
spheres, and to the one defined with the cohomological index~\cite{PAO10},
which lies between the other two. See~\cite{Bob26b}.
\end{remark}

\begin{remark}[Several non-LS eigenvalues]\label{rem:many}
Let $V$ be the eigenspace of case A or B and $s\in\N$. If $v\in V$, then
$v(s\,\cdot)$ is an eigenfunction of $R_a$ with eigenvalue $s^2\lambda^*$, and
by \eqref{eq:Gscale}
$G(v(s\,\cdot))=s^2G(v)+s^2\lambda^*\ln s$, which is the same increasing
affine function of $G(v)$ for all $v\in V$. So, if $s^2\lambda^*$ is still a
double eigenvalue, the proof of Theorem~\ref{thm:rect} gives another non-LS
eigenvalue, close to $s^2\lambda^*$. In case A this
happens for $s=13^i$, $i\ge0$. The reason is that $-6$ is not a square modulo $13$, so
$3j^2+8k^2=35s^2$ with $13\mid s$ forces $13\mid j$ and $13\mid k$, and by
induction the only solutions are $s(1,2)$ and $s(3,1)$. In case B the same
argument works with $s=19^i$, because $-35$ is not a square modulo $19$. Hence,
for every $M$ there is $\delta_M>0$ such that these rectangles have at least
$M$ non-LS eigenvalues for $0<|p-2|<\delta_M$.
\end{remark}

\subsection{The number of eigenvalues near a double one}
The linking argument gives one eigenvalue for each isolated extremum of $g$. With
Theorem~\ref{thm:morse} we can show that there are no others.

\begin{theorem}\label{thm:count}
Let $\Omega$ be a bounded domain which is convex or of class $C^{1,\alpha}$, let $\lambda^*=\lambda_k(2)=\lambda_{k+1}(2)$ be a double eigenvalue
of the Laplacian, and let $v(\theta)$ and $g$ be as in Theorem~\ref{thm:link}. Assume that $g''\ne0$ at all the critical points of $g$ and that, if
$\theta$ and $\theta'$ are critical points with $g(\theta)=g(\theta')$, there is an isometry $\varsigma$ of $\Omega$ such that $v(\theta')=\pm v(\theta)\circ\varsigma$. Let $q$ be the number of critical
values of $g$. Then, for $p\ne2$ close to $2$, the cluster of $\lambda^*$ has exactly $q$ eigenvalues. The smallest and the
largest ones are $\lambda_k(p)$ and $\lambda_{k+1}(p)$, and the other $q-2$ are not LS.
\end{theorem}

\begin{proof}
Since $G$ is homogeneous of degree $0$, if $g'(\theta)=0$ then $v(\theta)$ is a critical point of $G$ and $G''(v(\theta))[w,w]=g''(\theta)$ for $w=v'(\theta)$, which spans the
orthogonal complement of $v(\theta)$ in $V$. So the critical points of $G$ on $S(V)$ are nondegenerate, and we can apply Theorem~\ref{thm:morse}. For $p$ close to $2$, let $(\lambda,u)$ and $(\lambda',u')$ be eigenpairs of the
cluster, close to $v(\theta)$ and to $v(\theta')$, with $g(\theta)=g(\theta')$. If $\varsigma$ is as in the statement, then
$(\lambda,\pm u\circ\varsigma)$, with the corresponding sign, is an eigenpair close to $v(\theta')$, and by the uniqueness it is $(\lambda',u')$. So $\lambda=\lambda'$, and there are at most $q$ eigenvalues.

On the other hand, each critical point $\theta_0$ is a strict local extremum of $g$, and by Theorem~\ref{thm:link} there is an eigenvalue
$\lambda^*+(p-2)g(\theta_0)+o(|p-2|)$. For different critical values these eigenvalues are different, so there are exactly $q$. By Theorem~\ref{thm:expansion}, those which correspond to the minimum and to the maximum of
$g$ are $\lambda_k(p)$ and $\lambda_{k+1}(p)$, and the other ones are strictly between them.
\end{proof}

The hypothesis on the isometries is used only to exclude that two critical points with the same critical value give different eigenvalues. Without it, the proof shows that the number of eigenvalues of the cluster is at least $q$ and at most the number of critical points of $g$ in $[0,\pi)$.

We apply this theorem to the two rectangles of Theorem~\ref{thm:rect} and to the square, with $\lambda^*=5\pi^2$ and the modes $v_1=(1,2)$ and $v_2=(2,1)$.

\begin{proposition}[Critical points of $G$]\label{prop:morse}
In cases A and B, and in the square, let $g(\theta)=G(\cos\theta\,v_1+\sin\theta\,v_2)$. Then $g$ has exactly four critical points in $[0,\pi)$, and
$g''\ne0$ at all of them. They are $0$, $\bar\theta$, $\frac\pi2$ and $\pi-\bar\theta$, with $\bar\theta=\frac\pi4$ in the square, and $\bar\theta$ in $(\frac{49\pi}{160},\frac{53\pi}{160})$ in case A and in $(\frac{115\pi}{400},\frac{121\pi}{400})$ in case B. In the square, $g''(0)<0$.
\end{proposition}

The proof is computer-assisted, and it is given in Appendix~\ref{app:val}.

\begin{corollary}\label{cor:three}
For $p\ne2$ close to $2$ the following holds.
\begin{enumerate}[label=\textup{(\roman*)}]
\item In the rectangles of Theorem~\ref{thm:rect} the only eigenvalues of the cluster of $\lambda^*$ are the three eigenvalues of the statement. In particular, between $\lambda_3(p)$ and
$\lambda_4(p)$ in case A, and between $\lambda_{10}(p)$ and $\lambda_{11}(p)$ in case B, there is exactly one eigenvalue.
\item In the square $\Omega=(0,1)^2$ the only eigenvalues of the cluster of $\lambda_2(2)=\lambda_3(2)=5\pi^2$ are $\lambda_2(p)<\lambda_3(p)$. So, if $\Lambda\in(5\pi^2,8\pi^2)$, then
$\sigma_p(\Omega)\cap[0,\Lambda)=\{\lambda_1(p)<\lambda_2(p)<\lambda_3(p)\}$. Moreover, the first eigenvalue of
$(0,\frac12)\times(0,1)$ is $\lambda_3(p)$ if $p>2$ and $\lambda_2(p)$ if $p<2$, and the first eigenvalue of the triangle $\{0<y<x<1\}$ is $\lambda_2(p)$ if $p>2$ and $\lambda_3(p)$ if $p<2$. The eigenfunctions of these two eigenvalues are the multiples of the extensions by odd reflection of the first eigenfunctions of the rectangle, or of the triangle, and their compositions with the symmetries of the square.
\end{enumerate}
\end{corollary}

\begin{proof}
In the three cases there is a reflection of the rectangle which changes the sign of only one of the modes, so that
$v(\pi-\bar\theta)=\pm v(\bar\theta)\circ\varsigma$. In cases A and B the critical values are $G(v_1)$, $G(v_2)$ and $g(\bar\theta)$. They are different, by Proposition~\ref{prop:validation} and because, as $g$ has no other critical points,
$g(\bar\theta)$ is the minimum of $g$ in case A and the maximum in case B. So $q=3$. In the square, the symmetry $(x,y)\mapsto(y,x)$ interchanges the two modes, so $G(v_1)=G(v_2)$, and
$g(\frac\pi4)$ is different because consecutive nondegenerate critical points are a maximum and a minimum. So $q=2$. As $g''(0)<0$, $G(v_2)$ is the maximum of $g$ and $g(\frac\pi4)$ is the minimum. The odd reflections of the first eigenfunctions of $(0,\frac12)\times(0,1)$ and of the triangle are eigenfunctions of the cluster. As $p\to2$, up to normalization, the first one tends to $v_2$ and the second one, which is antisymmetric with respect to the diagonal, to $(v_1-v_2)/\sqrt2$. By Proposition~\ref{prop:slopes}, their eigenvalues have slopes $g(0)$ and $g(\frac\pi4)$, and this identifies them. By the uniqueness in Theorem~\ref{thm:morse} the other eigenfunctions are obtained with the symmetries of the square. The next eigenvalue of the Laplacian is $8\pi^2$, and we use
Proposition~\ref{pfB:prop-struct}(a).
\end{proof}

That $\lambda_2(p)$ corresponds to the triangle if $p>2$ and to the rectangle if $p<2$ is a conjecture of Kawohl~\cite[Section~5]{Kaw11} for all $p$: he states it for the nodal line of the second eigenfunctions, which would be a diagonal if $p>2$ and a horizontal or vertical line if $p<2$. For $p$ close to $2$ Bobkov~\cite[Lemma~2.7]{Bob26a} compared the first eigenvalues of the rectangle and of the triangle, with a numerical computation of their slopes. He also expects that $\lambda_2(p)<\lambda_3(p)$ for
$p\ne2$, and he shows that $\lambda_3(p)$ is not the first eigenvalue of the rectangle if $p$ is large; see~\cite[Section~4]{Bob26a}. So the identification of $\lambda_3(p)$ for $p>2$ is really a result for $p$ close to $2$.

Near its second eigenvalue the square has no non-LS eigenvalues for $p$ close to $2$, and this is why a second
parameter is needed in Theorem~\ref{thm:bobkov}. There the degeneracy is due to a symmetry. The degeneracies of the two rectangles are accidental.

\section{Final remarks}\label{sec:final}

Once the answer to \eqref{eq:question} is known to be negative in general,
clearly the main open problem in this subject is whether $\sigma_p(\Omega)$ is
discrete for a fixed $p\ne2$. Theorems~\ref{thm:main} and~\ref{thm:morse} give, under their hypotheses, a
positive answer below $\Lambda$, but the neighbourhood of $p=2$ depends on $\Lambda$, and we do not see how to
avoid it. In fact the locality in $p$ is genuine, at least for its dependence on the
domain, since $\delta(\Lambda,R_a)\to0$ as $a\to1^+$ for $\Lambda\in(5\pi^2,8\pi^2)$ fixed.

A second problem is that of other domains. By
Theorem~\ref{thm:cond}, in a domain with property \ref{L} it is
enough to verify \ref{N}. The interior part of our proof does not
change, and at the boundary we used the convexity, or that the blow-ups are half-spaces. In polygons with a re-entrant corner property \ref{L} fails. As for the condition on $G$ in
Theorem~\ref{thm:morse}, we do not know whether it holds for a multiple eigenvalue of a generic domain among those which have one, nor what happens at a degenerate critical point which does not come from a symmetry. There the set of the eigenvalues has measure zero if the kernel of $G''$ has dimension at most two (Theorem~\ref{thm:null}), but they could accumulate, and to exclude it one should look at the next order in $p-2$.

As for the non-LS eigenvalues, the restriction to $p$ close to $2$ is not essential. In
the forthcoming paper \cite{FBP26} it is shown, by a different method, that for every $n\ge2$ and every
$p\ne2$ there is a smooth domain, which depends on $p$, with an eigenvalue strictly
between $\lambda_2(p)$ and $\lambda_3(p)$. We do not know whether a fixed domain, for
instance a rectangle, has non-LS eigenvalues for every $p\ne2$. What is missing there
are lower bounds for the LS eigenvalues $\lambda_k(p)$ with $k\ge3$ when $p$ is far from
$2$. Near $p=2$, the eigenvalues that emanate from a multiple
eigenvalue $\lambda^*$ correspond to critical points of $G$ on its eigenspace, and if $\lambda^*$ is double, these points are nondegenerate, and those with the same critical value are related by an isometry, the correspondence is complete.
When the multiplicity is larger than two, we do
not know whether each nondegenerate critical point gives an eigenvalue, nor
the behaviour of the intermediate LS eigenvalues of the cluster. It would also be interesting to know whether a functional like $G$ plays the same role for other homogeneous operators.

\appendix

\section{Gradient estimates up to the boundary}\label{app:L}

In this appendix we prove Proposition~\ref{prop:L}(ii), for a bounded domain
$\Omega$ of class $C^{1,\alpha}$, $0<\alpha\le1$. The boundary estimates of
Lieberman~\cite{Lie88} give more than we need, but we do not have an explicit
statement of the dependence of their constants on $p$. Since we only need a
Lipschitz bound, by Lemma~\ref{pfB:lem-gradL} it is enough to bound $u$ by the
distance to the boundary, and we do this with a barrier.

We first fix the geometry. There are $r\in(0,1]$ and $L\ge1$ such that, for
every $x_0\in\partial\Omega$, in coordinates $x=(x',x_n)$ with origin at
$x_0$ and $e_n$ the inner unit normal at $x_0$,
\begin{equation}\label{pfB:eq-ext}
\Omega\cap B_r\subset\big\{x:\ x_n>-L|x'|^{1+\alpha}\big\},\qquad r^\alpha\le\frac1{8L}.
\end{equation}
Indeed, cover $\partial\Omega$ by finitely many cylinders in each of which
$\Omega$ is the region $y_n>\varphi(y')$ above the graph of a function
$\varphi$ of class $C^{1,\alpha}$, and let $r$ be smaller than a Lebesgue
number of this cover. If $x_0=(y_0',\varphi(y_0'))$ and $y\in\Omega$ lies in
the same cylinder, then
$y_n>\varphi(y_0')+\nabla\varphi(y_0')\cdot(y'-y_0')-C|y'-y_0'|^{1+\alpha}$,
that is, $(y-x_0)\cdot e_n>-C|y-x_0|^{1+\alpha}$. In the coordinates above
this reads $x_n>-C|x|^{1+\alpha}$. If $x_n<0$ and $Cr^\alpha\le\frac14$, this
gives $|x_n|\le\frac14|x|$, hence $|x|\le\frac43|x'|$ and
$x_n>-2C|x'|^{1+\alpha}$. Decreasing $r$ and increasing $L$ does not affect
\eqref{pfB:eq-ext}.

Let $\Lambda'\ge1$ and let $p$, $\lambda$, $f$ and $u$ be as in \ref{L}. We
use the constants $M_0$ and $F$ of Lemma~\ref{pfB:lem-sup} and \eqref{eq:F}.

\begin{lemma}[Bound by the distance to the boundary]\label{pfB:lem-dist}
There is $C_b$, depending only on $n$, $\alpha$, $L$, $r$, $\Lambda'$ and
$M_0$, such that $|u(x)|\le C_b\,d(x)$ for all $x\in\Omega$.
\end{lemma}

\begin{proof}
Fix
$x_0\in\partial\Omega$, use the coordinates of \eqref{pfB:eq-ext} and let
\[
s(x)=x_n+2L|x|^{1+\alpha}.
\]
In $\overline{\Omega\cap B_r}$ we have, by \eqref{pfB:eq-ext},
\begin{equation}\label{pfB:eq-sprop}
L|x|^{1+\alpha}\le s\le\tfrac54|x|,\qquad\tfrac12\le|\nabla s|\le\tfrac32,\qquad
0\le D^2s\le4L|x|^{\alpha-1}I\le8L\,s^{\alpha-1}I\quad(x\ne0).
\end{equation}
Indeed, $x_n\ge-L|x'|^{1+\alpha}\ge-L|x|^{1+\alpha}$ and
$2L|x|^{1+\alpha}\le2Lr^\alpha|x|\le\frac14|x|$; also
$\nabla s=e_n+2L(1+\alpha)|x|^{\alpha-1}x$ with
$2L(1+\alpha)|x|^\alpha\le4Lr^\alpha\le\frac12$; and
$D^2s=2L(1+\alpha)|x|^{\alpha-1}\big(I+(\alpha-1)x\otimes x/|x|^2\big)$ has
eigenvalues between $0$ and $4L|x|^{\alpha-1}$, while $|x|\ge\frac45s$ gives
$|x|^{\alpha-1}\le2s^{\alpha-1}$. So $s$ plays the role of a regularized
distance to the boundary near $x_0$. Let
\[
k=\frac{8\big(8(n+1)L+1\big)}\alpha,\quad
\sigma_*=\min\Big\{(4k)^{-1/\alpha},\ \frac{Lr^{1+\alpha}}2\Big\}\le1,\quad
K_b=\max\Big\{4,\ 2F^2,\ \frac{8M_0}{\sigma_*}\Big\},
\]
\[
\psi(\sigma)=K_b\big(\sigma-k\sigma^{1+\alpha}\big),\qquad v=\psi(s),\qquad
D=\{x\in\Omega\cap B_r:\ s(x)<\sigma_*\}.
\]
For $0<\sigma\le\sigma_*$ we have $k(1+\alpha)\sigma^\alpha\le\frac12$, hence
$\frac{K_b}2\le\psi'(\sigma)\le K_b$, $\psi(\sigma)\ge\frac{K_b}2\sigma$ and
$\psi''(\sigma)=-K_bk\alpha(1+\alpha)\sigma^{\alpha-1}$. By the first
inequality in \eqref{pfB:eq-sprop}, $s>0$ in $D$, and a point of
$\overline{\Omega\cap B_r}$ with $|x|=r$ has $s\ge Lr^{1+\alpha}\ge2\sigma_*$.
Hence $\overline D\subset B_r$, the origin does not belong to $D$, and
\[
\partial D\subset(\partial\Omega\cap B_r)\cup\{x\in\overline{\Omega\cap B_r}:\ s(x)=\sigma_*\}.
\]
The function $v$ belongs to $C^1(\overline D)\cap C^2(D)$, and
$\nabla v=\psi'(s)\nabla s$ with $\frac{K_b}4\le|\nabla v|\le\frac32K_b$. With
$\nu=\nabla s/|\nabla s|$,
\[
\Delta_pv=|\nabla v|^{p-2}\Big[(p-1)\psi''(s)|\nabla s|^2+\psi'(s)\big(\Delta s+(p-2)D^2s\,\nu\cdot\nu\big)\Big].
\]
By \eqref{pfB:eq-sprop},
$|\Delta s+(p-2)D^2s\,\nu\cdot\nu|\le8(n+1)L\,s^{\alpha-1}$, and
$(p-1)|\nabla s|^2\ge\frac18$. Hence, in $D$,
\[
\Delta_pv\le-|\nabla v|^{p-2}K_b s^{\alpha-1}\Big[\frac{k\alpha(1+\alpha)}8-8(n+1)L\Big]\le-|\nabla v|^{p-2}K_b s^{\alpha-1}\le-\sqrt{K_b/2}\le-F,
\]
where we used $s^{\alpha-1}\ge1$ and
$|\nabla v|^{p-2}\ge\min\{(\frac{K_b}4)^{p-2},(\frac32K_b)^{p-2}\}\ge(\frac32K_b)^{-1/2}$,
valid for $p\in[\frac32,3]$ and $K_b\ge4$. Since $\nabla v\ne0$, the field
$|\nabla v|^{p-2}\nabla v$ is of class $C^1$ in $D$, and an integration by
parts gives
$\int_D|\nabla v|^{p-2}\nabla v\cdot\nabla\zeta\ge F\int_D\zeta$ for every
nonnegative $\zeta\in C^\infty_c(D)$. Since $|\nabla v|^{p-1}$ is bounded in
$D$, the same inequality holds, by density, for every nonnegative
$\zeta\in W^{1,p}_0(D)$.

Let $\zeta=(u-v)_+$ in $D$. Since $v\ge0$ in $D$, we have $0\le\zeta\le u_+$.
Since $v=\psi(\sigma_*)\ge\frac{K_b}2\sigma_*\ge4M_0$ where $s=\sigma_*$, by
continuity $v>M_0\ge u$, and hence $\zeta=0$, in $D\cap\{s>\sigma_1\}$ for some
$\sigma_1<\sigma_*$. So the extension of $\zeta$ by zero belongs to
$W^{1,p}(\Omega)$ and lies between $0$ and $u_+\in W^{1,p}_0(\Omega)$;
therefore it belongs to $W^{1,p}_0(\Omega)$. Let
$\varphi_i\in C^\infty_c(\Omega)$ converge to it in $W^{1,p}(\Omega)$, let
$\sigma_2\in(\sigma_1,\sigma_*)$, and let $\chi$ be a smooth function on $\R$
with $\chi=1$ in $(-\infty,\sigma_1]$ and $\chi=0$ in $[\sigma_2,\infty)$. The
functions equal to $\chi(s)\varphi_i$ in $B_r$ and to $0$ outside $B_r$ have
compact support in $D$, because in $\Omega\cap B_r$ the inequality
$s\le\sigma_2$ forces $L|x|^{1+\alpha}<\sigma_*\le\frac12Lr^{1+\alpha}$; they
are of class $C^1$, and they converge to $\zeta$ in $W^{1,p}(D)$. Hence
$\zeta\in W^{1,p}_0(D)$. Testing the equations of $u$ and of $v$ with
$\zeta$,
\[
\int_D\big(|\nabla u|^{p-2}\nabla u-|\nabla v|^{p-2}\nabla v\big)\cdot\nabla(u-v)_+\le\int_D\big(\lambda|u|^{p-2}u+f-F\big)(u-v)_+\le0 .
\]
By the strict monotonicity of $\xi\mapsto|\xi|^{p-2}\xi$, $\nabla(u-v)_+=0$
almost everywhere in $D$, so $(u-v)_+=0$ and, $u$ being continuous, $u\le v$
in $D$. The same argument applies to $-u$. Thus $|u|\le v\le K_bs$ in $D$.

Finally, let $x\in\Omega$. If $d(x)<\sigma_*/2$, let $x_0\in\partial\Omega$ be
a nearest point. The segment from $x_0$ to $x$ is normal to $\partial\Omega$,
so in the coordinates at $x_0$ we have $x=d(x)e_n$, with
$|x|=d(x)<\frac12\sigma_*\le\frac14Lr^{1+\alpha}\le\frac1{32}r$ and
$s(x)\le\frac54d(x)<\sigma_*$. Thus $x\in D$ and
$|u(x)|\le K_bs(x)\le2K_bd(x)$. If $d(x)\ge\sigma_*/2$, then
$|u(x)|\le M_0\le K_bd(x)$. So the lemma holds with $C_b=2K_b$.
\end{proof}

By Lemmas~\ref{pfB:lem-dist} and~\ref{pfB:lem-gradL}, $\nabla u$ is bounded
independently of $p$ and, as $\partial\Omega$ is regular, $u$ is Lipschitz in
$\overline\Omega$. This proves Proposition~\ref{prop:L}(ii). \qed

\section{Enclosures of \texorpdfstring{$G$}{G}}\label{app:val}

In this appendix we prove Propositions~\ref{prop:validation} and~\ref{prop:morse}. For the first one, we first reduce
each value of $G$ to two integrals of explicit functions, and then we enclose
each integral with a quadrature rule with a rigorous remainder, evaluated in
ball arithmetic.

\emph{Reduction to two integrals.} Let
$w_i=\frac{2}{\sqrt a}\sin(j_i\pi x/a)\sin(k_i\pi y)$ be distinct modes of
$R_a$ with the same eigenvalue $\lambda^*$, and $u=\sum_ic_iw_i$ with
$\sum_ic_i^2=1$. The $w_i$ are orthonormal in $L^2(R_a)$, so $\int u^2=1$
and $R_2(u)=\lambda^*$, and by~\eqref{eq:G}
\[
G(u)=I_1(u)-\lambda^*I_2(u),\qquad
I_1(u)=\int_{R_a}\phi\big(|\nabla u|^2\big),\quad I_2(u)=\int_{R_a}\psi(u),
\]
where $\phi(s)=\frac12s\ln s$ and $\psi(t)=t^2\ln|t|$, with
$\phi(0)=\psi(0)=0$. The six functions of the statement give twelve
integrals.

\emph{Quadrature with a rigorous remainder.} On boxes where the integrand
is smooth we use the midpoint rule with the following two-sided remainder.

\begin{lemma}\label{pfA:midpoint}
Let $B=[c_1-r_1,c_1+r_1]\times[c_2-r_2,c_2+r_2]$, $c=(c_1,c_2)$, and
$F\in C^2(B)$ with $m_i\le\partial_{ii}F\le M_i$ on $B$, $i=1,2$. Then
\[
|B|\Big(F(c)+\frac{r_1^2}6m_1+\frac{r_2^2}6m_2\Big)\ \le\ \int_BF\ \le\
|B|\Big(F(c)+\frac{r_1^2}6M_1+\frac{r_2^2}6M_2\Big).
\]
\end{lemma}

\begin{proof}
By Taylor's formula, first in $x_1$ and then in $x_2$,
\begin{align*}
F(x)&=F(c_1,x_2)+\partial_1F(c_1,x_2)(x_1-c_1)+\tfrac12\partial_{11}F(\xi,x_2)(x_1-c_1)^2,\\
F(c_1,x_2)&=F(c)+\partial_2F(c)(x_2-c_2)+\tfrac12\partial_{22}F(c_1,\eta)(x_2-c_2)^2.
\end{align*}
Integrating over $B$, the linear terms vanish by symmetry, and
$\int_B\frac12(x_i-c_i)^2\,dx=|B|r_i^2/6$.
\end{proof}

On a box $B$ we compute, in interval arithmetic, enclosures of $u$ and of
its derivatives up to order three, which are explicit trigonometric
polynomials. From them we obtain enclosures of $g=|\nabla u|^2$,
$\partial_ig$, $\partial_{ii}g$ and of
\[
\partial_{ii}\phi(g)=\phi'(g)\,\partial_{ii}g+\phi''(g)(\partial_ig)^2,\qquad
\partial_{ii}\psi(u)=\psi'(u)\,\partial_{ii}u+\psi''(u)(\partial_iu)^2,
\]
where $\phi'(s)=\frac12(1+\ln s)$, $\phi''(s)=\frac1{2s}$,
$\psi'(t)=t(1+2\ln|t|)$ and $\psi''(t)=3+2\ln|t|$. If the enclosure of $g$
(respectively of $u$) does not contain $0$, the integrand $F$ is of class
$C^2$ on $B$ and Lemma~\ref{pfA:midpoint} applies. In any case we have the
trivial bound $|B|\min_BF\le\int_BF\le|B|\max_BF$, and the range of $F$ on
$B$ is obtained from that of $g$ (respectively $|u|$), because $\phi$ is
decreasing on $[0,e^{-1}]$ and increasing afterwards, $\psi$ is decreasing
on $[0,e^{-1/2}]$ and increasing afterwards, and both have minimum
$-\frac1{2e}$. Of the two enclosures we keep the narrower one. The trivial bound is the only one available on the boxes which meet the
critical points of $u$ (for $I_1$) or its nodal lines (for $I_2$). There
the integrand is not $C^2$, but it is small.

\emph{Refinement and arithmetic.} We start from a grid of $8\times8$ boxes
in the variables $(x/a,y)\in(0,1)^2$, so that centres and half-sides are
exact dyadic numbers. Then we repeatedly split into four the boxes with the
largest uncertainty, until the sum of the radii of all the enclosures is
below $10^{-3}$ for $I_1$ and below $10^{-6}$ for $I_2$. The integral is
enclosed by the sum of the enclosures of all the boxes; each integral uses
between $5\cdot10^4$ and $1.7\cdot10^6$ boxes. All the computations use the
ball arithmetic of Arb~\cite{Joh17}, through \texttt{python-flint}, with
$64$ bits of precision: every operation returns a ball containing the exact
result, including rounding errors and the errors in $\pi$, $a$,
$\cos\theta^*$, $\sin\theta^*$ and in the elementary functions. The
inequalities of the statement are checked between endpoints of enclosures.
The program is
\repo{validacion_G.py} (about $300$ lines of Python), its
output is \repo{validacion_G.log}, and the whole computation takes a few
minutes.

\emph{The results.} Rounding outwards, in case A we obtain
$I_1(v_1)\in[79.943,79.946]$, $I_1(v_2)\in[76.223,76.225]$ and
$I_1(v^*)\in[77.125,77.127]$, while $I_2(v_1)$ and $I_2(v_2)$ lie in
$[0.061644,0.061647]$ and $I_2(v^*)\in[0.108305,0.108307]$; here
$\lambda^*=\frac{35}8\pi^2$. In case B, with $\lambda^*=\frac{108}7\pi^2$,
we obtain $I_1(v_1)\in[381.514,381.517]$, $I_1(v_2)\in[387.394,387.397]$
and $I_1(v^*)\in[395.100,395.102]$, while $I_2(v_1)$ and $I_2(v_2)$ lie in
$[0.222734,0.222736]$ and $I_2(v^*)\in[0.250022,0.250025]$. Enclosing
$I_1-\lambda^*I_2$ in ball arithmetic gives the six intervals of the
statement.
In all cases the inequalities are separated by
a margin larger than $1$: in case A, $G(v_2)-G(v^*)\in[1.1110,1.1142]$ and
$G(v_1)-G(v_2)\in[3.7187,3.7221]$; in case B,
$G(v^*)-G(v_2)\in[3.5482,3.5515]$ and $G(v_2)-G(v_1)\in[5.8786,5.8818]$.

\emph{Two consistency checks.} First, for a pure mode
$u=\frac2{\sqrt a}\sin(j\pi x/a)\sin(k\pi y)$ the integral $I_2$ is
elementary. Since $\frac2\pi\int_0^\pi\sin^2t\,\ln\sin t\,dt=\frac12-\ln2$,
\[
I_2(u)=1-\ln2-\tfrac12\ln a,
\]
independently of the mode. This gives $0.0616455\ldots$ in case A
and $0.2227347\ldots$ in case B, both inside
the computed enclosures; the program verifies this. Second, floating-point
values of $G$ obtained with an independent code by composite
Gauss--Legendre quadrature (\repo{calculo_G.py}), namely $77.28253$,
$73.56215$, $72.44957$ in case A and $347.59866$, $353.47883$, $357.02865$
in case B, lie inside the enclosures.

\emph{The last statement.} By the symmetry used in the proof of
Theorem~\ref{thm:open}, it is enough to consider $\theta\in[\theta^*,\frac\pi2]$. We
divide this interval into $80$ intervals and, in each of them, we compute an
enclosure of $G(\cos\theta\,v_1+\sin\theta\,v_2)$ with the same method, on a fixed
grid of $64\times64$ boxes, where $\cos\theta$ and $\sin\theta$ are balls which contain
all their values in the interval. The value $G(v_1)$ is
enclosed again with a fixed grid of $256\times256$ boxes. The difference has the right
sign in all the intervals, with a margin of at least $2.8$ in case A and $0.17$ in case B. The
program is \repo{validacion_arco.py}, and its output is
\repo{validacion_arco.log}.

\emph{The critical points of $G$: proof of Proposition~\ref{prop:morse}.} We write $z=v'(\theta)$, so that $z'(\theta)=-v$, and
\[
s=|\nabla v|^2,\qquad q=|\nabla z|^2,\qquad D=\nabla v\cdot\nabla z .
\]
Differentiating $g(\theta)=\int(\frac12s\ln s-\lambda^*v^2\ln|v|)$ and using that $\int D=\int vz=0$, $\int(q-s)=0$ and $\int z^2=1$, we get
\begin{align*}
g'&=\int_{R_a}D\ln s-2\lambda^*\int_{R_a}vz\ln|v|,\\
g''&=\int_{R_a}\Big((q-s)\ln s+\frac{2D^2}s\Big)-2\lambda^*\int_{R_a}(z^2-v^2)\ln|v|-2\lambda^* .
\end{align*}
By symmetry $g'$ vanishes at $0$ and at $\frac\pi2$, and at $\frac\pi4$ in the square, and it is enough to study $g$ in $[0,\frac\pi2]$, or in $[0,\frac\pi4]$. The integrand of $g''$ is singular
where $v=0$ or $\nabla v=0$. To remove the zeros of $v$ on the boundary we write
$v=\frac2{\sqrt a}\sin\frac{\pi x}a\sin(\pi y)\,P$, where $P$ is a trigonometric polynomial, and we integrate the logarithms of the sines in closed
form, with $\ln|\sin\pi\tau|=-\ln2-\sum_{i\ge1}\frac{\cos2\pi i\tau}i$. If the modes $v_1$ and $v_2$ have indices $(j_1,k_1)$ and $(j_2,k_2)$, the contribution of these logarithms, up to constants which cancel, is $-\lambda^*\kappa\sin2\theta$ in $g'$ and $-2\lambda^*\kappa\cos2\theta$ in $g''$, with
$\kappa=\frac12\big(\frac1{j_2}+\frac1{k_2}-\frac1{j_1}-\frac1{k_1}\big)$, because $j_1\ne j_2$ and $k_1\ne k_2$. The integrands are invariant under $x\mapsto a-x$ in case A and under the rotation by $\pi$ in the other two cases, so we integrate only over $0<x<\frac a2$. For the other singularities we use the following elementary bound.

\begin{lemma}\label{lem:sublevel}
Let $f\in C^k(I)$, where $I$ is an interval of length $\ell$, with $|f^{(k)}|\ge m>0$. Then
\[
\frac1\ell\int_I\ln|f|\ge\ln\frac{m\,\ell^k}{k!\,2^{2k-1}}-k .
\]
\end{lemma}
\begin{proof}
For $\epsilon>0$ let $E=\{|f|\le\epsilon\}$ and $e=|E|$. If $e>0$, there are points $t_0<\dots<t_k$ in $E$ whose mutual distances are at least those of the $k+1$ extremal points
$x_j$ of the Chebyshev polynomial of degree $k$ in $[0,e]$, because $t\mapsto|E\cap(-\infty,t]|$ is Lipschitz with constant $1$ and maps the compact set $E$ onto $[0,e]$. So the divided difference of $f$ at these points satisfies
\[
\frac m{k!}\le\big|f[t_0,\dots,t_k]\big|\le\epsilon\sum_j\prod_{i\ne j}\frac1{|x_j-x_i|}=\epsilon\,\frac{2^{2k-1}}{e^k},
\]
since the sum is the leading coefficient of that polynomial. Hence the increasing rearrangement of $|f|$ in $(0,\ell)$ is at least $\frac m{k!\,2^{2k-1}}t^k$, and we integrate its logarithm.
\end{proof}

We use the lemma in squares. In a square of side $2h$ with sides parallel to the axes, if $|\partial_i^kf|\ge m$ for $i=1$ or $i=2$, the average of $\ln|f|$ is at least $\ln\frac{mh^k}{k!\,2^{k-1}}-k$. If $|(\partial_1\pm\partial_2)^kf|\ge m$, it is at least $\ln\frac{mh^k}{k!\,2^{k-1}}-\frac{3k}2$. To see it we integrate
the lemma over the segments parallel to a side or to a diagonal; in the second case their lengths are not constant, and this gives the different constant.

We divide the rectangle, in the coordinates $(x/a,y)$, into square boxes, and the interval of $\theta$ into $80$ equal intervals in case A, $200$ in case B and $40$ in the square. In a box, and for all $\theta$ in one of the intervals, we have
an upper bound of $\ln s$ and of $\ln|P|$. Applying Lemma~\ref{lem:sublevel} with $k\le3$ on the segments parallel to a side or, for $P$, also to a diagonal, to one of the partial derivatives of $v$, whose square bounds $s$ from below up to a constant, or to $P$, we get a lower bound of the average of
these logarithms in the box. Writing the logarithm as its upper bound minus a nonnegative function, this encloses its integral against a bounded factor. We also have $0\le D^2/s\le q$. In the boxes where $s$ or $|P|$ is bounded from
below we use, when it is better, the expansion of second order at the centre of the box, and the first derivative with respect to $\theta$. The boxes are subdivided adaptively, down to side $2^{-11}$. The bounds of the logarithms are uniform in $L^2$, and this
justifies the differentiation under the integral sign. The value of $g'$ is enclosed at the midpoint of each interval of $\theta$, and extended to the interval with the enclosure of $g''$.

The result is the following. In case A, $g''\ne0$ in $[0,\frac\pi{160}]$, in $[\frac{49\pi}{160},\frac{53\pi}{160}]$ and in $[\frac{78\pi}{160},\frac\pi2]$, with signs $-,+,-$ and $|g''|\ge9.6$. In the rest of $[0,\frac\pi2]$ we have $|g'|\ge0.3$, with different signs on the two sides of the second interval. In
case B the same holds with $[0,\frac\pi{400}]$, $[\frac{115\pi}{400},\frac{121\pi}{400}]$ and $[\frac{198\pi}{400},\frac\pi2]$, the signs $+,-,+$, $|g''|\ge12$ and $|g'|\ge0.25$. In the square $g''\le-4.9$ in $[0,\frac{\pi}{80}]$, $g''\ge4.9$ in $[\frac{38\pi}{160},\frac\pi4]$, and $|g'|\ge0.4$ in between. Since $g'$ vanishes at the end points of $[0,\frac\pi2]$, or of $[0,\frac\pi4]$ in the square, and $g'$ is strictly monotone in the intervals where $g''\ne0$, it has exactly one zero in the second interval, in cases A and B, and no other zeros in the interior. This and the symmetry of $g$ prove the
proposition. The program is \repo{validacion_morse.py}, and its output is \repo{validacion_morse.log}. It uses ball arithmetic in double precision, with explicit bounds of the rounding errors, and Arb for the trigonometric functions and the constants.

\emph{Reproducibility.} The programs and their outputs are ancillary files of this paper. The versions of Python and of the libraries are fixed in \repo{requirements.txt}.

As in every computer-assisted proof, the conclusions presuppose the
correctness of the programs and of the libraries. \qed

\section*{Acknowledgements}

This work was partially supported by the Agencia Nacional de Promoci\'on
Cient\'ifica y Tecnol\'ogica (ANPCyT) [grant number PICT 2019-3837] and the
Consejo Nacional de Investigaciones Cient\'ificas y T\'ecnicas (CONICET) [grant
numbers PIP 11220150100032CO and PIP 11220200102851CO].

\section*{AI use declaration}

The research was directed by the authors, who set its course, its main ideas and
the results. The AI models Fable (version 5.2) and Opus (versions 5.5 and 5.6),
of the Claude family (Anthropic), were used in 2026 as follows. The proofs were
obtained with their assistance. The computer-assisted proof of
Appendix~\ref{app:val}, including the programs, was carried out by AI agents
running on Fable and Opus; its method is described in detail in that appendix, and the
programs and their output are ancillary files, so that it can be reproduced
independently. AI was also used to search the literature and to look for errors
in the proofs. The first draft of the manuscript was generated by AI, and it was
then reviewed, edited and validated by the authors, who are accountable for the
whole content of the paper. No AI tool is an author of this work.

\end{document}